\documentclass[11pt]{article}
\usepackage[a4paper,margin=1in]{geometry}
\usepackage{amsmath,amssymb,amsthm,booktabs,longtable,array,enumitem}
\usepackage{float}
\usepackage{placeins}
\usepackage{pgfplots}
\usepgfplotslibrary{groupplots}
\usetikzlibrary{calc}
\pgfplotsset{compat=1.15}
\definecolor{exblue}{HTML}{257DE0}
\usepackage[colorlinks=true,allcolors=blue,hypertexnames=false]{hyperref}
\floatstyle{ruled}\newfloat{algorithm}{t}{loa}\floatname{algorithm}{Algorithm}
\newtheorem{theorem}{Theorem}[section]
\newtheorem{proposition}[theorem]{Proposition}
\newtheorem{corollary}[theorem]{Corollary}
\newtheorem{lemma}[theorem]{Lemma}
\theoremstyle{definition}
\newtheorem{definition}[theorem]{Definition}
\newtheorem{remark}[theorem]{Remark}
\newtheorem{example}[theorem]{Example}
\newcommand{\R}{\mathbb R}
\newcommand{\N}{\mathbb N}
\newcommand{\E}{\mathbb E}
\newcommand{\PP}{\mathbb P}
\newcommand{\Hh}{\mathcal H}
\newcommand{\Gg}{\mathcal G}
\newcommand{\X}{\mathcal X}
\newcommand{\Ll}{\mathcal L}
\newcommand{\tr}{\operatorname{tr}}
\newcommand{\ran}{\operatorname{ran}}
\newcommand{\rk}{\operatorname{rank}}
\newcommand{\So}{\mathcal S_1}
\newcommand{\Rr}{\mathcal R}
\newcommand{\Yy}{\mathcal V}
\newcommand{\op}{\mathrm{op}}

\newcommand{\St}{\mathcal S_2}
\newcommand{\bx}{\boldsymbol x}
\newcommand{\br}{\boldsymbol r}
\newcommand{\be}{\boldsymbol\epsilon}
\newcommand{\Wd}{\mathcal W_2}

\newcommand{\by}{\boldsymbol y}
\newcommand{\Ya}{\mathcal Y}
\newcommand{\Cc}{\mathcal C}
\setlist{itemsep=1pt,topsep=3pt}
\newlist{thmlist}{enumerate}{1}
\setlist[thmlist]{label=\textup{(\roman*)},ref=\textup{(\roman*)},itemsep=1pt,topsep=3pt,leftmargin=2.7em}
\makeatletter
\newcommand{\setcondlabel}[2]{\phantomsection\protected@edef\@currentlabel{#1}\label{#2}}
\newcommand{\conditem}[2]{\item[(#1)]\setcondlabel{#1}{#2}}
\makeatother
\newcommand{\cond}[1]{\textup{(\ref{#1})}}
\newcommand{\papertitle}{Kernel conditional factor models}
\title{\papertitle\thanks{Disclosure on AI Use: The authors used Claude (Anthropic) in the preparation of this paper. The authors assume responsibility for all content.}}
\author{Christophe Beney\thanks{EPFL, 1015 Lausanne, Switzerland. Email: \texttt{christophe.beney@epfl.ch}} \and Damir Filipovic\thanks{EPFL, 1015 Lausanne, Switzerland. Email: \texttt{damir.filipovic@epfl.ch}}}
\date{December 22, 2026}
\begin{document}
\maketitle

\begin{abstract}
In a conditional factor model, the loadings of asset returns on the factors are functions of asset characteristics. Instrumented principal component analysis (IPCA) takes linear loadings and a fixed number of factors. We learn the loadings, the factors and their number jointly from a panel of characteristics and returns. The loadings are functions in a reproducing kernel Hilbert space, and the estimator solves a convex problem with a trace norm penalty. A representer theorem reduces this problem to a matrix problem. The estimator yields an estimate of the conditional distribution of the noise-free returns of any assets, given their characteristics. We prove that, if the convex problem has a unique minimizer, this estimate converges as the number of periods grows, to a limit that depends on the regularization parameter. We show that, for a suitable regularization parameter, the mean squared distance between the fitted returns and the noise-free returns is at most of the order of the inverse square root of the number of assets. In simulations with returns that are not linear in the characteristics, the fitted returns of the estimator are closer to the noise-free returns than those of IPCA, by a factor of up to $4.4$.
\end{abstract}



\section{Introduction}\label{sec:intro}

In a conditional factor model the factors are common to all assets, and the loading of an asset on a factor is a function of the characteristics of the asset. For a period with $M$ assets, the return $r_i$ of asset $i$ with the characteristics $x_i$ is
\begin{equation}\label{eq:intro}
r_i = \sum_j \varphi_j(x_i)\, F_j + \epsilon_i , \qquad i = 1, \dots, M ,
\end{equation}
with factors $F_j$, loadings $\varphi_j$ and noise $\epsilon_i$. The number $M$ of assets, the characteristics $x_i$, the factors $F_j$ and the noise $\epsilon_i$ are random variables, and the loadings $\varphi_j$ are fixed functions. A panel consists of $T$ periods of a stationary sequence of cross-sections of characteristics and returns. So the returns of every period $t$ satisfy~\eqref{eq:intro} with the values $F_{t,j}$ of the factors in period $t$ and with the same loadings $\varphi_j$.

Instrumented principal component analysis (IPCA) of Kelly, Pruitt and Su \cite{KPS} estimates the loadings and the factors by least squares for a panel. It alternates between two regressions, and the limit points of the alternation are stationary points of the least squares objective \cite[Section~3.1]{KKPS}. IPCA leaves two questions open. First, its least squares problem is not jointly convex in the loadings and the factors, so the alternation can stop at a stationary point that is not a minimizer. Second, the loadings are linear in the characteristics and the number of factors is fixed in advance. We address both. We take loadings in a reproducing kernel Hilbert space (RKHS), leave the number of factors free and add a ridge penalty. The problem then has the same infimum as a convex problem. We characterize its minimizers among its stationary points, and the penalty determines the number of factors.

The loadings and the factors serve to estimate a conditional distribution, which we define first. The sum $h_0 := \sum_j \varphi_j\, F_j$ in~\eqref{eq:intro} is a function of the characteristics that is random through the factors $F_j$. We call $h_0$ the return function and its values $h_0(x_i)$ the noise-free returns. Thus~\eqref{eq:intro} reads $r_i = h_0(x_i) + \epsilon_i$. Suppose that $h_0$ is independent of the characteristics of the period. Then, for $n \in \N$ and characteristics $x'_1, \dots, x'_n$, the distribution of the random vector $(h_0(x'_1), \dots, h_0(x'_n))$ is the conditional distribution of the noise-free returns of $n$ assets, given that they have these characteristics. We call this distribution the target distribution. This paper estimates the target distribution from a panel, for every $n$ and all characteristics $x'_1, \dots, x'_n$, also for assets that are not in the panel.

We learn the loadings as functions in the RKHS $\Hh$ of a kernel $k$ on the space of the characteristics, together with the factors and the number of factors. A conditional factor model~\eqref{eq:intro} with loadings in $\Hh$ is a kernel conditional factor model (Definition~\ref{def:kcfm}). The kernel is chosen in advance. The linear kernel $k(z, z') = z^\top z'$ gives loadings that are linear in the characteristics, as in IPCA. For a regularization parameter $\lambda > 0$ we consider the problem
\begin{equation}\label{eq:introP}
\min_{d,\, (\varphi_j),\, (F_j)}\ \E\Bigl[\frac1M \sum_{i=1}^M \Bigl(r_i - \sum_{j=1}^d \varphi_j(x_i)\, F_j\Bigr)^2\Bigr] + \lambda \sum_{j=1}^d \bigl(\|\varphi_j\|_\Hh^2 + \E[F_j^2]\bigr)
\end{equation}
over all numbers $d$ of factors, all loadings $\varphi_j \in \Hh$ and all square integrable factors $F_j$. The expectation is taken under the distribution of the cross-section of one period, and we call~\eqref{eq:introP} the population problem. In the panel problem the expectation is replaced by the average over the $T$ periods of a panel, and the factor $F_j$ has one value $F_{t,j}$ for every period $t$. Section~\ref{sec:convex} gives the exact relation of~\eqref{eq:introP} to the least squares problem of IPCA.

The first term of the population problem~\eqref{eq:introP} depends on the loadings and the factors only through the random function $h = \sum_j \varphi_j\, F_j$. Among all loadings and factors with the same $h$, the smallest value of the penalty in~\eqref{eq:introP} is $2 \lambda\, \|h\|_{\So}$, where the trace norm $\|h\|_{\So}$ of $h$ is the sum of its singular values (Definition~\ref{def:rank}, Proposition~\ref{prop:cfm}). Hence~\eqref{eq:introP} has the same infimum as the convex problem
\begin{equation}\tag{P$_\lambda$}\label{eq:Pl}
\min_h\ \E\Bigl[\frac1M \sum_{i=1}^M \bigl(r_i - h(x_i)\bigr)^2\Bigr] + 2 \lambda\, \|h\|_{\So}
\end{equation}
over the random functions $h$ (Proposition~\ref{prop:convex}). Sections~\ref{sec:setup} to~\ref{sec:comp} treat a cross-section $(\bx, \br)$ of characteristics and returns, with any distribution that has finite second moments in the sense of condition~\cond{ass:K}. In Section~\ref{sec:acc} the returns are given by a kernel conditional factor model.

For the population problem, we show that the loadings and factors that attain the infimum in~\eqref{eq:introP} are characterized by three conditions (Theorem~\ref{prop:foc}). Two of them say that the factors and the loadings are the coefficients of two ridge regressions. For the linear kernel and $\lambda = 0$, these are the two regressions of the alternating least squares of IPCA, up to the two differences of Section~\ref{sec:convex}. The third condition is the inequality~\eqref{eq:managed} for the returns of portfolios. It separates the loadings and factors that attain the infimum in~\eqref{eq:introP} from the other points at which the alternation of the two regressions can stop. We also show that every minimizer of~\eqref{eq:Pl} has at most $c / \lambda^2$ factors, for a constant $c < \infty$ that does not depend on $\lambda$ (Theorem~\ref{thm:reg}).

For a panel, the convex problem is a minimization over one function in $\Hh$ for every period. We call a minimizer $(\hat h_1, \dots, \hat h_T)$ a kernel factor estimator. By a representer theorem (Theorem~\ref{thm:matrix}), every kernel factor estimator consists of functions in the span of the kernel functions at the characteristics of the panel. This reduces the convex problem to a matrix problem, a least squares problem with a trace norm penalty for a matrix with $T$ rows. The singular value decomposition of a minimizer of the matrix problem gives the loadings, the factors and their number. For a large panel we restrict the loadings to the span of the kernel functions at $m$ points, as in the Nystr\"om method \cite{WS, RCR}. The matrix then has $p \le m$ columns. The matrix problem uses the panel only through a vector in $\R^p$, a matrix in $\R^{p \times p}$ and a number for every period, so its size is the same for all numbers of assets. We solve it by a proximal gradient method, with a stopping rule from a lower bound for the minimum (Proposition~\ref{prop:gap}). We choose the regularization parameter $\lambda$ by cross-validation over the assets (Section~\ref{sec:cv}).

For assets with the characteristics $x'_1, \dots, x'_n$, the estimated conditional distribution is the empirical distribution of the $T$ vectors $(\hat h_t(x'_1), \dots, \hat h_t(x'_n))$, $t = 1, \dots, T$. Suppose that~\eqref{eq:Pl} has a unique minimizer $h_\lambda$, for which Proposition~\ref{prop:unique} gives a condition. We show that, for a fixed $\lambda$ and as $T \to \infty$, the kernel factor estimator converges almost surely (Theorem~\ref{thm:panel}). The estimated conditional distribution then converges almost surely to the distribution of $(h_\lambda(x'_1), \dots, h_\lambda(x'_n))$ in the Wasserstein distance of order $2$ (Theorem~\ref{thm:scen}). Both results hold for a stationary and ergodic sequence of cross-sections (condition~\cond{ass:E}), of which independent and identically distributed cross-sections are a case, and for every distribution of the number $M$ of assets. The mean and the second moments of the estimated conditional distribution converge as well. They enter a mean-variance analysis of portfolios of these assets.

The limit of the estimated conditional distribution differs from the target distribution, as the returns $r_i$ contain the noise $\epsilon_i$ and the penalty shrinks the factors of the minimizer $h_\lambda$. We measure the noise by the noise level $\lambda_{\max}(\be)$ of Definition~\ref{def:level}. We show that, for every $\lambda \ge \lambda_{\max}(\be)$, the mean squared distance between the fitted returns $h_\lambda(x_i)$ and the noise-free returns $h_0(x_i)$ of the assets of a period is at most a constant times $\lambda$. The same bound holds for the kernel factor estimator in the limit $T \to \infty$ (Proposition~\ref{prop:slow}, under~\cond{ass:E}). These bounds hold for every kernel. Under conditions~\cond{cond:N} and~\cond{ass:B} on the noise and the kernel, $\lambda$ can be of the order $M^{-1/2}$. Corollary~\ref{cor:sub} gives a bound for loadings in a subspace of $\Hh$, as in the Nystr\"om method.

Section~\ref{sec:sims} reports a simulation with three models whose return functions are not linear in the characteristics. The return function has four factors in model~1 and infinitely many in model~2. In model~3 the loading of a factor depends on a component of the characteristics that is common to all assets of the period (Remark~\ref{rem:components}). We compare the kernel factor estimator with IPCA with $K \le 3$ factors in $18$ cases, the three models with two standard deviations $s$ of the noise and three numbers $M$ of assets. In all $18$ cases the fitted returns of the kernel factor estimator have a smaller median distance to the noise-free returns, the median error, than those of IPCA with every $K$. The smallest median error of IPCA is between $1.06$ and $4.4$ times that of the kernel factor estimator, which in model~3 has a kernel that depends on this common component. With $\lambda = \lambda_*$, the noise level of Corollary~\ref{cor:sub}, the median error of the kernel factor estimator is below the bound of the corollary in all cases.

In summary, we make three contributions. First, we give a convex problem for conditional factor models with loadings in an RKHS and a number of factors that is not fixed in advance. We characterize the loadings and factors that attain the infimum in~\eqref{eq:introP} by two regressions and an inequality for the returns of portfolios, and we bound the number of factors of the minimizers of~\eqref{eq:Pl} (Theorems~\ref{prop:foc} and~\ref{thm:reg}). Second, a representer theorem in the sense of \cite{ABEV} reduces the problem for a panel to a matrix problem (Theorem~\ref{thm:matrix}). With the Nystr\"om method its size is the same for all numbers of assets, and we solve it by a proximal gradient method with a stopping rule (Algorithm~\ref{alg:pg}, Proposition~\ref{prop:gap}). Third, we show that the kernel factor estimator and the estimated conditional distribution converge almost surely as $T \to \infty$ for a fixed $\lambda$, if~\eqref{eq:Pl} has a unique minimizer (Theorems~\ref{thm:panel} and~\ref{thm:scen}). This holds for a stationary and ergodic sequence of cross-sections, for every distribution of the cross-section with~\cond{ass:K}. The proof compares the panel problem with~\eqref{eq:Pl} through their dual variables, by the ergodic theorem for the sequence of cross-sections. For returns that are given by a kernel conditional factor model, we also bound the mean squared distance between the fitted returns and the noise-free returns by a constant times $\lambda$, for $\lambda$ at least the noise level (Proposition~\ref{prop:slow}).

\phantomsection\label{sec:lit}%
Our paper is related to three strands of the literature. The first is on conditional factor models in asset pricing. The asymptotic theory of IPCA in \cite{KKPS} lets the number $M$ of assets and the number $T$ of periods grow jointly, for linear loadings and a fixed number of factors. Chen, Roussanov and Wang \cite{CRW} use basis functions of the characteristics for loadings that are not linear, and obtain the factors as principal components of managed portfolios. In contrast to \cite{KKPS} and \cite{CRW}, our loadings are functions in an RKHS, the penalty determines the number of factors, and $T$ grows for every distribution of $M$. Filipovic and Schneider \cite{FS} model the conditional mean and the conditional covariance matrix of the returns given the characteristics by one kernel, also for panels with a varying number of assets. The first two moments of our target distribution form such a kernel (Lemma~\ref{prop:target}\ref{prop:target:ii}). Filipovic and Schneider estimate the kernel directly, and we estimate the loadings and the factors.

The second strand is on least squares with a trace norm penalty. Fu, Gao, Su and Wang \cite{FGSW} and Chen \cite{Chen} estimate conditional factor models with many characteristics or basis functions in this way. Section~\ref{sec:paneldef} relates their estimators to the matrix problem~\eqref{eq:PG}. These papers study the recovery of a matrix of low rank that generates the data, as do the results on the consistency and the risk of trace norm minimization in \cite{Bach, BKF, NW}. Maurer and Pontil \cite{MP} bound the excess risk of trace norm regularization in multitask learning. Abernethy, Bach, Evgeniou and Vert \cite{ABEV} study operators with a trace norm penalty and their representer theorems. In contrast, Sections~\ref{sec:setup} to~\ref{sec:comp} treat a cross-section with any distribution that has finite second moments in the sense of condition~\cond{ass:K}, for a general kernel and a random number of assets.

The third strand concerns the factorized form of trace norm problems and their computation. For matrices, the identity of Proposition~\ref{prop:cfm}\ref{prop:cfm:iii} is \cite[Lemma~1]{SRJ}, and conditions under which a stationary point of a factorized problem solves the convex problem are known \cite{BM, JBAS}. In contrast to these conditions for matrices, Theorem~\ref{prop:foc} is for random functions with values in an RKHS, and its conditions are two regressions and an inequality for the returns of portfolios. For the computation we solve the convex matrix problem itself, by the proximal gradient method \cite{BT} with the thresholding of singular values \cite{CCS} and a stopping rule, where IPCA alternates on the factorized problem.

The remainder of the paper is structured as follows. Section~\ref{sec:setup} defines random functions and factor representations. Section~\ref{sec:kipca} treats the population problem, Section~\ref{sec:panel} the panel problem, its computation and the choice of $\lambda$, and Section~\ref{sec:comp} the limit $T \to \infty$. Section~\ref{sec:acc} treats returns that are given by a kernel conditional factor model: the distance between the fitted returns and the noise-free returns and the target distribution. Section~\ref{sec:sims} contains the simulation, and Section~\ref{sec:disc} concludes. Appendices~\ref{sec:proofs} to~\ref{sec:simdetails} contain the proofs, the standard lemmas and the details of the simulation. Appendix~\ref{sec:kernels} is a guide for the choice of the kernel, and Appendix~\ref{sec:added} gives a warm start for a panel to which periods are added.

\section{Random functions and factor representations}\label{sec:setup}

The object of Sections~\ref{sec:setup} to~\ref{sec:comp} is a cross-section $(\bx, \br)$ of characteristics and returns (Section~\ref{sec:kernel}). This section also defines random functions, their trace norm and factor representations.

\subsection{Kernel and cross-section}\label{sec:kernel}

Let $\X$ be a measurable space and $k : \X \times \X \to \R$ a measurable positive semidefinite
kernel with a separable RKHS $\Hh$ \cite{PR}. We write $k_z := k(\cdot, z) \in \Hh$ for the kernel function at $z \in \X$, so that
$f(z) = \langle f, k_z\rangle_\Hh$ for $f \in \Hh$. For $p \in \N = \{1, 2, \dots\}$, the \emph{linear kernel} on $\R^p$ is $k(z, z') := z^\top z'$. Its RKHS is $\Hh = \R^p$, where $f \in \R^p$ is the
function $z \mapsto z^\top f$. The identity matrix in $\R^{n \times n}$ is $I_n$, and the identity of $\Hh$ is $I$.

\phantomsection\label{sec:cross}%
Let $(\Omega, \mathcal F, \PP)$ be a probability space with the expectation $\E$, and $M : \Omega \to \N$ a random variable, the \emph{number of assets}. A
\emph{random vector in $\R^M$} is a measurable map from $\Omega$ to the disjoint union of the spaces $\R^n$, $n \in \N$, whose value
at $\omega$ lies in $\R^{M(\omega)}$ for all $\omega$. Random matrices with $M$ rows or $M$ columns and random elements of $\X^M$ are defined in the same way.

The \emph{cross-section} of a period is a pair $(\bx, \br)$. The \emph{characteristics} $\bx = (x_1, \dots, x_M)$ are a random element of
$\X^M$, and the \emph{returns} $\br = (r_1, \dots, r_M)^\top$ are a random vector in $\R^M$. In asset pricing, $r_i$ is the return of asset $i$ over the period in excess of the risk-free rate, and $x_i$ are the characteristics of asset $i$ that are known at the start of the period. Throughout, a return is an excess return in this sense. The index $i$ numbers the assets within the period, in an arbitrary order.

Throughout, equalities, inequalities and inclusions between random quantities, and conditions on the rank
of a random matrix, hold almost surely. The qualifier is omitted. For the convergence of a sequence of random
quantities the mode of convergence is always stated.

For $f \in \Hh$ let $f(\bx) := (f(x_1), \dots, f(x_M))^\top$, a random vector in $\R^M$. Let $k(\cdot, \bx^\top)$ be the random linear map from $\R^M$ to $\Hh$ with
\begin{equation}\label{eq:kx}
k(\cdot, \bx^\top)\, b := \sum_{i=1}^M b_i\, k_{x_i} , \qquad\text{so that}\qquad \langle k(\cdot, \bx^\top)\, b, f\rangle_\Hh = b^\top f(\bx) \quad\text{for } f \in \Hh .
\end{equation}
For the linear kernel on $\R^p$ we also write $\bx$ for the random matrix in
$\R^{M \times p}$ with the rows $x_1^\top, \dots, x_M^\top$. Then $f(\bx) = \bx\, f$ for $f \in \R^p$.

\phantomsection\label{sec:moment}%
For $n \in \N$ and $\bx' = (x'_1, \dots, x'_n) \in \X^n$ let
\[
\kappa(\bx') := \frac1n \sum_{i=1}^n k(x'_i, x'_i) ,
\]
and let $\kappa := \kappa(\bx)$, the average of $k(x_i, x_i)$ over the assets of the period. Throughout the paper we assume the condition
\begin{itemize}
\conditem{K}{ass:K} $\E\bigl[(1 + \kappa)\, M^{-1} \|\br\|^2\bigr] < \infty$.
\end{itemize}
For the linear kernel on $\R^p$, $\kappa = M^{-1} \sum_i \|x_i\|^2$.

\begin{remark}[Asset-specific and common components]\label{rem:components}
Let $\X = \Ya \times \Cc$ for measurable spaces $\Ya$ and $\Cc$, and suppose that $x_i = (y_i, \chi)$ for all $i \le M$, with a random element $\by := (y_1, \dots, y_M)$ of $\Ya^M$ and a random element $\chi$ of $\Cc$. We call $y_i$ the \emph{asset-specific characteristics} of asset $i$ and $\chi$ the \emph{common component} of the period. The common component $\chi$ can contain variables that are observed for the period, such as macroeconomic variables. It can also contain a measurable function of $\by$, such as the second moment matrix $M^{-1} \sum_{i \le M} y_i\, y_i^\top$ of the asset-specific characteristics $y_1, \dots, y_M$ of the period, for $\Ya = \R^p$. A loading $\varphi_j \in \Hh$ is a function of $(y, \chi) \in \Ya \times \Cc$. So if $\chi$ contains a function of $\by$, the loading $\varphi_j(y_i, \chi)$ of asset $i$ depends on the asset-specific characteristics $y_1, \dots, y_M$ of all assets of the period. All definitions and results of this paper apply to such characteristics. Appendix~\ref{sec:kernels} gives kernels on $\Ya \times \Cc$, and model~3 of Section~\ref{sec:sims} is an example.
\end{remark}

\subsection{Random functions}\label{sec:rf}

A \emph{random function} is an element $h$ of $L^2(\Omega; \Hh)$, that is, a measurable $h : \Omega \to \Hh$ with $\E[\|h\|_\Hh^2] < \infty$. For
$z \in \X$ we write $h(z)$ for the random variable $\omega \mapsto h(\omega)(z)$, and $h(\bx)$ for the random vector in $\R^M$ with the entries
$\omega \mapsto h(\omega)(x_i(\omega))$. Expectations of integrable maps from $\Omega$ to $\Hh$, such as $\E[h]$, are Bochner integrals.

For $f, g \in \Hh$ let $f \otimes g := \langle g, \cdot\rangle_\Hh\, f$, an operator on $\Hh$. Let $h$ be a random function. Its
\emph{second moment operator} is $C_h := \E[h \otimes h]$. By Lemma~\ref{lem:Z}, it is a symmetric trace class operator on $\Hh$ with
$\langle f, C_h f\rangle_\Hh = \E[\langle h, f\rangle_\Hh^2] \ge 0$ for $f \in \Hh$, and $\tr C_h = \E[\|h\|_\Hh^2]$. The \emph{rank} of $h$ is $\rk h := \rk C_h \in \{0, 1, \dots, \infty\}$. By the same lemma, the random function $h$ has
a \emph{singular value decomposition}
\begin{equation}\label{eq:svd}
h = \sum_{j=1}^{\rk h} \sigma_j\, u_j\, v_j , \qquad \sigma_1 \ge \sigma_2 \ge \dots > 0,
\end{equation}
with $(u_j)$ orthonormal in $\Hh$, $(v_j)$ orthonormal in $L^2(\Omega)$, and convergence in $L^2(\Omega; \Hh)$. This is the Karhunen-Lo\`eve expansion of $h$ as a
random element of $\Hh$, without centering. By Lemma~\ref{lem:Z}\ref{lem:Z:b}, the numbers $\sigma_j$ are the singular values of the operator $v \mapsto \E[v\, h]$ from $L^2(\Omega)$ to $\Hh$, so they do
not depend on the decomposition, and $C_h = \sum_j \sigma_j^2\, u_j \otimes u_j$. Throughout, for $d \in \{0, 1, \dots, \infty\}$, $j \le d$ stands for $j \in \N$ with $j \le d$. For $d = \infty$ these are all $j \in \N$.

\begin{definition}[Singular values, trace norm]\label{def:rank}
Let $h$ be a random function with a singular value decomposition~\eqref{eq:svd}. Its
\emph{singular values} are $\sigma_j(h) := \sigma_j$ for $j \le \rk h$ and $\sigma_j(h) := 0$ for $j > \rk h$. Its \emph{trace norm} is
$\|h\|_{\So} := \sum_j \sigma_j(h) \in [0, \infty]$.
\end{definition}

By Lemma~\ref{lem:Z}\ref{lem:Z:b}, $\|h\|_{\So} = \tr C_h^{1/2}$, and $\sigma_1(h)^2$ is the largest eigenvalue of $C_h$.

\subsection{Factor representations and the trace norm}\label{sec:cfm}

Let $d \in \{0, 1, \dots, \infty\}$, and let $\varphi_j \in \Hh$ and $F_j \in L^2(\Omega)$, for $j \in \N$ with $j \le d$, be such that
\begin{equation}\label{eq:finite}
\sum_{j=1}^d \|\varphi_j\|_\Hh^2 < \infty \qquad\text{and}\qquad \sum_{j=1}^d \E[F_j^2] < \infty .
\end{equation}
Then the series $\sum_{j=1}^d \varphi_j\, F_j$ converges in $L^2(\Omega; \Hh)$, and almost surely in $\Hh$ (Lemma~\ref{lem:series}).

\begin{definition}[Factor representation]\label{def:cfm}
A \emph{factor representation} is a random function $h$ of the form
\begin{equation}\label{eq:fr}
h = \sum_{j=1}^d \varphi_j\, F_j
\end{equation}
for some $d \in \{0, 1, \dots, \infty\}$ and some $\varphi_j \in \Hh$ and $F_j \in L^2(\Omega)$, $j \le d$, with~\eqref{eq:finite}. The functions $\varphi_j$ are \emph{loadings} and the random variables $F_j$ are \emph{factors} of $h$. The \emph{number of factors} of $h$ is the smallest $d$ for which $h$ has the form~\eqref{eq:fr}.
\end{definition}

For $d = 0$ the sum~\eqref{eq:fr} is $0$. For a factor representation~\eqref{eq:fr}, the entries of $h(\bx)$ are $h(x_i) = \sum_{j=1}^d \varphi_j(x_i)\, F_j$ for $i \le M$ (Lemma~\ref{lem:series}). So $\varphi_j(x_i)$ is the loading of asset $i$ on the factor $F_j$. The factors need not have the mean $0$, and $\E[h(z)] = \sum_j \varphi_j(z)\, \E[F_j]$ for $z \in \X$.

\begin{definition}[Ridge penalty, balanced loadings and factors]\label{def:balanced}
The \emph{ridge penalty} of loadings and factors with~\eqref{eq:finite} is the number
\begin{equation}\label{eq:ridge}
\sum_{j=1}^d \|\varphi_j\|_\Hh^2 + \sum_{j=1}^d \E[F_j^2] .
\end{equation}
For a random function $h$ with $\|h\|_{\So} < \infty$ and a singular value decomposition~\eqref{eq:svd}, the loadings and factors
\[
\varphi_j := \sigma_j^{1/2} u_j \qquad\text{and}\qquad F_j := \sigma_j^{1/2} v_j , \qquad j \le \rk h ,
\]
are \emph{balanced loadings and factors} of $h$. They satisfy~\eqref{eq:finite}, as $\sum_j \sigma_j = \|h\|_{\So} < \infty$, and $h = \sum_j \varphi_j\, F_j$ by~\eqref{eq:svd}.
\end{definition}

By~\eqref{eq:svd}, balanced loadings are orthogonal in $\Hh$, balanced factors are orthogonal in $L^2(\Omega)$, and $\|\varphi_j\|_\Hh^2 = \E[F_j^2] = \sigma_j$ for $j \le \rk h$. They depend on the choice of the singular value decomposition.

\begin{proposition}[Factor representations and the trace norm]\label{prop:cfm}
Let $h$ be a random function with a singular value decomposition~\eqref{eq:svd}.
\begin{thmlist}
\item\label{prop:cfm:i} $h$ is a factor representation if and only if $\|h\|_{\So} < \infty$.
\end{thmlist}
Let $h$ be a factor representation.
\begin{thmlist}[resume]
\item\label{prop:cfm:ii} Let $d \in \{0, 1, \dots, \infty\}$. Then $h$ has the form~\eqref{eq:fr} with $d$ loadings and factors if and only if $d \ge \rk h$. So the number of factors of
$h$ is $\rk h$.
\item\label{prop:cfm:iii} $2\, \|h\|_{\So}$ is the minimum of the ridge penalty~\eqref{eq:ridge} over all loadings and factors of $h$. It is attained by balanced loadings and factors of $h$.
\end{thmlist}
\end{proposition}

For a matrix $A$, let $\|A\|_*$ be its trace norm, the sum of its singular values, which is also called its nuclear norm, and $\|A\|_F$ its Frobenius norm. The analogue of Proposition~\ref{prop:cfm}\ref{prop:cfm:iii} for matrices is the identity $2 \|A\|_* = \min \{ \|B\|_F^2 + \|C\|_F^2 : A = B C^\top \}$ of \cite[Lemma~1]{SRJ}.

\section{Population problem}\label{sec:kipca}

This section treats the population problem~\eqref{eq:introP}, the problem for the distribution of one period. We reformulate it as the convex problem~\eqref{eq:Pl}, characterize the minimizers of~\eqref{eq:introP}, and bound the number of factors of the minimizers of~\eqref{eq:Pl}. Problem~\eqref{eq:Pl} has a unique minimizer under condition~\cond{cond:Rl} of Section~\ref{sec:unique} (Proposition~\ref{prop:unique}). For the linear kernel on $\R^p$ this condition holds if the matrix $\bx$ of the characteristics has rank $p$.

\subsection{Population problem and convex reformulation}\label{sec:convex}

\begin{definition}[Population problem]\label{def:kipca}
Let $\lambda > 0$. The \emph{population problem} with the regularization parameter $\lambda$ is problem~\eqref{eq:introP}, where the minimization is over all $d \in \{0, 1, \dots, \infty\}$ and all loadings $\varphi_j \in \Hh$ and factors $F_j \in L^2(\Omega)$, $j \le d$, with~\eqref{eq:finite}. A minimizer of~\eqref{eq:introP} consists of such loadings and factors that attain the infimum.
\end{definition}

For the linear kernel on $\R^p$, $\lambda = 0$ and a number $d$ of factors that is fixed in advance, \eqref{eq:introP} is the least squares problem of IPCA \cite{KPS} for the distribution of one period, with two differences. Problem~\eqref{eq:introP} gives every period the same weight, where \cite{KPS} gives every observation of a panel the same weight, which is the case $\mu_i = 1$ of Remark~\ref{rem:weights}. Problem~\eqref{eq:introP} also has no intercept, where \cite{KPS} allows an intercept that is linear in the characteristics.

Suppose that there is no penalty ($\lambda = 0$) and that the number $d$ of factors is not fixed. Then problem~\eqref{eq:introP} for a panel (Definition~\ref{def:panel}) is a separate least squares fit to the returns of every period, as every period can have a loading and a factor of its own. With the penalty, the factor representation of a minimizer of~\eqref{eq:introP} has finitely many factors, with the bound~\eqref{eq:dbound} (Theorem~\ref{thm:reg}).

For loadings and factors with~\eqref{eq:finite}, the first term of the objective of~\eqref{eq:introP} depends on them only through their factor representation $h = \sum_j \varphi_j\, F_j$. It is the first term of the objective of~\eqref{eq:Pl}.

For a fixed $d \in \{1, 2, \dots, \infty\}$, the objective of~\eqref{eq:introP} is not jointly convex in the loadings and the factors, unless $\kappa = 0$ (Lemma~\ref{lem:convex}\ref{lem:convex:ii}). By Proposition~\ref{prop:cfm}\ref{prop:cfm:iii}, the smallest value of the penalty of~\eqref{eq:introP} over the loadings and factors of a given factor representation $h$ is $2 \lambda\, \|h\|_{\So}$. For
$\lambda > 0$ this leads to problem~\eqref{eq:Pl}, where the minimization is over all $h \in L^2(\Omega; \Hh)$. Its objective is convex in $h$ (Lemma~\ref{lem:convex}\ref{lem:convex:i}), and by Proposition~\ref{prop:cfm}\ref{prop:cfm:i} it is finite only at factor representations.

\begin{proposition}[Convex reformulation]\label{prop:convex}
Let $\lambda > 0$.
\begin{thmlist}
\item\label{prop:convex:i} The infimum in~\eqref{eq:introP} is the infimum in~\eqref{eq:Pl}.
\item\label{prop:convex:ii} Let $d \in \{0, 1, \dots, \infty\}$. Loadings $\varphi_j$ and factors $F_j$, $j \le d$, with~\eqref{eq:finite} are a minimizer of~\eqref{eq:introP} if and only if their factor representation $h = \sum_j \varphi_j\, F_j$ is a minimizer of~\eqref{eq:Pl} and their ridge penalty~\eqref{eq:ridge} is $2\, \|h\|_{\So}$.
\item\label{prop:convex:iii} Problem~\eqref{eq:Pl} has a minimizer. All minimizers $h$ have the same values $h(\bx)$ and the same trace norm.
\end{thmlist}
\end{proposition}

\phantomsection\label{def:sol}%
By Proposition~\ref{prop:convex}\ref{prop:convex:iii}, the random vector $\bar\br_\lambda := h(\bx)$ in $\R^M$ is the same for all minimizers $h$ of~\eqref{eq:Pl}. We call $\bar\br_\lambda$ the \emph{fitted returns}. The balanced loadings and factors of a minimizer of~\eqref{eq:Pl} are a minimizer of~\eqref{eq:introP}, by Propositions~\ref{prop:cfm}\ref{prop:cfm:iii} and~\ref{prop:convex}\ref{prop:convex:ii}.

\begin{remark}[Weights]\label{rem:weights}
Let $\mu_1, \dots, \mu_M \ge 0$ be weights that are measurable functions of the characteristics $\bx$, and consider problem~\eqref{eq:Pl} with $\sum_{i=1}^M \mu_i\, (r_i - h(x_i))^2$ in place of the average $M^{-1} \sum_{i=1}^M (r_i - h(x_i))^2$. The weighted sum is this average for the returns $(M \mu_i)^{1/2}\, r_i$ and the values $(M \mu_i)^{1/2}\, h(x_i)$. The functions $(u, z) \mapsto u\, f(z)$, $f \in \Hh$, form the RKHS of the kernel $((u, z), (u', z')) \mapsto u\, u'\, k(z, z')$ on $\R \times \X$, with the norm of $f$ \cite[Theorem~5.11]{PR}, as the RKHS of the kernel $u\, u'$ on $\R$ is spanned by the function $u \mapsto u$, of norm $1$ \cite[Proposition~2.19]{PR}. So the weighted problem is problem~\eqref{eq:Pl} for this kernel and the cross-section with the returns $(M \mu_i)^{1/2}\, r_i$ and the characteristics $((M \mu_i)^{1/2}, x_i)$. Condition~\cond{ass:K} for this cross-section reads
\[
\E\Bigl[\Bigl(1 + \sum_{i=1}^M \mu_i\, k(x_i, x_i)\Bigr) \sum_{i=1}^M \mu_i\, r_i^2\Bigr] < \infty ,
\]
and under it the results of this paper apply to this cross-section. Examples are $\mu_i = 1 / M$, which gives problem~\eqref{eq:Pl} itself, and $\mu_i = 1$, which gives every observation of a panel the same weight. A further example is $\mu_i$ equal to $1 / M$ times the inverse of the squared volatility of asset $i$, if the volatilities are positive and among the characteristics.
\end{remark}

\subsection{Minimizers of the population problem}\label{sec:als}

\phantomsection\label{def:portfolio}%
Let $w$ be a random vector in $\R^M$ that is a measurable function of the characteristics $\bx$. The \emph{portfolio with the weights $w$} has the return $w^\top \br$. For $f \in \Hh$, the portfolio with the weights $M^{-1} f(\bx)$ is the portfolio \emph{managed by} $f$. For the linear kernel on $\R^p$, the \emph{managed portfolios} of \cite{KPS} are the portfolios managed by the coordinate functions $z \mapsto z_l$, $l \le p$. Their returns are the entries of the random vector $M^{-1} \bx^\top \br$ in $\R^p$.

Let $\lambda > 0$ and $d \in \{0, 1, \dots, \infty\}$, and let $\varphi_j \in \Hh$ and $F_j \in L^2(\Omega)$, $j \le d$, be loadings and factors with~\eqref{eq:finite}. Let
\begin{equation}\label{eq:phiphi}
\varphi(\bx)\, \varphi(\bx)^\top := \Bigl(\sum_{j=1}^d \varphi_j(x_i)\, \varphi_j(x_l)\Bigr)_{i, l \le M} ,
\end{equation}
a random matrix in $\R^{M \times M}$. The series converges absolutely, as $\sum_j \varphi_j(z)^2 \le k(z, z) \sum_j \|\varphi_j\|_\Hh^2$ for $z \in \X$. For $d \in \N$ the matrix is the product of the random matrix $\varphi(\bx) := (\varphi_j(x_i))_{i \le M,\, j \le d}$ and its transpose, and for $d = 0$ it is the zero matrix.

\begin{theorem}[Minimizers of the population problem]\label{prop:foc}
Let $\lambda > 0$ and $d \in \{0, 1, \dots, \infty\}$, and let $\varphi_j$ and $F_j$, $j \le d$, be loadings and factors with~\eqref{eq:finite} and the factor representation $h := \sum_j \varphi_j\, F_j$. Consider the three conditions
\begin{align}
F_j &= \varphi_j(\bx)^\top \bigl(\varphi(\bx)\, \varphi(\bx)^\top + \lambda M I_M\bigr)^{-1} \br && \text{for all } j \le d , \label{eq:Fstep} \\
\lambda\, \varphi_j &= \E\Bigl[F_j\, \frac1M\, k(\cdot, \bx^\top)\, \bigl(\br - h(\bx)\bigr)\Bigr] && \text{for all } j \le d , \label{eq:Lstep} \\
\E\Bigl[\Bigl(\frac1M\, f(\bx)^\top \bigl(\br - h(\bx)\bigr)\Bigr)^2\Bigr] &\le \lambda^2\, \|f\|_\Hh^2 && \text{for all } f \in \Hh . \label{eq:managed}
\end{align}
If~\eqref{eq:Fstep} holds, then the expectation in~\eqref{eq:Lstep} exists. Condition~\eqref{eq:Lstep} is stated only in this case.
\begin{thmlist}
\item\label{prop:foc:i} The loadings and factors are a minimizer of~\eqref{eq:introP} if and only if~\eqref{eq:Fstep}, \eqref{eq:Lstep} and~\eqref{eq:managed} hold.
\item\label{prop:foc:ii} Condition~\eqref{eq:Fstep} holds if and only if the factors $F_j$ minimize the objective of~\eqref{eq:introP} over the factors, for the loadings $\varphi_j$. If~\eqref{eq:Fstep} holds, then~\eqref{eq:Lstep} holds if and only if the loadings $\varphi_j$ minimize the objective of~\eqref{eq:introP} over the loadings, for the factors $F_j$.
\item\label{prop:foc:iii} If~\eqref{eq:Fstep} and~\eqref{eq:Lstep} hold, then $\E[F_j F_l] = \langle \varphi_j, \varphi_l\rangle_\Hh$ for all $j, l \le d$, and equality holds in~\eqref{eq:managed} for $f = \varphi_j$, $j \le d$.
\end{thmlist}
\end{theorem}

The two minimizations of Theorem~\ref{prop:foc}\ref{prop:foc:ii} are ridge regressions. The first regresses the returns $\br$ on the values of the loadings at $\bx$, for every realization of the cross-section. The second regresses all returns on the factors. If~\eqref{eq:Fstep} holds, every factor $F_j$ is the return of the portfolio with the weights $\bigl(\varphi(\bx)\, \varphi(\bx)^\top + \lambda M I_M\bigr)^{-1} \varphi_j(\bx)$. An alternation between the two ridge regressions can stop only at loadings and factors with~\eqref{eq:Fstep} and~\eqref{eq:Lstep}. By Theorem~\ref{prop:foc}\ref{prop:foc:i}, among these loadings and factors exactly those with~\eqref{eq:managed} are minimizers of~\eqref{eq:introP}. The random variable under the square in~\eqref{eq:managed} is the return of the portfolio managed by $f$ minus its return if the returns $\br$ are replaced by the values $h(\bx)$.

Let $k$ be the linear kernel on $\R^p$ and $d \in \N$. Let $\Gamma \in \R^{p \times d}$ be the matrix with the columns $\varphi_j \in \R^p$, and $F := (F_1, \dots, F_d)^\top$. Then~\eqref{eq:Fstep} reads
\begin{equation}\label{eq:FstepLin}
F = \bigl(\Gamma^\top \bx^\top \bx\, \Gamma + \lambda M I_d\bigr)^{-1}\, \Gamma^\top \bx^\top \br ,
\end{equation}
and~\eqref{eq:Lstep} reads
\begin{equation}\label{eq:LstepLin}
\lambda\, \Gamma + \E\Bigl[\frac1M\, \bx^\top \bx\, \Gamma\, F F^\top\Bigr] = \E\Bigl[\frac1M\, \bx^\top \br\, F^\top\Bigr] .
\end{equation}
With $\lambda = 0$, the equations~\eqref{eq:FstepLin} and~\eqref{eq:LstepLin} are the two regressions of the alternating least squares of IPCA \cite{KPS}, \cite[Algorithm~1]{KKPS}. Here they are stated for the distribution of one period, and up to the two differences of Section~\ref{sec:convex}. Example~\ref{ex:managed}\ref{ex:managed:i} and~\ref{ex:managed:ii} give the minimizer of~\eqref{eq:Pl} and the two regressions in closed form.

Let
\begin{equation}\label{eq:adef}
a := \frac1M\, k(\cdot, \bx^\top)\, \br .
\end{equation}
By~\eqref{eq:kx}, $\langle a, f\rangle_\Hh = M^{-1} f(\bx)^\top \br$ is the return of the portfolio managed by $f \in \Hh$. For the linear kernel on $\R^p$, $a$ is the vector of the returns of the managed portfolios. By~\cond{ass:K}, $a$ is a random function (Lemma~\ref{lem:S}). For $d = 0$ the conditions~\eqref{eq:Fstep} and~\eqref{eq:Lstep} are empty, the factor representation is $h = 0$, and the random variable under the square in~\eqref{eq:managed} is the return $\langle a, f\rangle_\Hh$ of the portfolio managed by $f$. Let
\begin{equation}\label{eq:lmax}
\lambda_{\max} := \sup \Bigl\{ \E\bigl[(M^{-1} f(\bx)^\top \br)^2\bigr]^{1/2} : f \in \Hh,\ \|f\|_\Hh \le 1 \Bigr\} .
\end{equation}
We call $\lambda_{\max}$ the \emph{threshold} of the cross-section $(\bx, \br)$. It is the largest root mean square return of a portfolio managed by a function $f$ with $\|f\|_\Hh \le 1$. As $\langle f, C_a f\rangle_\Hh = \E[\langle a, f\rangle_\Hh^2]$, it is the largest singular value $\sigma_1(a)$ of $a$, and it is finite. For the linear kernel on $\R^p$, $\lambda_{\max}^2$ is the largest eigenvalue of the second moment matrix $\E[a\, a^\top]$.

\begin{corollary}[Threshold]\label{cor:zero}
Let $\lambda > 0$. The function $0$ is a minimizer of~\eqref{eq:Pl} if and only if $\lambda \ge \lambda_{\max}$. It is then the unique minimizer.
\end{corollary}

So for $\lambda_{\max} > 0$ the threshold is the smallest regularization parameter for which the minimizer of~\eqref{eq:Pl} has no factor. For $\lambda < \lambda_{\max}$ the loadings and factors with $d = 0$ satisfy~\eqref{eq:Fstep} and~\eqref{eq:Lstep} and violate~\eqref{eq:managed}. Hence~\eqref{eq:Fstep} and~\eqref{eq:Lstep} alone do not characterize the minimizers of~\eqref{eq:introP}.

\subsection{Number of factors}\label{sec:number}

\begin{definition}[Dual variable]\label{def:gamma}
Let $\lambda > 0$. The \emph{dual variable} of a factor representation $h$ is the measurable map from $\Omega$ to $\Hh$
\begin{equation}\label{eq:gamma}
\gamma := \frac{1}{\lambda M}\, k(\cdot, \bx^\top)\, \bigl(\br - h(\bx)\bigr) .
\end{equation}
The dual variable of the minimizers of~\eqref{eq:Pl} is denoted by $\gamma_\lambda$. It is~\eqref{eq:gamma} with the fitted returns $\bar\br_\lambda$ in place of $h(\bx)$, and it is a random function with $\sigma_1(\gamma_\lambda) \le 1$ (Lemma~\ref{lem:sol}\ref{lem:sol:b} and~\ref{lem:sol:c}). Let\phantomsection\label{def:loading}
\begin{equation}\label{eq:Llambda}
\Ll_\lambda := \ker(I - C_{\gamma_\lambda}) \subseteq \Hh
\end{equation}
be the eigenspace of the second moment operator $C_{\gamma_\lambda}$ for the eigenvalue $1$, with $\Ll_\lambda = \{0\}$ if $1$ is not an eigenvalue, and let $d_\lambda := \dim \Ll_\lambda$ be its dimension.
\end{definition}

Let $h$ be a minimizer of~\eqref{eq:Pl}. By~\eqref{eq:kx}, $\lambda\, \langle \gamma_\lambda, f\rangle_\Hh = M^{-1} f(\bx)^\top (\br - h(\bx))$ for $f \in \Hh$. This is the return of the portfolio managed by $f$ for the returns $\br - h(\bx)$, and the random variable under the square in~\eqref{eq:managed}. Its second moment is $\lambda^2\, \langle f, C_{\gamma_\lambda} f\rangle_\Hh$, which is at most $\lambda^2\, \|f\|_\Hh^2$ as $\sigma_1(\gamma_\lambda) \le 1$. So for the returns $\br - h(\bx)$, every portfolio managed by a function $f$ with $\|f\|_\Hh \le 1$ has a root mean square return of at most $\lambda$. The space $\Ll_\lambda$ consists of the functions $f$ for which this root mean square return is $\lambda\, \|f\|_\Hh$, that is, for which equality holds in~\eqref{eq:managed}.

\begin{theorem}[Number of factors]\label{thm:reg}
Let $\lambda > 0$.
\begin{thmlist}
\item\label{thm:reg:i} The dimension $d_\lambda$ of the space $\Ll_\lambda$ of~\eqref{eq:Llambda} satisfies
\begin{equation}\label{eq:dbound}
d_\lambda \ \le\ \E\bigl[\|\gamma_\lambda\|_\Hh^2\bigr] \ \le\ \frac{1}{\lambda^2}\, \E\Bigl[\frac{\kappa}{M}\, \|\br - \bar\br_\lambda\|^2\Bigr] \ \le\ \frac{1}{\lambda^2}\, \E\Bigl[\frac{\kappa}{M}\, \|\br\|^2\Bigr] < \infty .
\end{equation}
\item\label{thm:reg:ii} Let $h$ be a minimizer of~\eqref{eq:Pl} with balanced loadings $\varphi_j$ and factors $F_j$. Then $\varphi_j \in \Ll_\lambda$ for all
$j \le \rk h$. Hence $h$ has at most $d_\lambda$ factors.
\end{thmlist}
\end{theorem}

Let $d \in \N$ with $d \ge d_\lambda$, and let $h$ be a minimizer of~\eqref{eq:Pl}, which exists by Proposition~\ref{prop:convex}\ref{prop:convex:iii}. By Theorem~\ref{thm:reg}\ref{thm:reg:ii}, $h$ has at most $d$ factors. Its balanced loadings and factors, completed by loadings and factors that are $0$, are a minimizer of~\eqref{eq:introP} by Propositions~\ref{prop:cfm}\ref{prop:cfm:iii} and~\ref{prop:convex}\ref{prop:convex:ii}. Hence the infimum in~\eqref{eq:introP} does not change if the number of factors is fixed at $d$, as in IPCA. Example~\ref{ex:managed}\ref{ex:managed:iii} gives the space $\Ll_\lambda$ in closed form.

\subsection{Uniqueness}\label{sec:unique}

Two minimizers of~\eqref{eq:Pl} have the same values at $\bx$ (Proposition~\ref{prop:convex}\ref{prop:convex:iii}), but they can differ as functions on $\X$. Let $\lambda > 0$, and consider the condition
\begin{itemize}
\conditem{R$_\lambda$}{cond:Rl} The random linear map $f \mapsto f(\bx)$ from $\Ll_\lambda$ to $\R^M$ is injective.
\end{itemize}
For $d_\lambda \ge 1$ and a basis $f_1, \dots, f_{d_\lambda}$ of $\Ll_\lambda$, condition~\cond{cond:Rl} says that the random matrix $(f_j(x_i))_{i \le M,\, j \le d_\lambda}$ has rank $d_\lambda$. It requires $M \ge d_\lambda$.

\begin{proposition}[Uniqueness of the minimizer]\label{prop:unique}
Let $\lambda > 0$. If~\cond{cond:Rl} holds, then~\eqref{eq:Pl} has a unique minimizer.
\end{proposition}

Condition~\cond{cond:Rl} holds if the random linear map $f \mapsto f(\bx)$ from $\Hh$ to $\R^M$ is injective. For the linear kernel on $\R^p$ this is the case if and only if the random matrix $\bx$ has rank $p$.

\begin{remark}[Common component]\label{rem:common}
Suppose that $x_i = (y_i, \chi)$ with a common component $\chi$ (Remark~\ref{rem:components}), and that $\Hh$ contains two linearly independent functions $g_1$ and $g_2$ of $\chi$ alone. Then $g_j(x_i) = g_j(x_1)$ for all $i \le M$ and $j = 1, 2$, so the function $g_1(x_1)\, g_2 - g_2(x_1)\, g_1$ is $0$ at $x_1, \dots, x_M$. It is not the function $0$ unless $g_1(x_1) = g_2(x_1) = 0$, and in this case $g_1$ is $0$ at $x_1, \dots, x_M$. Hence the map $f \mapsto f(\bx)$ from $\Hh$ to $\R^M$ is not injective. Condition~\cond{cond:Rl} concerns the functions in $\Ll_\lambda$ only. By the same argument it does not hold if $\Ll_\lambda$ contains $g_1$ and $g_2$.
\end{remark}

\subsection{Example}\label{sec:example}

\begin{example}[Linear kernel and orthonormal characteristics]\label{ex:managed}
Let $\lambda > 0$, let $k$ be the linear kernel on $\R^p$, and suppose that $\bx^\top \bx = M I_p$. Then the second moment matrix $M^{-1} \sum_i x_i\, x_i^\top$ of the characteristics of the period is the identity, and $M \ge p$. Let $a = \sum_j \rho_j\, u_j\, v_j$ be a singular value decomposition~\eqref{eq:svd} of the vector $a$ of~\eqref{eq:adef}. The $u_j$ are orthonormal eigenvectors of the second moment matrix $\E[a\, a^\top]$ for the eigenvalues $\rho_j^2$, and $\rho_j v_j = u_j^\top a$ is the return of the portfolio managed by $u_j$. Hence the $u_j^\top a$ are the principal components of the returns of the managed portfolios, without centering.
\begin{thmlist}
\item\label{ex:managed:i} The threshold~\eqref{eq:lmax} is $\rho_1$ if $a \ne 0$. As $\bx$ has rank $p$, condition~\cond{cond:Rl} holds, and~\eqref{eq:Pl} has a unique minimizer by Proposition~\ref{prop:unique}. It is
\[
h_\lambda = \sum_{j\, :\, \rho_j > \lambda} (\rho_j - \lambda)\, u_j\, v_j = \sum_{j\, :\, \rho_j > \lambda} \Bigl(1 - \frac{\lambda}{\rho_j}\Bigr)\, u_j\, (u_j^\top a) .
\]
This is the soft thresholding of the singular values $\rho_j$ at $\lambda$.
\item\label{ex:managed:ii} For $d \in \N$, a matrix $\Gamma \in \R^{p \times d}$ of loadings and factors $F = (F_1, \dots, F_d)^\top$, the equations~\eqref{eq:FstepLin} and~\eqref{eq:LstepLin} read
\[
F = \bigl(\Gamma^\top \Gamma + \lambda I_d\bigr)^{-1}\, \Gamma^\top a \qquad\text{and}\qquad \Gamma = \E\bigl[a\, F^\top\bigr]\, \bigl(\E[F F^\top] + \lambda I_d\bigr)^{-1} .
\]
\item\label{ex:managed:iii} The space $\Ll_\lambda$ of~\eqref{eq:Llambda} is the span of the $u_j$ with $\rho_j \ge \lambda$, and $d_\lambda$ is the number of the $j$ with $\rho_j \ge \lambda$. So $\rk h_\lambda = d_\lambda$ if and only if no $\rho_j$ equals $\lambda$.
\end{thmlist}
\end{example}

For characteristics with a second moment matrix that is the identity in every period, IPCA is the singular value decomposition of the managed portfolios, by \cite[footnote~9]{KKPS}. There the number of factors is fixed, and the decomposition is cut after this number of terms. In Example~\ref{ex:managed}\ref{ex:managed:i} the penalty replaces this cut by the soft thresholding.

\section{Panel problem and computation}\label{sec:panel}

For estimation, a panel of $T$ periods takes the place of the distribution of one period. This section states the panel problem and the convex problem~\eqref{eq:PlT}, whose minimizers are the kernel factor estimators. A representer theorem reduces~\eqref{eq:PlT} to a matrix problem, which we solve by a proximal gradient method. We choose the regularization parameter $\lambda$ by cross-validation over the assets.

\subsection{Panel and matrix problem}\label{sec:paneldef}

A panel consists of the first $T$ periods of a sequence of cross-sections. The sequence is constructed from the cross-section $(\bx, \br)$ and one map on $\Omega$. Let $\tau : \Omega \to \Omega$ be a measurable map, and $\tau^t$ its $t$-fold composition for $t \in \N$. For $t \in \N$ let
\[
M_t := M \circ \tau^t, \qquad \bx_t := \bx \circ \tau^t = (x_{t,1}, \dots, x_{t,M_t}), \qquad \br_t := \br \circ \tau^t = (r_{t,1}, \dots, r_{t,M_t})^\top .
\]
These are the number of assets, the characteristics and the returns of \emph{period} $t$. If $\tau$ preserves $\PP$, every period has the distribution of the cross-section $(\bx, \br)$. For a factor representation $h = \sum_j \varphi_j\, F_j$, the random function $h \circ \tau^t = \sum_j \varphi_j\, (F_j \circ \tau^t)$ then has the same loadings in
every period, and the factors $F_j \circ \tau^t$ of period $t$.

Let $T \in \N$. The \emph{panel} of length $T$ consists of $(\bx_t, \br_t)$, $t = 1, \dots, T$. Let $\PP_T$ be the uniform distribution on $\{1, \dots, T\}$. For
fixed $\omega \in \Omega$, the maps $t \mapsto \bx_t(\omega)$ and $t \mapsto \br_t(\omega)$ are a cross-section on the probability space $(\{1, \dots, T\}, \PP_T)$ in the
sense of Section~\ref{sec:cross}, and~\cond{ass:K} holds for it. Hence all definitions and results of Sections~\ref{sec:setup} and~\ref{sec:kipca} apply to it. A random function
on this probability space is a tuple $(f_1, \dots, f_T) \in \Hh^T$, and a random variable is a vector in $\R^T$. Every tuple is a factor representation with at most $T$ factors (Lemma~\ref{lem:gram}).

\phantomsection\label{sec:panelkipca}%
\begin{definition}[Panel problem]\label{def:panel}
Let $\lambda > 0$ and $T \in \N$. The \emph{panel problem} of length $T$ with the regularization parameter $\lambda$ is problem~\eqref{eq:introP} for the cross-section $t \mapsto (\bx_t, \br_t)$ on $(\{1, \dots, T\}, \PP_T)$.
\end{definition}

In the panel problem the expectation is the average over the $T$ periods, and a factor is a vector $(F_{1,j}, \dots, F_{T,j}) \in \R^T$. For this cross-section, problem~\eqref{eq:Pl} is
\begin{equation}\tag{P$_{\lambda, T}$}\label{eq:PlT}
\min_{(f_1, \dots, f_T) \in \Hh^T}\ \frac1T \sum_{t=1}^T \frac{1}{M_t} \|\br_t - f_t(\bx_t)\|^2 + 2 \lambda\, \|(f_1, \dots, f_T)\|_{\So} .
\end{equation}
Here the trace norm is that of the tuple as a random function on $(\{1, \dots, T\}, \PP_T)$. It is $T^{-1/2}$ times the sum of the square roots of the eigenvalues of the Gram matrix $(\langle f_s, f_t\rangle_\Hh)_{s, t \le T}$ (Lemma~\ref{lem:gram}). By Proposition~\ref{prop:convex}\ref{prop:convex:iii}, problem~\eqref{eq:PlT} has a minimizer, and all minimizers $(f_1, \dots, f_T)$ have the same values $f_t(\bx_t)$, $t \le T$. We call a minimizer a \emph{kernel factor estimator} and write it $(\hat h_1, \dots, \hat h_T)$. It depends on $\omega$, $T$ and $\lambda$, which the notation omits. We call $\hat h_t(\bx_t)$ the \emph{fitted returns} of period $t$. By Theorem~\ref{prop:foc}\ref{prop:foc:i} and~\eqref{eq:Fstep}, for a minimizer of the panel problem the values of the factors in period $t$ are returns of portfolios of period $t$. The weights of these portfolios depend on the loadings $\varphi_j$, and the $\varphi_j$ depend on the returns of all $T$ periods.

In the rest of this section we fix $\omega \in \Omega$. The panel and the objects that are computed from it depend on $\omega$, and the results hold for every $\omega$. The panel has $N := \sum\nolimits_{t \le T} M_t$ observations. We write $X_1, \dots, X_N$ for the characteristics $x_{t,i}$, $t \le T$, $i \le M_t$, of these observations, in any order.

Let $\Gg$ be a closed linear subspace of $\Hh$, with the orthogonal projection $Q$ of $\Hh$ onto $\Gg$. Problem~\eqref{eq:introP} with loadings in $\Gg$ is problem~\eqref{eq:introP} for the kernel
\begin{equation}\label{eq:k0}
k_\Gg(z, z') := \langle Q\, k_z, Q\, k_{z'}\rangle_\Hh , \qquad z, z' \in \X ,
\end{equation}
whose RKHS is $\Gg$ with the inner product of $\Hh$ (Lemma~\ref{prop:sub}\ref{prop:sub:i}). Therefore all results of this paper for a kernel apply to it. For the kernel $k_\Gg$ and a panel, problem~\eqref{eq:Pl} is problem~\eqref{eq:PlT} with the minimization over the tuples in $\Gg^T$. We refer to it as problem~\eqref{eq:PlT} over $\Gg^T$.

Let $\Gg$ have a finite dimension $p$, and let $\psi_1, \dots, \psi_p$ be an orthonormal basis of $\Gg$. We write $\psi(z) := (\psi_1(z), \dots, \psi_p(z))^\top \in \R^p$ for $z \in \X$, and $\psi(\bx_t) := (\psi_j(x_{t,i}))_{i \le M_t,\, j \le p} \in \R^{M_t \times p}$ for $t \le T$. A matrix $G \in \R^{T \times p}$ with the rows $g_1^\top, \dots, g_T^\top$ defines the tuple $(f_1, \dots, f_T) \in \Gg^T$ with
\begin{equation}\label{eq:tupleG}
f_t := \sum_{j=1}^p \psi_j\, g_{t,j} , \qquad t \le T .
\end{equation}
Then $f_t(z) = \psi(z)^\top g_t$ for $z \in \X$, and $f_t(\bx_t) = \psi(\bx_t)\, g_t$. The \emph{matrix problem} is
\begin{equation}\label{eq:PG}
\min_{G \in \R^{T \times p}}\ \frac1T \sum_{t=1}^T \frac{1}{M_t} \bigl\|\br_t - \psi(\bx_t)\, g_t\bigr\|^2 + \frac{2 \lambda}{T^{1/2}}\, \|G\|_* .
\end{equation}
For a singular value decomposition $G = \sum_{j \le \rk G} s_j\, q_j\, e_j^\top$ with $s_1 \ge s_2 \ge \dots > 0$, orthonormal $q_j \in \R^T$ with the entries $q_{t,j}$ and orthonormal $e_j \in \R^p$ with the entries $e_{j,l}$, let
\begin{equation}\label{eq:Gbalanced}
\varphi_j := \Bigl(\frac{s_j}{T^{1/2}}\Bigr)^{1/2} \sum_{l=1}^p e_{j,l}\, \psi_l \qquad\text{and}\qquad F_{t,j} := \bigl(s_j\, T^{1/2}\bigr)^{1/2} q_{t,j} , \qquad j \le \rk G ,\ t \le T .
\end{equation}

\begin{theorem}[Representer theorem and matrix problem]\label{thm:matrix}
Let $\lambda > 0$ and $T \in \N$.
\begin{thmlist}
\item\label{thm:matrix:i} Every minimizer of~\eqref{eq:PlT} is a tuple of functions in the span of $k_{X_1}, \dots, k_{X_N}$.
\end{thmlist}
Let $\Gg$ be a linear subspace of $\Hh$ of finite dimension $p$ with an orthonormal basis $\psi_1, \dots, \psi_p$.
\begin{thmlist}[resume]
\item\label{thm:matrix:ii} The map from $G$ to the tuple~\eqref{eq:tupleG} is a bijection from $\R^{T \times p}$ onto $\Gg^T$. The tuple~\eqref{eq:tupleG} has $\rk G$ factors and the trace norm $T^{-1/2}\, \|G\|_*$, and the objective of~\eqref{eq:PlT} at this tuple is the objective of~\eqref{eq:PG} at $G$. So the minimizers of~\eqref{eq:PlT} over $\Gg^T$ are the tuples~\eqref{eq:tupleG} of the minimizers $G$ of~\eqref{eq:PG}.
\item\label{thm:matrix:iii} The loadings and factors~\eqref{eq:Gbalanced} are balanced loadings and factors of the tuple~\eqref{eq:tupleG}.
\item\label{thm:matrix:iv} If $\Gg$ contains $k_{X_1}, \dots, k_{X_N}$, then the minimizers of~\eqref{eq:PlT} are the tuples~\eqref{eq:tupleG} of the minimizers $G$ of~\eqref{eq:PG}.
\end{thmlist}
\end{theorem}

Theorem~\ref{thm:matrix}\ref{thm:matrix:i} is a representer theorem in the sense of \cite{ABEV}. With Theorem~\ref{thm:matrix}\ref{thm:matrix:iv} it reduces~\eqref{eq:PlT} to the matrix problem~\eqref{eq:PG}, for the span $\Gg$ of $k_{X_1}, \dots, k_{X_N}$. By Theorem~\ref{thm:matrix}\ref{thm:matrix:ii} and~\ref{thm:matrix:iii}, the singular value decomposition of a minimizer of the matrix problem gives the loadings, the factors and their number. For the linear kernel on $\R^p$ and the unit vectors of $\R^p$ as the basis, $\psi(z) = z$, the tuple~\eqref{eq:tupleG} consists of the rows of $G$, and~\eqref{eq:PG} is~\eqref{eq:PlT}. For a panel with the same number of assets in every period, \eqref{eq:PG} with $\psi(z) = z$ is then the first stage of Fu et al.\ \cite[equation~(3.1)]{FGSW}. Their regularization parameter is $\lambda$ times the square root of their number of instruments, which is $p$ here. Up to the scaling of the penalty, it is also the problem of \cite{BKF}. With basis functions of the characteristics in place of the characteristics, it is the estimator of Chen \cite{Chen} in the case that all assets have the same loading functions.

\subsection{Computation}\label{sec:matrix}

The matrix problem~\eqref{eq:PG} uses the panel only through the quantities $a_t$, $B_t$ and $c_t$ of~\eqref{eq:summ}. For $t \le T$ let
\begin{equation}\label{eq:summ}
a_t := \frac{1}{M_t}\, \psi(\bx_t)^\top \br_t \in \R^p , \quad B_t := \frac{1}{M_t}\, \psi(\bx_t)^\top \psi(\bx_t) \in \R^{p \times p} , \quad c_t := \frac{1}{M_t}\, \|\br_t\|^2 .
\end{equation}
The entries of $a_t$ are the returns of the portfolios managed by $\psi_1, \dots, \psi_p$ in period $t$. Thus $a_t$ is the random function $a$ of~\eqref{eq:adef} for period $t$ and the kernel $k_\Gg$, in the basis $\psi_1, \dots, \psi_p$. The matrix $B_t$ is the second moment matrix of the basis functions over the assets of period $t$, and $c_t$ is the mean of the squared returns of period $t$. Let $\|\cdot\|_{\op}$ be the largest singular value of a matrix, and let $A \in \R^{T \times p}$ be the matrix with the rows $a_1^\top, \dots, a_T^\top$. For the cross-section $t \mapsto (\bx_t, \br_t)$ on $(\{1, \dots, T\}, \PP_T)$ and the kernel $k_\Gg$ of~\eqref{eq:k0}, the second moment operator of the random function~\eqref{eq:adef} is the matrix $T^{-1} A^\top A$ in the basis $\psi_1, \dots, \psi_p$. As the threshold~\eqref{eq:lmax} is the largest singular value of this random function (Section~\ref{sec:als}), the threshold of this cross-section is
\begin{equation}\label{eq:lmaxT}
\lambda_{\max, T} := \frac{1}{T^{1/2}}\, \|A\|_{\op} ,
\end{equation}
and by Corollary~\ref{cor:zero} and Theorem~\ref{thm:matrix}\ref{thm:matrix:ii} the matrix $G = 0$ is a minimizer of~\eqref{eq:PG} if and only if $\lambda \ge \lambda_{\max, T}$.

Expanding the squares in~\eqref{eq:PG} gives the objective of the matrix problem in the form
\begin{equation}\label{eq:PGsumm}
\Phi_{\lambda, T}(G) := \frac1T \sum_{t=1}^T \bigl(c_t - 2\, a_t^\top g_t + g_t^\top B_t\, g_t\bigr) + \frac{2 \lambda}{T^{1/2}}\, \|G\|_* .
\end{equation}
One pass over the $N$ observations computes $a_t$, $B_t$ and $c_t$ for $t \le T$. Given the values $\psi(X_n)$, it takes of the order of $N p^2$ operations. After this pass the size of the problem is $T \times p$ for all numbers $M_t$ of assets. For the weighted problem of Remark~\ref{rem:weights}, with the weights $\mu_{t,i}$, $i \le M_t$, of period $t$ and the same functions $\psi_1, \dots, \psi_p$, the matrix problem has $a_t = \sum_{i \le M_t} \mu_{t,i}\, r_{t,i}\, \psi(x_{t,i})$, $B_t = \sum_{i \le M_t} \mu_{t,i}\, \psi(x_{t,i})\, \psi(x_{t,i})^\top$ and $c_t = \sum_{i \le M_t} \mu_{t,i}\, r_{t,i}^2$.

The first term of~\eqref{eq:PGsumm} is a convex quadratic function of $G$. Its gradient $\nabla(G) \in \R^{T \times p}$ has the rows $(2 / T)\, (B_t\, g_t - a_t)^\top$. Hence~\eqref{eq:PG} can be solved by the proximal gradient method \cite{BT} with the soft thresholding of singular values \cite{CCS}. This is Algorithm~\ref{alg:pg}, and one pass through its steps~3 to~5 is an iteration. Its step size $\alpha$ is the inverse of the Lipschitz constant $2 \bar b / T$ of the gradient, where $\bar b$ is the largest of the eigenvalues of the matrices $B_1, \dots, B_T$. Let $Y_G \in \R^{T \times p}$ be the matrix with the rows $\lambda^{-1} (a_t - B_t\, g_t)^\top$, $t \le T$. By~\eqref{eq:summ}, the entry $(t, j)$ of $\lambda\, Y_G$ is $M_t^{-1} \psi_j(\bx_t)^\top (\br_t - \psi(\bx_t)\, g_t)$. Let $\eta_G := \max\bigl(1, T^{-1/2} \|Y_G\|_{\op}\bigr)$ and
\[
\underline\Phi_{\lambda, T}(G) := \frac{2}{\eta_G}\, \frac1T \sum_{t=1}^T \bigl(c_t - a_t^\top g_t\bigr) - \frac{1}{\eta_G^2}\, \frac1T \sum_{t=1}^T \bigl(c_t - 2\, a_t^\top g_t + g_t^\top B_t\, g_t\bigr) .
\]

\begin{proposition}[Lower bound for the minimum]\label{prop:gap}
Let $\lambda > 0$ and $T \in \N$.
\begin{thmlist}
\item\label{prop:gap:i} For every $G \in \R^{T \times p}$, the minimum of~\eqref{eq:PG} is at least $\underline\Phi_{\lambda, T}(G)$.
\item\label{prop:gap:ii} A matrix $G$ is a minimizer of~\eqref{eq:PG} if and only if $\Phi_{\lambda, T}(G) = \underline\Phi_{\lambda, T}(G)$.
\end{thmlist}
\end{proposition}

\begin{algorithm}[ht]
\caption{Proximal gradient method for the matrix problem~\eqref{eq:PG}}\label{alg:pg}
\begin{tabular}{@{}p{0.05\textwidth}@{}p{0.93\textwidth}@{}}
\multicolumn{2}{@{}p{0.98\textwidth}@{}}{\emph{Input:} the panel, an orthonormal basis $\psi_1, \dots, \psi_p$ of $\Gg$, $\lambda > 0$, a tolerance $\vartheta \in (0, 1)$, a start $G^0 \in \R^{T \times p}$.} \\[2pt]
1. & Compute $a_t$, $B_t$, $c_t$ for $t \le T$ by~\eqref{eq:summ}, in one pass over the panel. \\
2. & Let $\bar b$ be the largest of the eigenvalues of the matrices $B_1, \dots, B_T$. If $\bar b = 0$ or $c_1 = \dots = c_T = 0$, let $G := 0$ and stop. Let $G := G^0$ and $\alpha := T / (2 \bar b)$. \\
3. & Compute a singular value decomposition $G - \alpha\, \nabla(G) = \sum_j s_j\, q_j\, e_j^\top$. \\
4. & Let $G := \sum_j \max\bigl(s_j - 2 \lambda \alpha / T^{1/2},\, 0\bigr)\, q_j\, e_j^\top$. \\
5. & If $\Phi_{\lambda, T}(G) - \underline\Phi_{\lambda, T}(G) > \vartheta\, \Phi_{\lambda, T}(G)$, go to step 3. \\[2pt]
\multicolumn{2}{@{}p{0.98\textwidth}@{}}{\emph{Output:} $G$, the loadings and factors~\eqref{eq:Gbalanced} for a singular value decomposition of this $G$, and the duality gap $\Phi_{\lambda, T}(G) - \underline\Phi_{\lambda, T}(G)$.}
\end{tabular}
\end{algorithm}

The difference $\Phi_{\lambda, T}(G) - \underline\Phi_{\lambda, T}(G)$ is a duality gap. By Proposition~\ref{prop:gap}\ref{prop:gap:i}, the objective~\eqref{eq:PGsumm} at a computed matrix $G$ exceeds the minimum by at most this duality gap. It is computed from $G$ and from $a_t$, $B_t$ and $c_t$ for $t \le T$. Algorithm~\ref{alg:pg} starts at a matrix $G^0$, for example at $G^0 = 0$. If it stops at step 2, the matrix $0$ is a minimizer of~\eqref{eq:PG}. Otherwise it stops at step 5 when the duality gap is at most $\vartheta\, \Phi_{\lambda, T}(G)$, and this happens after finitely many iterations for every start $G^0$ (Lemma~\ref{lem:gapseq}). Chen \cite{Chen} solves the same problem by an accelerated proximal gradient method, and the supplement of \cite{FGSW} uses an augmented Lagrangian method for a factorization of the matrix. The lower bound of Proposition~\ref{prop:gap} applies to the result of either method. Appendix~\ref{sec:added} gives a start $G^0$ for a panel to which periods are added.

\subsection{Nystr\"om method}\label{sec:points}

The span of $k_{X_1}, \dots, k_{X_N}$ can have the dimension $N$. For a large panel we therefore take for $\Gg$ the span of the kernel functions at $m$ points, as in the Nystr\"om method \cite{WS, RCR}. Let $z_1, \dots, z_m \in \X$, which we call Nystr\"om points, and let $\Gg$ be the span of $k_{z_1}, \dots, k_{z_m}$. A loading in $\Gg$ is a linear combination of the kernel functions at the Nystr\"om points, so $\Gg$ has at most dimension $m$ and the matrix $G$ of the matrix problem has at most $m$ columns. Let
\[
K_m := \bigl(k(z_i, z_l)\bigr)_{i, l \le m} \in \R^{m \times m} \qquad\text{and}\qquad k_m(z) := \bigl(k(z_1, z), \dots, k(z_m, z)\bigr)^\top \in \R^m , \quad z \in \X .
\]
Let $p$ be the rank of $K_m$, and let $L \in \R^{m \times p}$ be a matrix with $K_m = L L^\top$, for example from a pivoted Cholesky decomposition or from an eigendecomposition. Let $\dagger$ mark the Moore-Penrose inverse of a matrix, and
\begin{equation}\label{eq:psi}
\psi(z) := L^\dagger\, k_m(z) \in \R^p , \qquad z \in \X ,
\end{equation}
with the entries $\psi_1(z), \dots, \psi_p(z)$. By Lemma~\ref{lem:nystrom}, the space $\Gg$ has the dimension $p$, the functions $\psi_1, \dots, \psi_p$ are an orthonormal basis of $\Gg$, and the kernel~\eqref{eq:k0} of $\Gg$ is $k_\Gg(z, z') = \psi(z)^\top \psi(z') = k_m(z)^\top K_m^\dagger\, k_m(z')$.

The vectors $a_t$ and the matrices $B_t$ of~\eqref{eq:summ} need the $N m$ numbers $k(z_i, X_n)$. With the characteristics $X_1, \dots, X_N$ of the panel as the Nystr\"om points, the matrix problem gives all minimizers of~\eqref{eq:PlT}, by Theorem~\ref{thm:matrix}\ref{thm:matrix:iv}. For a large $N$, the Nystr\"om points are a subsample of $X_1, \dots, X_N$ or other points of $\X$, such as a grid. The tuple~\eqref{eq:tupleG} of a minimizer $G$ of~\eqref{eq:PG} is then a minimizer of~\eqref{eq:PlT} over $\Gg^T$, by Theorem~\ref{thm:matrix}\ref{thm:matrix:ii}. If the Nystr\"om points are fixed in advance, such as a grid, then $\Gg$ does not depend on the panel. The results of Section~\ref{sec:comp} then apply with the kernel $k_\Gg$ in place of $k$, and Corollary~\ref{cor:sub} gives the bound of Section~\ref{sec:acc} for loadings in $\Gg$. When further Nystr\"om points are added, let $\Hh_1$ be the span of the kernel functions at all points. The tuple~\eqref{eq:tupleG} is a tuple of functions in $\Hh_1$, with the same value of the objective of~\eqref{eq:PlT}. Proposition~\ref{prop:gap}\ref{prop:gap:i} for an orthonormal basis of $\Hh_1$, computed as in~\eqref{eq:psi}, and for the matrix of this tuple in that basis gives a lower bound for the minimum of~\eqref{eq:PlT} over $\Hh_1^T$. So one pass over the panel bounds the decrease of the objective by the further points. For characteristics $x_i = (y_i, \chi)$ with a common component $\chi$ (Remark~\ref{rem:components}), the Nystr\"om points are pairs $(y, \chi) \in \Ya \times \Cc$, and the characteristics $X_1, \dots, X_N$ of the panel have at most $T$ distinct common components $\chi_1, \dots, \chi_T$, one for each period.

\subsection{Choice of the regularization parameter}\label{sec:cv}

For a panel, we choose $\lambda$ by cross-validation over the assets. Let $J \ge 2$ be the number of folds. Suppose that every period has at least two assets. For every period $t \le T$, we split the assets $1, \dots, M_t$ into $J$ sets $\mathcal I_{t,1}, \dots, \mathcal I_{t,J}$ of about equal size. Fold $\ell \le J$ consists of the assets in $\mathcal I_{t,\ell}$, $t \le T$. For $\lambda > 0$ let $(\hat h^{\lambda, \ell}_1, \dots, \hat h^{\lambda, \ell}_T)$ be a kernel factor estimator for the panel without the assets of fold $\ell$. For the panel without the assets of fold $\ell$, a common component $\chi$ that is computed from the cross-section (Remark~\ref{rem:components}) is computed from all assets of the period. The validation error of $\lambda$ for these estimators is
\begin{equation}\label{eq:cv}
\operatorname{CV}(\lambda) := \frac1T \sum_{t=1}^T \frac{1}{M_t} \sum_{\ell=1}^J\, \sum_{i \in \mathcal I_{t,\ell}} \bigl(r_{t,i} - \hat h^{\lambda, \ell}_t(x_{t,i})\bigr)^2 .
\end{equation}
It is the first term of the objective of~\eqref{eq:PlT}, with the fitted return of every asset computed without the fold of this asset. We choose the $\lambda$ with the smallest $\operatorname{CV}(\lambda)$ among the values of a grid. The grid lies below the threshold $\lambda_{\max, T}$ of~\eqref{eq:lmaxT}, as the matrix $G = 0$ is a minimizer of~\eqref{eq:PG} for $\lambda \ge \lambda_{\max, T}$.

\section{Limit for a growing number of periods}\label{sec:comp}

This section treats the kernel factor estimator and the estimated conditional distribution as the number $T$ of periods grows, for a fixed regularization parameter $\lambda > 0$. Their convergence uses a condition on the map $\tau$ of Section~\ref{sec:paneldef}.
\begin{itemize}
\conditem{E}{ass:E} The map $\tau$ is measure preserving and ergodic.
\end{itemize}
Under~\cond{ass:E} the sequence of cross-sections $(\bx_t, \br_t)$, $t \in \N$, is stationary and ergodic. An example is the shift on the canonical space of a sequence of independent and identically distributed cross-sections.

\subsection{Convergence of the kernel factor estimator}\label{sec:consistency}

For a kernel factor estimator $(\hat h_1, \dots, \hat h_T)$ let
\begin{equation}\label{eq:hats}
\hat d_T := \rk (\hat h_1, \dots, \hat h_T) , \qquad \bar h_T := \frac1T \sum_{t=1}^T \hat h_t , \qquad \hat C_T := \frac1T \sum_{t=1}^T \hat h_t \otimes \hat h_t .
\end{equation}
Here $\hat d_T$ is the number of factors of the estimator, $\bar h_T$ is its average over the periods, and $\hat C_T$ is its second moment
operator. We fix one version of the fitted returns $\bar\br_\lambda$ of Section~\ref{sec:convex} and, if~\eqref{eq:Pl} has a unique minimizer, one version of $h_\lambda$.

\begin{theorem}[Convergence of the kernel factor estimator for fixed $\lambda$]\label{thm:panel}
Let $\lambda > 0$, and suppose that~\cond{ass:E} holds. Almost surely, the following holds for every choice of a kernel factor estimator $(\hat h_1, \dots, \hat h_T)$ for each $T \in \N$.
\begin{thmlist}
\item\label{thm:panel:i} As $T \to \infty$,
\[
\frac1T \sum_{t=1}^T \frac{1}{M_t} \bigl\|\hat h_t(\bx_t) - \bar\br_\lambda \circ \tau^t\bigr\|^2 \to 0 .
\]
\item\label{thm:panel:ii} $\limsup_{T \to \infty} \hat d_T \le d_\lambda$.
\end{thmlist}
Suppose in addition that~\eqref{eq:Pl} has a unique minimizer $h_\lambda$.
\begin{thmlist}[resume]
\item\label{thm:panel:iii} As $T \to \infty$,
\[
\frac1T \sum_{t=1}^T \bigl\|\hat h_t - h_\lambda \circ \tau^t\bigr\|_\Hh^2 \to 0 ,
\]
$\bar h_T \to \E[h_\lambda]$ in $\Hh$, and $\hat C_T \to C_{h_\lambda}$ in the trace norm of operators on $\Hh$.
\item\label{thm:panel:iv} $\liminf_{T \to \infty} \hat d_T \ge \rk h_\lambda$. If $\rk h_\lambda = d_\lambda$, then $\hat d_T = \rk h_\lambda$ for all large $T$.
\end{thmlist}
\end{theorem}

The condition $\rk h_\lambda = d_\lambda$ of Theorem~\ref{thm:panel}\ref{thm:panel:iv} does not follow from the uniqueness of the minimizer, see Example~\ref{ex:managed}\ref{ex:managed:iii}.

\subsection{Estimated conditional distribution}\label{sec:scen}

A kernel factor estimator consists of one function on $\X$ for every period. Hence it has values at all characteristics, also at those of assets that are not in the panel. For $n \in \N$ and $\bx' = (x'_1, \dots, x'_n) \in \X^n$ let
\begin{equation}\label{eq:Sx}
S_{\bx'} : \Hh \to \R^n , \quad S_{\bx'} f := f(\bx') = (f(x'_1), \dots, f(x'_n))^\top , \quad \|S_{\bx'} f\|^2 \le n\, \kappa(\bx')\, \|f\|_\Hh^2 .
\end{equation}
The inequality holds as $f(z)^2 = \langle f, k_z\rangle_\Hh^2 \le k(z, z)\, \|f\|_\Hh^2$ for $z \in \X$. For a random function $h$ let $\PP_h$ be the distribution of $h$, a Borel probability measure on $\Hh$. The image $\PP_h \circ S_{\bx'}^{-1}$ is the distribution of the random vector $h(\bx') = (h(x'_1), \dots, h(x'_n))^\top$ in $\R^n$ for the fixed tuple $\bx'$.

For Borel probability measures $\PP_1$ and $\PP_2$ with finite second moments on a separable Hilbert space, the Wasserstein distance of order $2$ is
\[
\Wd(\PP_1, \PP_2) := \inf_\pi \Bigl(\int \|f - g\|^2\, \pi(df, dg)\Bigr)^{1/2} ,
\]
where the infimum is over the Borel probability measures $\pi$ on the product space with the marginals $\PP_1$ and $\PP_2$.

\begin{definition}[Estimated conditional distribution]\label{def:scen}
Let $\lambda > 0$ and $T \in \N$, and let $(\hat h_1, \dots, \hat h_T)$ be a kernel factor estimator. Let
\[
\hat \PP_T := \frac1T \sum_{t=1}^T \delta_{\hat h_t} ,
\]
the empirical distribution of the functions $\hat h_1, \dots, \hat h_T$, a probability measure on $\Hh$. For $n \in \N$ and $\bx' \in \X^n$, the \emph{estimated conditional distribution} for assets with the characteristics $\bx'$ is $\hat \PP_T \circ S_{\bx'}^{-1}$, with $S_{\bx'}$ as in~\eqref{eq:Sx}. It is the empirical distribution of the $T$ vectors $\hat h_t(\bx') \in \R^n$, $t \le T$. The entries of $\hat h_t(\bx')$ are the \emph{fitted returns} of period $t$ at $\bx'$.
\end{definition}

For the loadings and factors of a kernel factor estimator in Theorem~\ref{thm:matrix}, the fitted returns of period $t$ at $\bx'$ are the loadings at $\bx'$ times the factors of period $t$. By Theorem~\ref{prop:foc}\ref{prop:foc:i} for the panel, these factors satisfy~\eqref{eq:Fstep} in every period. For a cross-section that is not in the panel, \eqref{eq:Fstep} with the loadings of the estimator gives factors in the same way, as returns of portfolios. For characteristics with a common component (Remark~\ref{rem:components}), the tuple $\bx'$ consists of pairs $x'_i = (y'_i, \chi')$, $i \le n$, with one common component $\chi' \in \Cc$. If $\chi'$ contains a function of the asset-specific characteristics of the period and the $n$ assets are a part of a larger cross-section, then $\chi'$ is computed from the asset-specific characteristics of the larger cross-section.

\begin{theorem}[Convergence of the estimated conditional distribution]\label{thm:scen}
Let $\lambda > 0$. Suppose that~\cond{ass:E} holds and that~\eqref{eq:Pl} has a unique minimizer $h_\lambda$. Almost surely, the following holds for every choice of a kernel factor estimator for each $T \in \N$.
\begin{thmlist}
\item\label{thm:scen:i} $\Wd(\hat \PP_T, \PP_{h_\lambda}) \to 0$ as $T \to \infty$.
\item\label{thm:scen:ii} For every constant $c \ge 0$, $\sup\, \Wd\bigl(\hat \PP_T \circ S_{\bx'}^{-1},\ \PP_{h_\lambda} \circ S_{\bx'}^{-1}\bigr) \to 0$ as $T \to \infty$, where the supremum is over all $n \in \N$ and $\bx' \in \X^n$ with $n\, \kappa(\bx') \le c$.
\end{thmlist}
\end{theorem}

The first two moments of the estimated conditional distribution are given by $\bar h_T$ and $\hat C_T$ of~\eqref{eq:hats}. For assets with the characteristics $z, z' \in \X$, its mean at $z$ is $\bar h_T(z)$, and its second moment at $(z, z')$ is $T^{-1} \sum_{t \le T} \hat h_t(z)\, \hat h_t(z') = \langle k_z, \hat C_T\, k_{z'}\rangle_\Hh$. Under the conditions of Theorem~\ref{thm:scen}, they converge almost surely to $\E[h_\lambda(z)]$ and $\E[h_\lambda(z)\, h_\lambda(z')]$, by Theorem~\ref{thm:panel}\ref{thm:panel:iii}.

\section{Returns from a kernel conditional factor model}\label{sec:acc}

In Sections~\ref{sec:setup} to~\ref{sec:comp} the object is a cross-section $(\bx, \br)$ of characteristics and returns. In this section the returns are given by a kernel conditional factor model, that is, by a return function and noise. We bound the distance between the fitted returns and the noise-free returns and define the target distribution.

\subsection{Return function and noise}\label{sec:model}

\begin{definition}[Kernel conditional factor model]\label{def:kcfm}
A \emph{kernel conditional factor model} $(\bx, h_0, \be)$ consists of characteristics $\bx$, a factor representation $h_0$, called the \emph{return function}, and a random vector $\be = (\epsilon_1, \dots, \epsilon_M)^\top$ in $\R^M$, called the \emph{noise}, such that~\cond{ass:K} holds for the cross-sections $(\bx, h_0(\bx))$ and $(\bx, \be)$. Its \emph{returns} are $\br := h_0(\bx) + \be$. The entries of $h_0(\bx)$ are the \emph{noise-free returns}.
\end{definition}

For loadings $\varphi_j$ and factors $F_j$ of $h_0$, the returns $\br$ satisfy~\eqref{eq:intro}. The number of factors can be infinite. Condition~\cond{ass:K} holds for $(\bx, \br)$, as $\|\br\|^2 \le 2\, \|h_0(\bx)\|^2 + 2\, \|\be\|^2$. Conversely, for every cross-section $(\bx, \br)$ with~\cond{ass:K} and every factor representation $h_0$ such that~\cond{ass:K} holds for $(\bx, h_0(\bx))$, the triple $(\bx, h_0, \br - h_0(\bx))$ is a kernel conditional factor model with the returns $\br$. So the same returns are given by many kernel conditional factor models, one for every such $h_0$. In the rest of this section, $(\bx, h_0, \be)$ is a kernel conditional factor model with the returns $\br$.

\begin{definition}[Noise level]\label{def:level}
The \emph{noise level} $\lambda_{\max}(\be)$ of a kernel conditional factor model $(\bx, h_0, \be)$ is the threshold~\eqref{eq:lmax} of the cross-section $(\bx, \be)$.
\end{definition}

The return of the portfolio managed by $f \in \Hh$ is the sum of $M^{-1} f(\bx)^\top h_0(\bx)$ and the noise $M^{-1} f(\bx)^\top \be$. By~\eqref{eq:lmax}, $\lambda_{\max}(\be)^2$ is the largest second moment of this noise over the $f$ with $\|f\|_\Hh \le 1$. It is finite, as~\cond{ass:K} holds for $(\bx, \be)$. For the cross-section $(\bx, \be)$, whose returns are the noise alone, the minimizer of~\eqref{eq:Pl} is $0$ if and only if $\lambda$ is at least the noise level (Corollary~\ref{cor:zero}). For a minimizer $h$ of~\eqref{eq:Pl}, the triple $(\bx, h, \br - h(\bx))$ is a kernel conditional factor model with the returns $\br$ (Lemma~\ref{lem:sol}\ref{lem:sol:a}). Its noise level is at most $\lambda$ by~\eqref{eq:managed}, and it is $\lambda$ if $h \ne 0$ (Propositions~\ref{prop:cfm}\ref{prop:cfm:iii} and~\ref{prop:convex}\ref{prop:convex:ii}, Theorem~\ref{prop:foc}).

The events $\{M = n,\ \kappa \le c\}$, $n, c \in \N$, belong to the $\sigma$-field of $\bx$, and their union is $\Omega$. If a random variable $\xi$ is integrable on each of these events, the conditional expectation $\E[\xi \mid \bx]$ is defined on each of them. For random vectors and matrices the conditional expectation is taken entry by entry on the events $\{M = n\}$. The same convention applies to conditional expectations given $\bx$ and further random elements.

We consider a condition on the noise, in which $A \preceq B$ means that the matrix $B - A$ is positive semidefinite.
\begin{itemize}
\conditem{N}{cond:N} $\E[\be\, \be^\top \mid \bx] \preceq s^2 I_M$ for a constant $s \ge 0$.
\end{itemize}
Condition~\cond{cond:N} holds if $\E[\epsilon_i\, \epsilon_l \mid \bx] = 0$ for $i \ne l$ and $\E[\epsilon_i^2 \mid \bx] \le s^2$ for all $i \le M$. It also allows noise that is correlated across the assets of the period. Suppose that~\cond{cond:N} holds. For $f \in \Hh$ with $\|f\|_\Hh \le 1$, $\E[(f(\bx)^\top \be)^2 \mid \bx] = f(\bx)^\top\, \E[\be\, \be^\top \mid \bx]\, f(\bx) \le s^2\, \|f(\bx)\|^2 \le s^2 M \kappa$. Hence
\begin{equation}\label{eq:levelbound}
\lambda_{\max}(\be)^2 \le s^2\, \E[\kappa / M] .
\end{equation}
A further condition is a bound for $\kappa$.
\begin{itemize}
\conditem{B}{ass:B} $\kappa \le \bar k$ for a constant $\bar k < \infty$.
\end{itemize}
Condition~\cond{ass:B} holds for a bounded kernel, that is, if $k(z, z) \le \bar k$ for all $z \in \X$. Under~\cond{ass:B}, condition~\cond{ass:K} is equivalent to $\E[M^{-1} \|\br\|^2] < \infty$, and~\eqref{eq:levelbound} gives $\lambda_{\max}(\be) \le s\, (\bar k\, \E[1 / M])^{1/2}$. For a constant number $M$ of assets this bound is $s\, (\bar k / M)^{1/2}$. It decreases in $M$, as the noise is diversified over the $M$ assets of a managed portfolio.

\subsection{Recovery of the noise-free returns}\label{sec:level}

For a panel, the returns of period $t$ are $\br_t = (h_0 \circ \tau^t)(\bx_t) + \be \circ \tau^t$. For a panel of length $T$ and functions $\check h_1, \dots, \check h_T$ on $\X$, we measure the distance between the values $\check h_t(\bx_t)$ and the noise-free returns of the panel by
\begin{equation}\label{eq:errT}
\operatorname{err}_T(\check h_1, \dots, \check h_T) := \Bigl(\frac1T \sum_{t=1}^T \frac{1}{M_t}\, \bigl\|\check h_t(\bx_t) - (h_0 \circ \tau^t)(\bx_t)\bigr\|^2\Bigr)^{1/2} .
\end{equation}

\begin{proposition}[Distance between the fitted and the noise-free returns]\label{prop:slow}
Let $(\bx, h_0, \be)$ be a kernel conditional factor model with the returns $\br$, and let $\lambda > 0$ with $\lambda \ge \lambda_{\max}(\be)$.
\begin{thmlist}
\item\label{prop:slow:i} Every minimizer $h$ of~\eqref{eq:Pl} satisfies
\begin{equation}\label{eq:slow}
\E\Bigl[\frac1M \|h(\bx) - h_0(\bx)\|^2\Bigr] \le 2 \lambda\, \|h_0\|_{\So} .
\end{equation}
\item\label{prop:slow:ii} Suppose in addition that~\cond{ass:E} holds. Almost surely, for every choice of a kernel factor estimator $(\hat h_1, \dots, \hat h_T)$ for each $T \in \N$,
\begin{equation}\label{eq:slowT}
\limsup_{T \to \infty}\, \operatorname{err}_T(\hat h_1, \dots, \hat h_T)^2 \le 2 \lambda\, \|h_0\|_{\So} .
\end{equation}
\end{thmlist}
\end{proposition}

Under~\cond{cond:N} with $s > 0$ and~\cond{ass:B}, the regularization parameter $\lambda := s\, (\bar k\, \E[1 / M])^{1/2}$ satisfies $\lambda \ge \lambda_{\max}(\be)$ by~\eqref{eq:levelbound}. The bounds~\eqref{eq:slow} and~\eqref{eq:slowT} are then $2\, s\, (\bar k\, \E[1 / M])^{1/2}\, \|h_0\|_{\So}$, which is of the order $M^{-1/2}$ for a constant number $M$ of assets.

For a large panel we restrict the loadings to a subspace $\Gg$ of $\Hh$ (Section~\ref{sec:points}), and $h_0$ need not have values in $\Gg$.

\begin{corollary}[Distance between the fitted and the noise-free returns for loadings in a subspace]\label{cor:sub}
Let $(\bx, h_0, \be)$ be a kernel conditional factor model with the returns $\br$, and suppose that~\cond{ass:E} holds. Let $\Gg$ be a closed linear subspace of $\Hh$ that does not depend on $\omega$, with the orthogonal projection $Q$ and the kernel $k_\Gg$ of~\eqref{eq:k0}, such that~\cond{ass:K} holds for the cross-section $(\bx, (Q h_0)(\bx))$. Let $\be_\Gg := \br - (Q h_0)(\bx)$ and $\delta_\Gg := \E[M^{-1}\, \|h_0(\bx) - (Q h_0)(\bx)\|^2]^{1/2}$.
\begin{thmlist}
\item\label{cor:sub:i} For the kernel $k_\Gg$, the triple $(\bx, Q h_0, \be_\Gg)$ is a kernel conditional factor model with the returns $\br$, and $\|Q h_0\|_{\So} \le \|h_0\|_{\So}$.
\item\label{cor:sub:ii} Let $\lambda_*$ be the noise level of the model of~\ref{cor:sub:i}, that is, the threshold~\eqref{eq:lmax} of the cross-section $(\bx, \be_\Gg)$ for the kernel $k_\Gg$, and let $\lambda > 0$ with $\lambda \ge \lambda_*$. Almost surely, for every choice of a kernel factor estimator $(\hat h_1, \dots, \hat h_T)$ for the kernel $k_\Gg$ for each $T \in \N$,
\begin{equation}\label{eq:slow0T}
\limsup_{T \to \infty}\, \operatorname{err}_T(\hat h_1, \dots, \hat h_T) \le \bigl(2 \lambda\, \|Q h_0\|_{\So}\bigr)^{1/2} + \delta_\Gg .
\end{equation}
\end{thmlist}
\end{corollary}

The first term of the bound~\eqref{eq:slow0T} is due to the penalty and is proportional to $\lambda^{1/2}$. The second is due to the restriction of the loadings to $\Gg$, and it is zero if the loadings of $h_0$ lie in $\Gg$. Condition~\cond{ass:K} holds for $(\bx, (Q h_0)(\bx))$ under~\cond{ass:B}, by~\eqref{eq:Sx}. For $\Gg$ with an orthonormal basis $\psi_1, \dots, \psi_p$, $\lambda_*^2$ is the largest eigenvalue of the matrix $\E[a_\Gg a_\Gg^\top]$ with $a_\Gg := M^{-1} \psi(\bx)^\top \be_\Gg$ and $\psi(\bx) := (\psi_j(x_i))_{i \le M,\, j \le p}$. The cross-validation of Section~\ref{sec:cv} can choose a $\lambda$ below $\lambda_*$ (Section~\ref{sec:simresults}).

\subsection{Conditional distribution of the noise-free returns}\label{sec:target}

For $n \in \N$ and $\bx' \in \X^n$, the \emph{target distribution} for $n$ assets with the characteristics $\bx'$ is the distribution $\PP_{h_0} \circ S_{\bx'}^{-1}$ of $h_0(\bx')$, with $S_{\bx'}$ as in~\eqref{eq:Sx}. Suppose that the return function $h_0$ is independent of the characteristics $\bx$. Then $h_0$ is also independent of the number $M$ of assets and of a common component $\chi$ (Remark~\ref{rem:components}), as these are functions of $\bx$. For $n$ assets of the period, the target distribution at their characteristics is the conditional distribution of their noise-free returns given $\bx$ (Lemma~\ref{prop:target}\ref{prop:target:i}). The mean and the second moments of the estimated conditional distribution (Section~\ref{sec:scen}) are then estimates of the conditional mean and of the conditional second moments of the noise-free returns.

Suppose in addition that $\E[\be \mid \bx, h_0] = 0$ and that~\cond{cond:N} holds. Then $\E[r_i \mid \bx] = \E[h_0(x_i) \mid \bx]$ for $i \le M$, and for the weights $w \in \R^n$ of a portfolio, on $\{M = n\}$,
\[
0 \le \E\bigl[(w^\top \br)^2 \bigm| \bx\bigr] - \E\bigl[(w^\top h_0(\bx))^2 \bigm| \bx\bigr] \le s^2\, \|w\|^2
\]
(Lemma~\ref{prop:target}). For the equal weights $w_i = 1 / n$ the bound is $s^2 / n$. So the target distribution gives the conditional means of the returns, and the conditional second moment of the return of a portfolio up to $s^2\, \|w\|^2$. A mean-variance analysis of portfolios uses these two conditional moments, and $s^2\, \|w\|^2$ is small for a diversified portfolio.

\section{Simulation}\label{sec:sims}

We compare the kernel factor estimator with IPCA in three models whose return functions are not linear in the characteristics.

\subsection{Design}\label{sec:simdesign}

A panel has $T = 200$ independent periods, and every period has $M$ assets. The noise variables $\epsilon_1, \dots, \epsilon_M$ are independent and normal with the mean $0$ and the variance $s^2$. The characteristics, the return function $h_0$ and the noise are independent. We take the standard deviations $s \in \{0.5, 2\}$ of the noise and the numbers $M \in \{25, 100, 400\}$ of assets. In models~1 and~2 the characteristics are the asset-specific characteristics, $x_i = y_i$, without a common component (Remark~\ref{rem:components}).

Let $k_\circ$ be the Mat\'ern kernel $k_\circ(u, u') := (1 + 4 \sqrt3\, |u - u'|)\, e^{-4 \sqrt3\, |u - u'|}$ for $u, u' \in [-1, 1]$. We compute the kernel factor estimator with loadings in the subspace $\Gg$ of Section~\ref{sec:points}, for Nystr\"om points on a grid, by an accelerated form of Algorithm~\ref{alg:pg} with the tolerance $\vartheta = 10^{-6}$ (Appendix~\ref{sec:simdetails}). We choose the regularization parameter $\lambda$ by the cross-validation of Section~\ref{sec:cv} with $J = 5$ folds, from the five values $0.9$, $0.3$, $0.1$, $0.03$ and $0.01$ times the threshold $\lambda_{\max, T}$ of~\eqref{eq:lmaxT}. We do this once for each model, each kernel and each pair $(s, M)$, on a separate panel, and use the chosen $\lambda$ for all other panels of this model, kernel and pair. For all three models we also compute the kernel factor estimator with $\lambda = \lambda_*$, the noise level of Corollary~\ref{cor:sub}, estimated as in Appendix~\ref{sec:simdetails}.

IPCA with $K$ factors is the minimization of
\begin{equation}\label{eq:simipca}
\frac1T \sum_{t=1}^T \frac1M \sum_{i=1}^M \bigl(r_{t,i} - (1, y_{t,i}^\top)\, \Gamma\, \mathbf F_t\bigr)^2
\end{equation}
over the matrices $\Gamma$ with $K$ columns and the vectors $\mathbf F_1, \dots, \mathbf F_T \in \R^K$. Here $(1, y_{t,i}^\top)$ is the row vector of the constant $1$ and the asset-specific characteristics $y_{t,i}$ of asset $i$ in period $t$. The row vector $(1, y_{t,i}^\top)\, \Gamma$ has the $K$ loadings of this asset, and $\mathbf F_t$ has the factors of period $t$. The objective~\eqref{eq:simipca} is the objective of~\eqref{eq:introP} for the panel (Definition~\ref{def:panel}), for the kernel $1 + y^\top y'$ in place of $k$, with $\lambda = 0$ and with a fixed number $d = K$ of factors (Section~\ref{sec:convex}). We compute IPCA by the alternating least squares of \cite[Algorithm~1]{KKPS} from one start, and we take the matrices at which they stop (Appendix~\ref{sec:simdetails}). We take $K = 1, 2, 3$ in model~1, $K = 1, 2$ in model~2 and $K = 1, 2, 3$ in model~3. For the largest $K$, IPCA is the least squares regression of the returns of each period on the constant and the asset-specific characteristics.

For every estimator we compute the error $\operatorname{err}_T$ of~\eqref{eq:errT}. For IPCA the function $\check h_t$ in~\eqref{eq:errT} has the value $(1, y^\top)\, \Gamma\, \mathbf F_t$ for an asset with the asset-specific characteristics $y$. For each model and each pair $(s, M)$, which we call a case, we simulate $20$ independent panels and report the median of $\operatorname{err}_T$, the median error. The bootstrap standard error of a median error (Appendix~\ref{sec:simdetails}) is at most $2$ percent of the median error. We say that two median errors differ if their difference is larger than the bootstrap standard error of each of them. We say that a median error is smaller than, below or above another one only if the two differ. Ratios, percentages and ranges follow the rules of Appendix~\ref{sec:simdetails}.

\subsection{Models}\label{sec:simmodels}

In model~1 every asset has two characteristics $y = (y^{(1)}, y^{(2)})$, which are independent and uniformly distributed on $[-1, 1]$. The characteristics of different assets are independent. The return function is
\begin{equation}\label{eq:simh0}
h_0(y) := F_1 + y^{(1)}\, F_2 + y^{(2)}\, F_3 + y^{(1)} y^{(2)}\, F_4 ,
\end{equation}
with independent normal factors $F_1, \dots, F_4$ with the means $0.5$, $0.2$, $0.2$, $0.5$ and the standard deviations $0.4$, $0.5$, $0.5$, $1$. It has four factors. The kernel is
\begin{equation}\label{eq:simk1}
k^{(1)}(y, y') := k_\circ(y^{(1)}, y'^{(1)})\, k_\circ(y^{(2)}, y'^{(2)}) .
\end{equation}
The $m = 225$ Nystr\"om points are the grid with the $15$ equally spaced values $-1, \dots, 1$ of $y^{(1)}$ and of $y^{(2)}$. For model~1 we also report a benchmark, the least squares regression of the returns of each period on the four loadings $1$, $y^{(1)}$, $y^{(2)}$ and $y^{(1)} y^{(2)}$ of~\eqref{eq:simh0}.

In model~2 every asset has one characteristic $y$, which is uniformly distributed on $[-1, 1]$. The characteristics of different assets are independent. The return function is
\begin{equation}\label{eq:simh0b}
h_0(y) := \xi_1 + e^{-4 (y - \zeta)^2}\, \xi_2 ,
\end{equation}
with independent random variables $\xi_1$, $\xi_2$ and $\zeta$. Here $\xi_1$ is normal with the mean $0.5$ and the standard deviation $0.4$, $\xi_2$ is normal with the mean $1$ and the standard deviation $0.5$, and $\zeta$ is uniformly distributed on $[-1, 1]$. The constant and the functions $y \mapsto e^{-4 (y - u)^2}$, $u \in \R$, are linearly independent, and $\zeta$ has a density. So~\eqref{eq:simh0b} has infinitely many factors. Its trace norm is finite (Appendix~\ref{sec:simdetails}). The kernel is $k_\circ$, and the $m = 120$ Nystr\"om points are equally spaced, $z_1 = -1, \dots, z_m = 1$.

In model~3 every asset has two asset-specific characteristics $y = (y^{(1)}, y^{(2)})$, each uniformly distributed on $[-1, 1]$. For every period a number $\iota$ is drawn from the uniform distribution on $[-0.95, 0.95]$. For every asset of the period, $y^{(1)} := \operatorname{erf}(U_1 / \sqrt2)$ and $y^{(2)} := \operatorname{erf}((\iota\, U_1 + (1 - \iota^2)^{1/2}\, U_2) / \sqrt2)$ with the error function $\operatorname{erf}$ and independent standard normal random variables $U_1$ and $U_2$. The numbers $\iota$ of the periods and the variables $U_1$ and $U_2$ of the assets are independent. The common component $\chi := M^{-1} \sum_{i=1}^M y_i^{(1)} y_i^{(2)}$ of a period is the second moment of $y^{(1)}$ and $y^{(2)}$ among the $M$ assets of the period. So $x_i = (y_i, \chi)$ with $\Ya = [-1, 1]^2$ and $\Cc = [-1, 1]$. The return function is
\begin{equation}\label{eq:simh0c}
h_0(y, \chi) := F_1 + e^{-4 (y^{(1)} - 3 \chi)^2}\, F_2 ,
\end{equation}
with independent normal factors $F_1$ and $F_2$. The factor $F_1$ has the mean $0.5$ and the standard deviation $0.4$, and $F_2$ has the mean $1$ and the standard deviation $0.5$. The return function~\eqref{eq:simh0c} is~\eqref{eq:simh0b} with $y^{(1)}$, $3 \chi$, $F_1$ and $F_2$ in place of $y$, $\zeta$, $\xi_1$ and $\xi_2$. As $\chi$ is a component of the characteristics and $\zeta$ is not, \eqref{eq:simh0c} has the two factors $F_1$ and $F_2$, with the loadings $1$ and $e^{-4 (y^{(1)} - 3 \chi)^2}$. The random function $y \mapsto h_0(y, \chi)$ on $\Ya$ has infinitely many factors, as~\eqref{eq:simh0b} has, since $\chi$ has a continuous distribution.

For the common component $\chi$ we take the kernel $k^{(2)} := k_\circ$. We compute the kernel factor estimator for the kernels $k^{(1)} k^{(2)}$ and $k^{(1)}$ of~\eqref{eq:kcomp}, with $k^{(1)}$ of~\eqref{eq:simk1}. The loadings of~\eqref{eq:simh0c} lie in the RKHS of the kernel $k^{(1)} k^{(2)}$ (Appendix~\ref{sec:simdetails}). For this kernel the $m = 2025$ Nystr\"om points are the points $(y, \chi)$ with $y$ in the grid of model~1 and $\chi$ in the $9$ equally spaced values $-1/3, \dots, 1/3$. The Nystr\"om points of the kernel $k^{(1)}$ are the grid of model~1.

\subsection{Results}\label{sec:simresults}

\begin{table}[!htb]
\centering
\small
\setlength{\tabcolsep}{4.5pt}
\begin{tabular}{rr|ccc|ccc|c}
\toprule
 & & \multicolumn{3}{c|}{kernel factor estimator} & \multicolumn{3}{c|}{IPCA with $K$ factors} &  \\
$s$ & $M$ & fraction & $\hat d_T$ & error & $1$ & $2$ & $3$ & benchmark \\
\midrule
$0.5$ & $25$ & $0.1$ & $8.1$ & $\mathbf{0.247}$ & $0.552$ & $0.460$ & $0.377$ & $0.203$ \\
$0.5$ & $100$ & $0.03$ & $22.3$ & $\mathbf{0.145}$ & $0.544$ & $0.453$ & $0.359$ & $0.099$ \\
$0.5$ & $400$ & $0.03$ & $6.0$ & $\mathbf{0.090}$ & $0.547$ & $0.460$ & $0.366$ & $0.050$ \\
\addlinespace[2pt]
$2$ & $25$ & $0.3$ & $11.1$ & $\mathbf{0.634}$ & $0.679$ & $0.730$ & $0.772$ & $0.797$ \\
$2$ & $100$ & $0.3$ & $4.0$ & $\mathbf{0.448}$ & $0.589$ & $0.541$ & $0.499$ & $0.399$ \\
$2$ & $400$ & $0.1$ & $9.9$ & $\mathbf{0.249}$ & $0.566$ & $0.488$ & $0.412$ & $0.200$ \\
\bottomrule
\end{tabular}
\caption{Medians of the error $\operatorname{err}_T$ of~\eqref{eq:errT} over $20$ panels in model~1. The column ``fraction'' has the chosen $\lambda$ divided by the threshold $\lambda_{\max, T}$ of the separate panel. The column $\hat d_T$ has the average of the number of factors $\hat d_T$ over the panels. The smallest median error among the kernel factor estimator and IPCA is in bold type.}\label{tab:int}
\end{table}

\begin{table}[!htb]
\centering
\small
\setlength{\tabcolsep}{4.5pt}
\begin{tabular}{rr|ccc|cc}
\toprule
 & & \multicolumn{3}{c|}{kernel factor estimator} & \multicolumn{2}{c}{IPCA with $K$ factors} \\
$s$ & $M$ & fraction & $\hat d_T$ & error & $1$ & $2$ \\
\midrule
$0.5$ & $25$ & $0.03$ & $6.7$ & $\mathbf{0.190}$ & $0.412$ & $0.293$ \\
$0.5$ & $100$ & $0.03$ & $5.0$ & $\mathbf{0.120}$ & $0.410$ & $0.278$ \\
$0.5$ & $400$ & $0.01$ & $6.1$ & $\mathbf{0.061}$ & $0.405$ & $0.268$ \\
\addlinespace[2pt]
$2$ & $25$ & $0.3$ & $2.9$ & $\mathbf{0.529}$ & $0.566$ & $0.619$ \\
$2$ & $100$ & $0.1$ & $5.0$ & $\mathbf{0.330}$ & $0.459$ & $0.398$ \\
$2$ & $400$ & $0.03$ & $7.3$ & $\mathbf{0.195}$ & $0.416$ & $0.303$ \\
\bottomrule
\end{tabular}
\caption{Medians of the error $\operatorname{err}_T$ of~\eqref{eq:errT} in model~2. The columns ``fraction'' and $\hat d_T$ and the bold type are those of Table~\ref{tab:int}.}\label{tab:loc}
\end{table}

\begin{table}[!htb]
\centering
\small
\setlength{\tabcolsep}{4.5pt}
\begin{tabular}{rr|ccc|ccc|ccc}
\toprule
 & & \multicolumn{3}{c|}{kernel $k^{(1)} k^{(2)}$} & \multicolumn{3}{c|}{kernel $k^{(1)}$} & \multicolumn{3}{c}{IPCA with $K$ factors} \\
$s$ & $M$ & fraction & $\hat d_T$ & error & fraction & $\hat d_T$ & error & $1$ & $2$ & $3$ \\
\midrule
$0.5$ & $25$ & $0.1$ & $3.1$ & $\mathbf{0.235}$ & $0.1$ & $3.5$ & $0.253$ & $0.390$ & $0.294$ & $0.306$ \\
$0.5$ & $100$ & $0.03$ & $11.1$ & $\mathbf{0.121}$ & $0.03$ & $11.5$ & $0.129$ & $0.389$ & $0.286$ & $0.289$ \\
$0.5$ & $400$ & $0.01$ & $21.0$ & $\mathbf{0.074}$ & $0.01$ & $21.2$ & $0.076$ & $0.389$ & $0.277$ & $0.278$ \\
\addlinespace[2pt]
$2$ & $25$ & $0.3$ & $4.3$ & $\mathbf{0.517}$ & $0.3$ & $4.8$ & $0.541$ & $0.552$ & $0.634$ & $0.744$ \\
$2$ & $100$ & $0.1$ & $13.2$ & $\mathbf{0.354}$ & $0.1$ & $13.3$ & $0.369$ & $0.431$ & $0.395$ & $0.438$ \\
$2$ & $400$ & $0.1$ & $3.3$ & $\mathbf{0.230}$ & $0.1$ & $3.7$ & $0.249$ & $0.400$ & $0.309$ & $0.325$ \\
\bottomrule
\end{tabular}
\caption{Medians of the error $\operatorname{err}_T$ of~\eqref{eq:errT} in model~3 for the kernel factor estimator with the kernel $k^{(1)} k^{(2)}$, for the kernel factor estimator with the kernel $k^{(1)}$, and for IPCA. The columns ``fraction'' and $\hat d_T$ are those of Table~\ref{tab:int}, and the smallest median error is in bold type.}\label{tab:cov}
\end{table}

In all $18$ cases the kernel factor estimator has a smaller median error than IPCA with every $K$, in model~3 with each of the two kernels (Tables~\ref{tab:int} to~\ref{tab:cov}). The smallest median error of IPCA is between $1.06$ and $4.4$ times that of the kernel factor estimator, which in model~3 has the kernel $k^{(1)} k^{(2)}$. This ratio grows with $M$ in each model and for both values of $s$.

In model~1 the loading $y^{(1)} y^{(2)}$ of the factor $F_4$ is not linear in the characteristics, and the median error of IPCA is at least $0.359$ for every $K$ in all six cases. The median error of the kernel factor estimator decreases as $M$ grows, as the noise level $\lambda_*$ does (Table~\ref{tab:nl}), to $0.090$ for $s = 0.5$ and to $0.249$ for $s = 2$.

In model~2 the return function has infinitely many factors, and the average of the number of factors $\hat d_T$ of the kernel factor estimator over the panels is between $2.9$ and $7.3$ (Table~\ref{tab:loc}).

In model~3 the loadings of the kernel $k^{(1)} k^{(2)}$ can depend on the common component $\chi$, and those of the kernel $k^{(1)}$ cannot (Appendix~\ref{sec:kernelscomp}). The kernel $k^{(1)} k^{(2)}$ gives the smaller error $\operatorname{err}_T$ in each of the $120$ panels, and its median error is between $2$ and $8$ percent below that of the kernel $k^{(1)}$ (Table~\ref{tab:cov}).

The three models are kernel conditional factor models, and conditions~\cond{ass:E} and~\cond{ass:B} hold, in model~3 for the kernel $k^{(1)} k^{(2)}$ (Appendix~\ref{sec:simdetails}). So Corollary~\ref{cor:sub} applies to the kernel factor estimator, whose loadings lie in $\Gg$, and gives the bound~\eqref{eq:slow0T} in the limit $T \to \infty$ for $\lambda \ge \lambda_*$. With $\lambda = \lambda_*$ the median error is between $24$ and $48$ percent of this bound in all $18$ cases, and it is below the smallest median error of IPCA in $15$ cases (Table~\ref{tab:nl}). The cross-validation chooses a $\lambda$ below $\lambda_*$ in $17$ of the $18$ cases, and Corollary~\ref{cor:sub} does not apply to such a $\lambda$. With the chosen $\lambda$ the median error is below that with $\lambda_*$ in $16$ cases. The average of the number of factors $\hat d_T$ with the chosen $\lambda$ is above that with $\lambda_*$ in $16$ cases. In model~1 it is up to $22.3$, against at most $4.0$ with $\lambda_*$ (Tables~\ref{tab:int} and~\ref{tab:nl}).

\section{Conclusion}\label{sec:disc}

We introduce kernel conditional factor models and the kernel factor estimator. The estimator learns the loadings as functions in an RKHS, the factors and the number of factors jointly from a panel, as a minimizer of one convex problem, which a representer theorem reduces to a matrix problem. The user chooses a kernel in place of basis functions and of a number of factors, and the regularization parameter is chosen by cross-validation. The kernel can depend on a common component of the characteristics that is computed from the cross-section of the period. The estimator yields an estimate of the conditional distribution of the noise-free returns of any assets given their characteristics, and with it of their conditional means and second moments. We show that the estimator and this estimate converge as the number of periods grows, to limits that depend on the regularization parameter $\lambda$. This holds for a stationary and ergodic sequence of cross-sections with finite second moments, if problem~\eqref{eq:Pl} has a unique minimizer. For returns that are given by a kernel conditional factor model, we also show that the mean squared distance between the fitted returns and the noise-free returns is at most a multiple of the regularization parameter $\lambda$. This holds for every kernel and every $\lambda$ that is at least the noise level. In our simulations with return functions that are not linear in the characteristics, the fitted returns of the kernel factor estimator are closer to the noise-free returns than those of IPCA in all cases, by a factor of up to $4.4$.

We see three directions for further research. The first is an application to a large panel of stock returns, with the out-of-sample evaluation of \cite{KPS} and with measures of portfolio performance such as the Sharpe ratio. There the factors can be estimated again by a cross-sectional regression of the returns on the estimated loadings, which removes their shrinkage, as least squares after the Lasso \cite{BC}. The second is a theory for the choice of the regularization parameter and of the kernel from the panel. The third is a bound for the generalization error, the error at characteristics that are not in the panel. It follows from a rate of convergence in the norm of the RKHS, which we treat in \cite{BF2} for an RKHS of finite dimension.

\appendix

\section{Proofs}\label{sec:proofs}

This appendix proves the results of Sections~\ref{sec:setup} to~\ref{sec:acc}, in the order of the paper.

\subsection{Notation}\label{sec:prelim}

Let $S$ be the random linear map $S : \Hh \to \R^M$, $S f := f(\bx)$. By~\eqref{eq:kx} its adjoint is $S^* = k(\cdot, \bx^\top)$, and $S S^* = K$ for the random matrix $K := (k(x_i, x_l))_{i, l \le M}$ in $\R^{M \times M}$. For a bounded operator $W$ on $\Hh$, $S W S^*$ is the matrix $(\langle k_{x_i}, W k_{x_l}\rangle_\Hh)_{i, l \le M}$. Let $\Rr$ and $\Yy$ be the Hilbert spaces of the random vectors $b$ in $\R^M$ with
\[
\|b\|_{\Rr}^2 := \E\bigl[M^{-1} \|b\|^2\bigr] < \infty \qquad\text{and}\qquad \|b\|_{\Yy}^2 := \E\bigl[M \|b\|^2\bigr] < \infty .
\]
For $v \in \Yy$ and $b \in \Rr$, $v^\top b$ is integrable and $|\E[v^\top b]| \le \|v\|_{\Yy} \|b\|_{\Rr}$. By~\cond{ass:K}, $\br \in \Rr$. For a random function $h$ let $\mathcal E(h) := \E[M^{-1} \|\br - h(\bx)\|^2] \in [0, \infty]$, the first term of the objective of~\eqref{eq:Pl}. So $\mathcal E(h) = \|\br - h(\bx)\|_{\Rr}^2$. Let further
\[
Z_h : L^2(\Omega) \to \Hh , \qquad Z_h\, \xi := \E[\xi\, h] .
\]
For $\lambda > 0$ let $\Phi_\lambda(h) := \mathcal E(h) + 2 \lambda \|h\|_{\So}$, the objective of~\eqref{eq:Pl}. Operator norm, Hilbert-Schmidt norm and trace norm of operators are written $\|\cdot\|_{\op}$, $\|\cdot\|_{\St}$ and $\|\cdot\|_{\So}$, and the norm of $L^2(\Omega)$ is written $\|\cdot\|_{L^2}$. The norm of $L^2(\Omega; \Hh)$ is $\|h\|_2 := \E[\|h\|_\Hh^2]^{1/2}$. For bounded symmetric operators, $A \preceq B$ means that $B - A$ is positive semidefinite. If $A \succeq 0$ and $\langle f, A f\rangle = 0$, then $A f = 0$.

Let $\lambda > 0$. For loadings and factors with~\eqref{eq:finite} and their factor representation $h = \sum_j \varphi_j\, F_j$, the dual variable~\eqref{eq:gamma} is $\gamma = \lambda^{-1}\, (a - M^{-1} k(\cdot, \bx^\top)\, h(\bx))$, with $a$ as in~\eqref{eq:adef}. It need not be a random function, as $\E[\|\gamma\|_\Hh^2]$ can be infinite. By Lemma~\ref{lem:S}\ref{lem:S:a},
\begin{equation}\label{eq:gammares}
\lambda\, \langle \gamma, f\rangle_\Hh = \frac1M\, f(\bx)^\top \bigl(\br - h(\bx)\bigr) \qquad\text{for } f \in \Hh .
\end{equation}

\subsection{Proofs for Section~\ref{sec:setup}}\label{sec:proofsetup}

\begin{proof}[Proof of Proposition~\ref{prop:cfm}]
\ref{prop:cfm:iii} By Lemma~\ref{lem:holder}, the ridge penalty of all loadings and factors of $h$ is at least $2 \|h\|_{\So}$. If $\|h\|_{\So} < \infty$, the balanced loadings and factors satisfy~\eqref{eq:finite}, they are loadings and factors of $h$ by~\eqref{eq:svd}, and their ridge penalty is $2 \sum_j \sigma_j$. \ref{prop:cfm:i} follows from these two facts. \ref{prop:cfm:ii} If $h = \sum_{j \le d} \varphi_j\, F_j$, then $\ran Z_h$ lies in the closed span of $\varphi_1, \dots, \varphi_d$, so $\rk h = \rk Z_h \le d$. The balanced loadings and factors give the form~\eqref{eq:fr} with $d = \rk h$, and for $d > \rk h$ one adds loadings and factors that are $0$.
\end{proof}

\subsection{Proofs for Section~\ref{sec:kipca}}\label{sec:proofkipca}

\begin{lemma}[Minimizers and their dual variables]\label{lem:sol}
Let $\lambda > 0$.
\begin{thmlist}
\item\label{lem:sol:a} Proposition~\ref{prop:convex}\ref{prop:convex:iii} holds, and every minimizer $h$ of~\eqref{eq:Pl} satisfies $\|\br - h(\bx)\| \le \|\br\|$.
\item\label{lem:sol:b} Let $h$ be a factor representation with $\mathcal E(h) < \infty$ whose dual variable~\eqref{eq:gamma} is a random function $\gamma$. Then $h$ is a minimizer of~\eqref{eq:Pl} if and only if $\sigma_1(\gamma) \le 1$ and $\E[\langle \gamma, h\rangle_\Hh] = \|h\|_{\So}$.
\item\label{lem:sol:c} The dual variable $\gamma$ of every minimizer $h$ of~\eqref{eq:Pl} is a random function with $\|\gamma\|_\Hh^2 \le \lambda^{-2}\, \kappa\, M^{-1} \|\br\|^2$, and $h = C_h^{1/2} \gamma$.
\item\label{lem:sol:d} Let $v$ be a random vector in $\R^M$ with $\|v\|_{\Yy} < \infty$ such that $S^* v$ is a random function with $\sigma_1(S^* v) \le 1$. Then $\mathcal E(h) + 2 \lambda \|h\|_{\So} \ge 2 \lambda\, \E[v^\top \br] - \lambda^2\, \|v\|_{\Yy}^2$ for every random function $h$.
\end{thmlist}
\end{lemma}

\begin{proof}
\ref{lem:sol:a} As $\Phi_\lambda(0) = \|\br\|_{\Rr}^2 < \infty$, a minimizer exists by Lemma~\ref{lem:convex}\ref{lem:convex:i}. Let $h_1, h_2$ be minimizers. Then $h_1(\bx), h_2(\bx) \in \Rr$, and by the parallelogram identity in $\Rr$ and the convexity of the trace norm,
\[
\Phi_\lambda\bigl(\tfrac12 (h_1 + h_2)\bigr) \le \tfrac12 \Phi_\lambda(h_1) + \tfrac12 \Phi_\lambda(h_2) - \tfrac14 \|h_1(\bx) - h_2(\bx)\|_{\Rr}^2 .
\]
So $h_1(\bx) = h_2(\bx)$, then $\mathcal E(h_1) = \mathcal E(h_2)$, and so $\|h_1\|_{\So} = \|h_2\|_{\So}$. Let $h$ be a minimizer and $\Omega' := \{\|\br - h(\bx)\| \le \|\br\|\}$. By Lemma~\ref{lem:Z}\ref{lem:Z:d}, $\|1_{\Omega'} h\|_{\So} \le \|h\|_{\So}$, and $\mathcal E(1_{\Omega'} h) < \mathcal E(h)$ if $\PP(\Omega') < 1$. So $\PP(\Omega') = 1$.

\ref{lem:sol:b} By Lemma~\ref{lem:S}\ref{lem:S:a}, $M^{-1} (\br - h(\bx))^\top g(\bx) = \lambda \langle \gamma, g\rangle_\Hh$ for every random function $g$. Suppose that $\sigma_1(\gamma) \le 1$ and $\E[\langle \gamma, h\rangle] = \|h\|_{\So}$, and let $h'$ be a factor representation with $\mathcal E(h') < \infty$. Then
\[
M^{-1} \|\br - h'(\bx)\|^2 \ge M^{-1} \|\br - h(\bx)\|^2 - 2 \lambda\, \langle \gamma, h' - h\rangle_\Hh .
\]
Taking expectations and using Lemma~\ref{lem:duality}\ref{lem:duality:a} for $h'$ gives $\mathcal E(h') \ge \mathcal E(h) - 2 \lambda \|h'\|_{\So} + 2 \lambda \|h\|_{\So}$, that is, $\Phi_\lambda(h') \ge \Phi_\lambda(h)$. Conversely, let $h$ be a minimizer, and let $g$ be a factor representation with $g(\bx) \in \Rr$. For $s \in (0, 1]$,
\begin{equation}\label{eq:var}
0 \le \Phi_\lambda(h + s g) - \Phi_\lambda(h) = - 2 s \lambda\, \E[\langle \gamma, g\rangle_\Hh] + s^2 \|g(\bx)\|_{\Rr}^2 + 2 \lambda \bigl(\|h + s g\|_{\So} - \|h\|_{\So}\bigr) .
\end{equation}
With $\|h + s g\|_{\So} \le \|h\|_{\So} + s \|g\|_{\So}$, dividing by $s$ and letting $s \to 0$ gives $\E[\langle \gamma, g\rangle] \le \|g\|_{\So}$. Take $g = f\, \xi$ with $f \in \Hh$ and a bounded $\xi$ that vanishes outside $\{\kappa \le c\}$ for some $c$. Then $g(\bx) \in \Rr$ by Lemma~\ref{lem:S}\ref{lem:S:b}, and $\E[\xi\, \langle \gamma, f\rangle] \le \|\xi\|_{L^2} \|f\|_\Hh$. These $\xi$ are dense in $L^2(\Omega)$, and $\langle \gamma, f\rangle \in L^2(\Omega)$. So $\langle f, C_\gamma f\rangle = \E[\langle \gamma, f\rangle^2] \le \|f\|_\Hh^2$, that is, $\sigma_1(\gamma) \le 1$. Take $g = - h$, for which $g(\bx) \in \Rr$ as $\mathcal E(h) < \infty$, and $s \in (0, 1)$. Then $\|h + s g\|_{\So} = (1 - s) \|h\|_{\So}$, and~\eqref{eq:var} gives $\E[\langle \gamma, h\rangle] \ge \|h\|_{\So}$. The reverse inequality is Lemma~\ref{lem:duality}\ref{lem:duality:a}.

\ref{lem:sol:c} By~\ref{lem:sol:a} and Lemma~\ref{lem:S}\ref{lem:S:b}, $\|\gamma\|_\Hh^2 \le (\lambda M)^{-2} M \kappa\, \|\br - h(\bx)\|^2 \le \lambda^{-2} \kappa M^{-1} \|\br\|^2$, which is integrable by~\cond{ass:K}. So~\ref{lem:sol:b} applies to $h$, and $h = C_h^{1/2} \gamma$ by Lemma~\ref{lem:duality}\ref{lem:duality:c}.

\ref{lem:sol:d} Let $h$ be a factor representation with $\mathcal E(h) < \infty$, as $\Phi_\lambda(h) = \infty$ for all other random functions $h$. Then $h(\bx) \in \Rr$, and $\E[\langle S^* v, h\rangle_\Hh] = \E[v^\top h(\bx)]$ by Lemma~\ref{lem:S}\ref{lem:S:a}. So $2 \lambda \|h\|_{\So} \ge 2 \lambda\, \E[v^\top h(\bx)]$ by Lemma~\ref{lem:duality}\ref{lem:duality:a}. For fixed $\omega$, the function $b \mapsto M^{-1} \|\br - b\|^2 + 2 \lambda\, v^\top b$ on $\R^M$ has the minimum $2 \lambda\, v^\top \br - \lambda^2 M \|v\|^2$, which it attains at $b = \br - \lambda M v$. Hence $\Phi_\lambda(h) \ge \E\bigl[M^{-1} \|\br - h(\bx)\|^2 + 2 \lambda\, v^\top h(\bx)\bigr] \ge 2 \lambda\, \E[v^\top \br] - \lambda^2 \|v\|_{\Yy}^2$.
\end{proof}

\begin{proof}[Proof of Proposition~\ref{prop:convex}]
Let $\varphi_j$ and $F_j$, $j \le d$, be loadings and factors with~\eqref{eq:finite} and $h := \sum_j \varphi_j\, F_j$. By Proposition~\ref{prop:cfm}\ref{prop:cfm:iii}, the objective of~\eqref{eq:introP} at these loadings and factors is at least $\Phi_\lambda(h)$, with equality if and only if their ridge penalty is $2 \|h\|_{\So}$ or $\mathcal E(h) = \infty$. For every factor representation $h$, equality holds for the balanced loadings and factors. This gives~\ref{prop:convex:i} and~\ref{prop:convex:ii}, as the infimum is finite. \ref{prop:convex:iii} is Lemma~\ref{lem:sol}\ref{lem:sol:a}.
\end{proof}

\begin{proof}[Proof of Theorem~\ref{prop:foc}]
Let $\gamma$ be the dual variable~\eqref{eq:gamma} of the loadings and factors. By Lemma~\ref{lem:S}\ref{lem:S:b}, $\|a\|_\Hh^2 = M^{-2}\, \br^\top K \br \le \kappa M^{-1} \|\br\|^2$, so $a$ is a random function by~\cond{ass:K}. By Lemma~\ref{lem:steps}\ref{lem:steps:ii}, \eqref{eq:Fstep} holds if and only if $F_j = \langle \gamma, \varphi_j\rangle_\Hh$ for all $j \le d$, and then $\gamma$ is a random function and $\mathcal E(h) < \infty$. So under~\eqref{eq:Fstep} the expectation in~\eqref{eq:Lstep} exists, and by~\eqref{eq:gamma} condition~\eqref{eq:Lstep} reads
\begin{equation}\label{eq:Lgamma}
\varphi_j = \E[F_j\, \gamma] \qquad\text{for all } j \le d .
\end{equation}
By~\eqref{eq:gammares}, if $\gamma$ is a random function, then the left hand side of~\eqref{eq:managed} is $\lambda^2 \langle f, C_\gamma f\rangle_\Hh$, and~\eqref{eq:managed} says that the largest eigenvalue $\sigma_1(\gamma)^2$ of $C_\gamma$ is at most $1$.

\ref{prop:foc:i} Suppose first that~\eqref{eq:Fstep}, \eqref{eq:Lstep} and~\eqref{eq:managed} hold. Then $\gamma$ is a random function with $\sigma_1(\gamma) \le 1$, and $\mathcal E(h) < \infty$. As the series $h = \sum_j \varphi_j\, F_j$ converges in $L^2(\Omega; \Hh)$,
\[
\E[\langle \gamma, h\rangle_\Hh] = \sum_j \E\bigl[F_j \langle \gamma, \varphi_j\rangle_\Hh\bigr] = \sum_j \E[F_j^2] \quad\text{and}\quad \E[\langle \gamma, h\rangle_\Hh] = \sum_j \langle \E[F_j \gamma], \varphi_j\rangle_\Hh = \sum_j \|\varphi_j\|_\Hh^2 ,
\]
by~\eqref{eq:Lgamma}. So $\E[\langle \gamma, h\rangle]$ is half the ridge penalty, which is at least $\|h\|_{\So}$ by Proposition~\ref{prop:cfm}\ref{prop:cfm:iii}, and $\E[\langle \gamma, h\rangle] \le \|h\|_{\So}$ by Lemma~\ref{lem:duality}\ref{lem:duality:a}. Hence $\E[\langle \gamma, h\rangle] = \|h\|_{\So}$, and the ridge penalty is $2 \|h\|_{\So}$. By Lemma~\ref{lem:sol}\ref{lem:sol:b}, $h$ is a minimizer of~\eqref{eq:Pl}, and the infimum is attained by Proposition~\ref{prop:convex}\ref{prop:convex:ii}.

Conversely, suppose that the loadings and factors attain the infimum. By Proposition~\ref{prop:convex}\ref{prop:convex:ii} and Lemma~\ref{lem:sol}, $h$ is a minimizer of~\eqref{eq:Pl}, the ridge penalty is $2 \|h\|_{\So}$, $\gamma$ is a random function with $\sigma_1(\gamma) \le 1$, and $\E[\langle \gamma, h\rangle] = \|h\|_{\So}$. So~\eqref{eq:managed} holds, and
\[
\sum_j \E\bigl[F_j \langle \gamma, \varphi_j\rangle_\Hh\bigr] = \frac12 \Bigl(\sum\nolimits_j \|\varphi_j\|_\Hh^2 + \sum\nolimits_j \E[F_j^2]\Bigr) .
\]
As $\|\langle \gamma, \varphi_j\rangle\|_{L^2} = \langle \varphi_j, C_\gamma \varphi_j\rangle^{1/2} \le \|\varphi_j\|_\Hh$, the left hand side is at most $\sum_j \E[F_j^2]^{1/2} \|\langle \gamma, \varphi_j\rangle\|_{L^2}$, by the Cauchy-Schwarz inequality, which is at most $\sum_j \E[F_j^2]^{1/2} \|\varphi_j\|_\Hh$, which is at most the right hand side. The three inequalities hold for every $j$ and the sums are finite, so equality holds in each of them for every $j$. The third gives $\E[F_j^2]^{1/2} = \|\varphi_j\|_\Hh$. If $\varphi_j = 0$, then $F_j = 0 = \langle \gamma, \varphi_j\rangle$. Otherwise the second gives $\|\langle \gamma, \varphi_j\rangle\|_{L^2} = \|\varphi_j\|_\Hh = \E[F_j^2]^{1/2}$, and the first then gives $F_j = \langle \gamma, \varphi_j\rangle$. So $F_j = \langle \gamma, \varphi_j\rangle$ and $\langle \varphi_j, C_\gamma \varphi_j\rangle = \|\varphi_j\|_\Hh^2$ for all $j$. The first is~\eqref{eq:Fstep}. The second gives $C_\gamma \varphi_j = \varphi_j$, as $I - C_\gamma$ is positive semidefinite, so $\E[F_j \gamma] = \E[\langle \gamma, \varphi_j\rangle \gamma] = C_\gamma \varphi_j = \varphi_j$, which is~\eqref{eq:Lgamma}.

\ref{prop:foc:ii} The first claim is Lemma~\ref{lem:steps}\ref{lem:steps:i}. Suppose that~\eqref{eq:Fstep} holds. Then the factors are given by~\eqref{eq:Fstep} for the loadings $\varphi_j$, so Lemma~\ref{lem:Lstep} applies. By this lemma the loadings $\varphi_j$ minimize the objective over the loadings, for the factors $F_j$, if and only if~\eqref{eq:Lgamma} holds.

\ref{prop:foc:iii} Suppose that~\eqref{eq:Fstep} and~\eqref{eq:Lstep} hold. Then $\langle \varphi_j, \varphi_l\rangle_\Hh = \langle \E[F_j \gamma], \varphi_l\rangle_\Hh = \E[F_j \langle \gamma, \varphi_l\rangle_\Hh] = \E[F_j F_l]$. Moreover $C_\gamma \varphi_j = \E[\langle \gamma, \varphi_j\rangle_\Hh\, \gamma] = \E[F_j \gamma] = \varphi_j$, so $\lambda^2 \langle \varphi_j, C_\gamma \varphi_j\rangle_\Hh = \lambda^2 \|\varphi_j\|_\Hh^2$, which is equality in~\eqref{eq:managed} for $f = \varphi_j$.

Under~\eqref{eq:Fstep}, $F_j = w_j^\top \br$ for the vector $w_j := (\varphi(\bx)\, \varphi(\bx)^\top + \lambda M I_M)^{-1} \varphi_j(\bx)$, as the matrix is symmetric, and $w_j$ is a measurable function of $\bx$. For the linear kernel, $k(\cdot, \bx^\top)\, b = \bx^\top b$ for $b \in \R^M$, $\varphi(\bx) = \bx\, \Gamma$, $h(\bx) = \bx\, \Gamma F$ and $a = M^{-1} \bx^\top \br$. So~\eqref{eq:Fstep} reads $F = \Gamma^\top \bx^\top (\bx\, \Gamma \Gamma^\top \bx^\top + \lambda M I_M)^{-1} \br$, which is~\eqref{eq:FstepLin} by the matrix identity in the proof of Lemma~\ref{lem:steps}\ref{lem:steps:i}. We have $M^{-1} k(\cdot, \bx^\top)\, (\br - h(\bx)) = a - M^{-1} \bx^\top \bx\, \Gamma F$, and $\E[F_j\, a]$ exists, as $a$ is a random function and $F_j \in L^2(\Omega)$. So column $j$ of~\eqref{eq:LstepLin} is~\eqref{eq:Lstep} for $j$.
\end{proof}

\begin{proof}[Proof of Corollary~\ref{cor:zero}]
The map $a = M^{-1} S^* \br$ is a random function with $\|a\|_\Hh^2 = M^{-2}\, \br^\top K \br \le \kappa M^{-1} \|\br\|^2$, by the proof of Theorem~\ref{prop:foc}, and $\langle f, C_a f\rangle_\Hh = \E[(M^{-1} f(\bx)^\top \br)^2]$ by Lemma~\ref{lem:S}\ref{lem:S:a}. Hence $\lambda_{\max} = \sigma_1(a) \le (\tr C_a)^{1/2} < \infty$, as Section~\ref{sec:als} states. For the linear kernel on $\R^p$, $C_a = \E[a\, a^\top]$. The dual variable~\eqref{eq:gamma} of the factor representation $0$ is $a / \lambda$. By Lemma~\ref{lem:sol}\ref{lem:sol:b}, $0$ is a minimizer if and only if $\sigma_1(a / \lambda) \le 1$. Then all minimizers have the trace norm $0$ by Lemma~\ref{lem:sol}\ref{lem:sol:a}.
\end{proof}

\begin{proof}[Proof of Theorem~\ref{thm:reg}]
For the claim after Definition~\ref{def:gamma}, $f \in \Ll_\lambda$ if and only if $\langle f, C_{\gamma_\lambda} f\rangle_\Hh = \|f\|_\Hh^2$, as $I - C_{\gamma_\lambda}$ is positive semidefinite, and $\lambda^2 \langle f, C_{\gamma_\lambda} f\rangle_\Hh$ is the left hand side of~\eqref{eq:managed} for a minimizer $h$, by Lemma~\ref{lem:S}\ref{lem:S:a}. \ref{thm:reg:i} The first inequality is Lemma~\ref{lem:duality}\ref{lem:duality:b}. The next two follow from $\|\gamma_\lambda\|_\Hh^2 \le \lambda^{-2} \kappa M^{-1} \|\br - \bar\br_\lambda\|^2$ and $\|\br - \bar\br_\lambda\| \le \|\br\|$, see Lemma~\ref{lem:sol}, and the last expectation is finite by~\cond{ass:K}. \ref{thm:reg:ii} By Lemmas~\ref{lem:sol}\ref{lem:sol:b} and~\ref{lem:duality}\ref{lem:duality:c}, $u_j \in \Ll_\lambda$ and $v_j = \langle \gamma_\lambda, u_j\rangle$ for $j \le \rk h$. So $\varphi_j \in \Ll_\lambda$. As the $u_j$ are orthonormal, $\rk h \le d_\lambda$.
\end{proof}

\begin{lemma}[Set of the minimizers]\label{lem:struct}
Let $\lambda > 0$. The minimizers of~\eqref{eq:Pl} are the random functions $D \gamma_\lambda$, where $D$ is a positive semidefinite operator on $\Hh$ with $\ran D \subseteq \Ll_\lambda$ and $(D \gamma_\lambda)(\bx) = \bar\br_\lambda$. For a minimizer $h$, this operator is $D = C_h^{1/2}$. In particular every minimizer takes its values in $\Ll_\lambda$.
\end{lemma}

\begin{proof}
A minimizer $h$ satisfies $h = C_h^{1/2} \gamma_\lambda$ by Lemma~\ref{lem:sol}\ref{lem:sol:c}, and $\ran C_h^{1/2} \subseteq \Ll_\lambda$ by Lemma~\ref{lem:duality}\ref{lem:duality:c}. Conversely, let $D$ be as stated and $h := D \gamma_\lambda$. Then $h(\bx) = \bar\br_\lambda$, so $\mathcal E(h) < \infty$ and the dual variable of $h$ is $\gamma_\lambda$. By Lemma~\ref{lem:duality}\ref{lem:duality:d}, $h$ is a factor representation with $\E[\langle \gamma_\lambda, h\rangle] = \|h\|_{\So}$ and $C_h^{1/2} = D$. So $h$ is a minimizer by Lemma~\ref{lem:sol}\ref{lem:sol:b}.
\end{proof}

\begin{proof}[Proof of Proposition~\ref{prop:unique}]
Let $h$ and $h'$ be minimizers. By Lemma~\ref{lem:struct}, $h - h'$ takes its values in $\Ll_\lambda$, and $(h - h')(\bx) = 0$ by Lemma~\ref{lem:sol}\ref{lem:sol:a}. By~\cond{cond:Rl}, $h = h'$.
\end{proof}

\begin{proof}[Proof of Example~\ref{ex:managed}]
\ref{ex:managed:i} As the $u_j$ and the $v_j$ are orthonormal, $\E[a\, a^\top] = \sum_j \rho_j^2\, u_j u_j^\top$ and $u_j^\top a = \rho_j v_j$. The portfolio managed by $u_j$ has the weights $M^{-1} \bx\, u_j$ and the return $M^{-1} u_j^\top \bx^\top \br = u_j^\top a$. By Section~\ref{sec:als}, $\lambda_{\max} = \sigma_1(a)$, which is $\rho_1$ if $a \ne 0$. The set of the $j$ with $\rho_j > \lambda$ is finite. Let $h := \sum_{j : \rho_j > \lambda} (\rho_j - \lambda)\, u_j\, v_j$. Its dual variable is $\gamma = (\lambda M)^{-1} \bx^\top (\br - \bx h) = \lambda^{-1} (a - h) = \sum_j \min(\rho_j / \lambda, 1)\, u_j\, v_j$. As the $u_j$ and the $v_j$ are orthonormal, $\sigma_1(\gamma) \le 1$ and $\E[\langle \gamma, h\rangle] = \sum_{j : \rho_j > \lambda} (\rho_j - \lambda) = \|h\|_{\So}$. So $h$ is a minimizer by Lemma~\ref{lem:sol}\ref{lem:sol:b}. The minimizer is unique, as all minimizers $h$ have the same $\bx h$ and $\bx$ is injective. The second form of $h$ follows from $\rho_j v_j = u_j^\top a$.

\ref{ex:managed:ii} As $\bx^\top \bx = M I_p$ and $\bx^\top \br = M a$, \eqref{eq:FstepLin} reads $F = (\Gamma^\top \Gamma + \lambda I_d)^{-1}\, \Gamma^\top a$, and~\eqref{eq:LstepLin} reads $\Gamma\, (\lambda I_d + \E[F F^\top]) = \E[a\, F^\top]$.

\ref{ex:managed:iii} The dual variable $\gamma$ of the proof of~\ref{ex:managed:i} is $\gamma_\lambda$, and $C_{\gamma_\lambda} = \sum_j \min(\rho_j / \lambda, 1)^2\, u_j \otimes u_j$. So $\Ll_\lambda = \ker(I - C_{\gamma_\lambda})$ is the span of the $u_j$ with $\rho_j \ge \lambda$, and the minimizer has the rank $d_\lambda$ if and only if no $\rho_j$ equals $\lambda$.
\end{proof}

\subsection{Proofs for Section~\ref{sec:panel}}\label{sec:proofpanel}

In this subsection $\omega \in \Omega$ and $T \in \N$ are fixed, and~\cond{ass:E} is not used. For a random variable, vector or function $\xi$ on $\Omega$ we write $\xi_t := \xi \circ \tau^t$, and $\xi^\tau := (\xi_1, \dots, \xi_T)$. So $S_t$ is the map $f \mapsto f(\bx_t)$ of period $t$ and $\kappa_t = \kappa \circ \tau^t$. For fixed $\omega$ and $T$, and for tuples $b, b' \in \Hh^T$, let
\[
\mathcal E_T(b) := \frac1T \sum_{t=1}^T \frac{1}{M_t} \|\br_t - b_t(\bx_t)\|^2 , \qquad \langle b, b'\rangle_T := \frac1T \sum_{t=1}^T \langle b_t, b'_t\rangle_\Hh , \qquad C_b := \frac1T \sum_{t=1}^T b_t \otimes b_t ,
\]
and let $\|b\|_{\So, T}$ be the trace norm~\eqref{eq:gram} and $\Phi_{\lambda, T}(b) := \mathcal E_T(b) + 2 \lambda \|b\|_{\So, T}$ the objective of~\eqref{eq:PlT}. These are the function $\mathcal E$ of Appendix~\ref{sec:prelim}, the expectation of the inner product, the second moment operator and the trace norm for the cross-section on $(\{1, \dots, T\}, \PP_T)$, for which condition~\cond{ass:K} holds. So the results of Appendices~\ref{sec:prelim} to~\ref{sec:proofkipca} apply to it, where an event of $\PP_T$-probability one is the whole set $\{1, \dots, T\}$. For a minimizer $\hat h = (\hat h_1, \dots, \hat h_T)$ of~\eqref{eq:PlT}, Lemma~\ref{lem:sol} and Lemma~\ref{lem:duality}\ref{lem:duality:c} give, with $\hat\gamma_t := (\lambda M_t)^{-1} S_t^* (\br_t - \hat h_t(\bx_t))$ and $\hat W_T := C_{\hat h}^{1/2} = \hat C_T^{1/2}$,
\begin{equation}\label{eq:panelfacts}
\|\br_t - \hat h_t(\bx_t)\| \le \|\br_t\| , \qquad C_{\hat\gamma} \preceq I , \qquad \hat h_t = \hat W_T \hat\gamma_t \quad (t \le T) , \qquad \ran \hat W_T \subseteq \ker(I - C_{\hat\gamma}) .
\end{equation}
The facts~\eqref{eq:panelfacts} hold for every $\omega$ and every $T$. The dual variable for the panel of a tuple $f = (f_1, \dots, f_T) \in \Hh^T$ is the tuple $\gamma = (\gamma_1, \dots, \gamma_T)$ with $\gamma_t = (\lambda M_t)^{-1} S_t^* (\br_t - f_t(\bx_t))$.

\begin{lemma}[Loadings in a subspace]\label{prop:sub}
Let $\lambda > 0$, and let $\Gg$ be a closed linear subspace of $\Hh$, with the orthogonal projection $Q$ and the function $k_\Gg$ of~\eqref{eq:k0}.
\begin{thmlist}
\item\label{prop:sub:i} The function $k_\Gg$ is a measurable positive semidefinite kernel on $\X$. Its RKHS is $\Gg$ with the inner product of $\Hh$, and~\cond{ass:K} holds for the kernel $k_\Gg$. Problem~\eqref{eq:introP} for the kernel $k_\Gg$ is problem~\eqref{eq:introP} with loadings in $\Gg$, and problem~\eqref{eq:PlT} for the kernel $k_\Gg$ is problem~\eqref{eq:PlT} over $\Gg^T$.
\item\label{prop:sub:ii} Suppose that $\Gg$ contains $k_{X_1}, \dots, k_{X_N}$. Then every minimizer of~\eqref{eq:PlT} is a tuple in $\Gg^T$, and the minimizers of~\eqref{eq:PlT} over $\Gg^T$ are the minimizers of~\eqref{eq:PlT}.
\end{thmlist}
\end{lemma}

\begin{proof}
\ref{prop:sub:i} The map $z \mapsto k_z$ is measurable by Lemma~\ref{lem:S}\ref{lem:S:a}, so $k_\Gg$ is measurable, and $k_\Gg$ is positive semidefinite, as $(k_\Gg(z_i, z_l))_{i, l}$ is the Gram matrix of the vectors $Q k_{z_i}$. For $g \in \Gg$ and $z \in \X$, $Q k_z \in \Gg$ and $\langle g, Q k_z\rangle_\Hh = \langle g, k_z\rangle_\Hh = g(z)$. So $\Gg$ with the inner product of $\Hh$ is the RKHS of the kernel $(z', z) \mapsto (Q k_z)(z') = \langle Q k_z, k_{z'}\rangle_\Hh = k_\Gg(z', z)$ \cite[Theorem~2.5]{PR}, and it is separable. Finally $k_\Gg(z, z) = \|Q k_z\|_\Hh^2 \le k(z, z)$, so the random variable $\kappa$ of the kernel $k_\Gg$ is at most that of $k$, and~\cond{ass:K} holds for $k_\Gg$.

A random function for the kernel $k_\Gg$ is a random function $h$ with values in $\Gg$. Its singular value decomposition~\eqref{eq:svd} in $\Gg$ is one in $\Hh$, so its trace norm is the same for both kernels, and the norms of loadings in $\Gg$ are the same. So problem~\eqref{eq:introP} for the kernel $k_\Gg$ is problem~\eqref{eq:introP} with loadings in $\Gg$, and problem~\eqref{eq:PlT} for the kernel $k_\Gg$ is problem~\eqref{eq:PlT} over $\Gg^T$, as claimed.

\ref{prop:sub:ii} Let $Q_X$ be the orthogonal projection onto the span $\Hh_X$ of $k_{X_1}, \dots, k_{X_N}$, and $f = (f_1, \dots, f_T) \in \Hh^T$. For $t \le T$ and $i \le M_t$, $(Q_X f_t)(x_{t,i}) = \langle f_t, Q_X k_{x_{t,i}}\rangle_\Hh = f_t(x_{t,i})$. So the tuple $Q_X f := (Q_X f_1, \dots, Q_X f_T)$ has the values $f_t(\bx_t)$ of $f$, and $\|Q_X f\|_{\So, T} \le \|f\|_{\So, T}$ with equality only if $Q_X f = f$, by Lemma~\ref{lem:Z}\ref{lem:Z:e} for the cross-section on $(\{1, \dots, T\}, \PP_T)$. Hence every minimizer $f$ of~\eqref{eq:PlT} satisfies $Q_X f = f$ and is a tuple in $\Hh_X^T \subseteq \Gg^T$. So problem~\eqref{eq:PlT} over $\Gg^T$ has the minimum of~\eqref{eq:PlT}, and the two problems have the same minimizers.
\end{proof}

\begin{proof}[Proof of Theorem~\ref{thm:matrix}]
\ref{thm:matrix:i} is Lemma~\ref{prop:sub}\ref{prop:sub:ii} for the span of $k_{X_1}, \dots, k_{X_N}$, which is closed as its dimension is finite.

\ref{thm:matrix:ii} As $\psi_1, \dots, \psi_p$ are an orthonormal basis of $\Gg$, the map from $G$ to the tuple~\eqref{eq:tupleG} is a bijection onto $\Gg^T$, and this tuple $f$ has the Gram matrix $(\langle f_s, f_t\rangle_\Hh)_{s, t \le T} = (g_s^\top g_t)_{s, t \le T} = G G^\top$. By Lemma~\ref{lem:gram}, its rank is $\rk G G^\top = \rk G$ and its trace norm is $T^{-1/2} \tr\, (G G^\top)^{1/2} = T^{-1/2} \|G\|_*$. By Proposition~\ref{prop:cfm}\ref{prop:cfm:ii}, it has $\rk G$ factors. As $f_t(\bx_t) = \psi(\bx_t)\, g_t$, the two objectives agree. So $G$ is a minimizer of~\eqref{eq:PG} if and only if its tuple is a minimizer of~\eqref{eq:PlT} over $\Gg^T$.

\ref{thm:matrix:iii} The matrix $G G^\top$ has the eigenvalues $s_j^2$ with the eigenvectors $q_j$, $j \le \rk G$. By Lemma~\ref{lem:gram}, the tuple $f$ of~\eqref{eq:tupleG} has the singular values $\sigma_j = s_j / T^{1/2}$, and~\eqref{eq:svd} holds with $v_j = T^{1/2} q_j$ and $u_j = s_j^{-1} \sum_t q_{t,j}\, f_t = s_j^{-1} \sum_l (q_j^\top G)_l\, \psi_l = \sum_l e_{j,l}\, \psi_l$, as $q_j^\top G = s_j\, e_j^\top$. The loadings and factors~\eqref{eq:Gbalanced} are $\sigma_j^{1/2} u_j$ and $\sigma_j^{1/2} v_j$.

\ref{thm:matrix:iv} follows from Lemma~\ref{prop:sub}\ref{prop:sub:ii} and from~\ref{thm:matrix:ii}.
\end{proof}

\begin{proof}[Proof of Proposition~\ref{prop:gap}]
For $G \in \R^{T \times p}$ and $t \le T$,
\begin{equation}\label{eq:expandG}
\begin{aligned}
\frac{1}{M_t} \bigl\|\br_t - \psi(\bx_t)\, g_t\bigr\|^2 &= c_t - 2\, a_t^\top g_t + g_t^\top B_t\, g_t , \\
\frac{1}{M_t} \bigl(\br_t - \psi(\bx_t)\, g_t\bigr)^\top \br_t &= c_t - a_t^\top g_t .
\end{aligned}
\end{equation}
The first identity gives~\eqref{eq:PGsumm} and the rows of the gradient. By Theorem~\ref{thm:matrix}\ref{thm:matrix:ii} for the linear kernel on $\R^p$, problem~\eqref{eq:PG} is problem~\eqref{eq:PlT} for the cross-section $t \mapsto (\psi(\bx_t), \br_t)$ on $(\{1, \dots, T\}, \PP_T)$ with the linear kernel on $\R^p$. The dual variable of the matrix $G$ for this cross-section is the tuple of the vectors $(\lambda M_t)^{-1} \psi(\bx_t)^\top (\br_t - \psi(\bx_t)\, g_t) = \lambda^{-1} (a_t - B_t\, g_t) \in \R^p$, which are the rows of $Y_G$. Its second moment operator is $T^{-1}\, Y_G^\top Y_G$, so its largest singular value is $T^{-1/2} \|Y_G\|_{\op}$, and the expectation of its inner product with a matrix $G' \in \R^{T \times p}$ is $T^{-1} \tr(Y_G^\top G')$. The trace norm of $G$ for this cross-section is $T^{-1/2} \|G\|_*$.

\ref{prop:gap:i} Let $v_t := (\br_t - \psi(\bx_t)\, g_t) / (\lambda M_t\, \eta_G)$ for $t \le T$. The vectors $\psi(\bx_t)^\top v_t$ are the rows of $Y_G / \eta_G$, so the largest singular value of their tuple is at most $1$. By Lemma~\ref{lem:sol}\ref{lem:sol:d}, the minimum of~\eqref{eq:PG} is at least $2 \lambda\, T^{-1} \sum_t v_t^\top \br_t - \lambda^2\, T^{-1} \sum_t M_t \|v_t\|^2$. By~\eqref{eq:expandG} this number is $\underline\Phi_{\lambda, T}(G)$.

\ref{prop:gap:ii} If $\Phi_{\lambda, T}(G) = \underline\Phi_{\lambda, T}(G)$, then $G$ is a minimizer, as the minimum lies between $\underline\Phi_{\lambda, T}(G)$ and $\Phi_{\lambda, T}(G)$. Conversely, let $G$ be a minimizer. By Lemma~\ref{lem:sol}\ref{lem:sol:b}, $T^{-1/2} \|Y_G\|_{\op} \le 1$, so $\eta_G = 1$, and $T^{-1} \tr(Y_G^\top G) = T^{-1/2} \|G\|_*$. Let $E := T^{-1} \sum_t M_t^{-1} \|\br_t - \psi(\bx_t)\, g_t\|^2$. By~\eqref{eq:expandG}, $T^{-1} \sum_t (c_t - a_t^\top g_t) = E + T^{-1} \sum_t (a_t - B_t\, g_t)^\top g_t = E + \lambda\, T^{-1} \tr(Y_G^\top G)$. So $\underline\Phi_{\lambda, T}(G) = 2 E + 2 \lambda\, T^{-1} \tr(Y_G^\top G) - E = E + 2 \lambda\, T^{-1/2} \|G\|_* = \Phi_{\lambda, T}(G)$.
\end{proof}

\begin{lemma}[Duality gap along a minimizing sequence]\label{lem:gapseq}
Let $\lambda > 0$ and $T \in \N$.
\begin{thmlist}
\item\label{lem:gapseq:i} Let $G_n \in \R^{T \times p}$, $n \in \N$, be matrices such that $\Phi_{\lambda, T}(G_n)$ tends to the minimum of~\eqref{eq:PG} as $n \to \infty$. Then $\Phi_{\lambda, T}(G_n) - \underline\Phi_{\lambda, T}(G_n) \to 0$.
\item\label{lem:gapseq:ii} For every tolerance $\vartheta \in (0, 1)$ and every start $G^0 \in \R^{T \times p}$, Algorithm~\ref{alg:pg} stops after finitely many iterations. If it stops at step 2, the matrix $0$ is a minimizer of~\eqref{eq:PG}.
\end{thmlist}
\end{lemma}

\begin{proof}
\ref{lem:gapseq:i} Let $G^*$ be a minimizer of~\eqref{eq:PG}, $G \in \R^{T \times p}$, and $\delta(G) := T^{-1} \sum_{t \le T} M_t^{-1} \|\psi(\bx_t)\, (g_t - g^*_t)\|^2$. For $t \le T$,
\[
\frac{1}{M_t} \bigl\|\br_t - \psi(\bx_t)\, g_t\bigr\|^2 = \frac{1}{M_t} \bigl\|\br_t - \psi(\bx_t)\, g^*_t\bigr\|^2 - 2\, (a_t - B_t\, g^*_t)^\top (g_t - g^*_t) + \frac{1}{M_t} \bigl\|\psi(\bx_t)\, (g_t - g^*_t)\bigr\|^2 ,
\]
and $(a_t - B_t\, g^*_t)^\top$ is $\lambda$ times row $t$ of $Y_{G^*}$. So the first term of~\eqref{eq:PG} at $G$ is its value at $G^*$ minus $2 \lambda\, T^{-1} \tr\bigl(Y_{G^*}^\top (G - G^*)\bigr)$ plus $\delta(G)$. By Lemma~\ref{lem:sol}\ref{lem:sol:b} for the cross-section $t \mapsto (\psi(\bx_t), \br_t)$ of the proof of Proposition~\ref{prop:gap}, $T^{-1/2} \|Y_{G^*}\|_{\op} \le 1$ and $T^{-1} \tr(Y_{G^*}^\top G^*) = T^{-1/2} \|G^*\|_*$, and by Lemma~\ref{lem:duality}\ref{lem:duality:a}, $T^{-1} \tr(Y_{G^*}^\top G) \le T^{-1/2} \|G\|_*$. So
\begin{equation}\label{eq:deltaG}
\Phi_{\lambda, T}(G) - \Phi_{\lambda, T}(G^*) \ge \delta(G) .
\end{equation}
The numbers $a_t^\top g_t = M_t^{-1} \br_t^\top \psi(\bx_t)\, g_t$ and $g_t^\top B_t\, g_t = M_t^{-1} \|\psi(\bx_t)\, g_t\|^2$ and the vectors $B_t\, g_t = M_t^{-1} \psi(\bx_t)^\top \psi(\bx_t)\, g_t$ are continuous functions of the values $\psi(\bx_t)\, g_t$, $t \le T$. So $Y_G$, $\eta_G$ and $\underline\Phi_{\lambda, T}(G)$ are continuous functions of these values. Let $G_n$ be matrices such that $\Phi_{\lambda, T}(G_n)$ tends to the minimum $\Phi_{\lambda, T}(G^*)$. By~\eqref{eq:deltaG}, $\delta(G_n) \to 0$, so these values for $G_n$ converge to those for $G^*$. Hence $\underline\Phi_{\lambda, T}(G_n) \to \underline\Phi_{\lambda, T}(G^*) = \Phi_{\lambda, T}(G^*)$ by Proposition~\ref{prop:gap}\ref{prop:gap:ii}, and the duality gap of $G_n$ tends to $0$.

\ref{lem:gapseq:ii} If $\bar b = 0$, then $B_t = 0$, and hence $\psi(\bx_t) = 0$ and $a_t = 0$, for all $t \le T$. So $\Phi_{\lambda, T}(G) = T^{-1} \sum_t c_t + 2 \lambda\, T^{-1/2}\, \|G\|_* \ge \Phi_{\lambda, T}(0)$ for all $G$. If $c_t = 0$ for all $t \le T$, then $\Phi_{\lambda, T}(0) = 0 \le \Phi_{\lambda, T}(G)$ for all $G$. In both cases the matrix $0$ is a minimizer of~\eqref{eq:PG}, and the algorithm stops at step 2. Let $\bar b > 0$ and $c_t > 0$ for some $t \le T$. The gradient $\nabla(G)$ is Lipschitz continuous for the Frobenius norm with the constant $2 \bar b / T$, and the step size $\alpha$ is the inverse of this constant. The proximal map of $\alpha$ times the penalty subtracts $2 \lambda \alpha / T^{1/2}$ from every singular value and sets the negative values to $0$ \cite{CCS}. So steps 3 and 4 are one iteration of the proximal gradient method with a constant step size, and the objective at its iterates tends to the minimum for every start \cite{BT}. The minimum is positive, as $\Phi_{\lambda, T}(0) = T^{-1} \sum_t c_t > 0$ and $\Phi_{\lambda, T}(G) \ge 2 \lambda\, T^{-1/2}\, \|G\|_* > 0$ for $G \ne 0$. So by~\ref{lem:gapseq:i} the duality gap of the iterates is at most $\vartheta$ times their objective after finitely many iterations.
\end{proof}

\subsection{Proofs for Section~\ref{sec:comp}}\label{sec:proofcomp}

The notation of Appendix~\ref{sec:proofpanel} is used. Condition~\cond{ass:E} holds in the proofs of Theorems~\ref{thm:panel} and~\ref{thm:scen}.

Theorem~\ref{thm:panel} is stated for fixed versions of $\bar\br_\lambda$ and $h_\lambda$, which are defined up to events of probability $0$. Under~\cond{ass:E}, $\tau$ preserves $\PP$. As $\N$ is countable, two versions $\bar\br_\lambda$ and $\bar\br'_\lambda$ of the fitted returns satisfy $\bar\br_\lambda \circ \tau^t = \bar\br'_\lambda \circ \tau^t$ for all $t \in \N$ outside an event of probability $0$, and the same holds for $h_\lambda$. So Theorem~\ref{thm:panel} holds for every version.

\begin{proof}[Proof of Theorem~\ref{thm:panel}]
The proof has five steps. Step 1 bounds the minimum of~\eqref{eq:PlT} from above by its objective at the tuple $h^\tau$ of a minimizer $h$ of~\eqref{eq:Pl}. Step 2 bounds the objective of~\eqref{eq:PlT} at a minimizer $\hat h$ of~\eqref{eq:PlT} from below and gives~\ref{thm:panel:i}. Step 3 shows that the dual variables of $\hat h$ and of $h^\tau$ are close. Step 4 gives~\ref{thm:panel:ii} from this, and Step 5 gives~\ref{thm:panel:iii} and~\ref{thm:panel:iv} if the minimizer of~\eqref{eq:Pl} is unique.

Fix a minimizer $h$ of~\eqref{eq:Pl}, with balanced loadings $\varphi_j$ and factors $F_j$, $j \le d := \rk h$, where $d \le d_\lambda < \infty$ by Theorem~\ref{thm:reg}, and fix versions of the $F_j$. Let $h := \sum_j \varphi_j\, F_j$, $\bar\br_\lambda := h(\bx)$ and $\gamma := (\lambda M)^{-1} S^* (\br - h(\bx))$ everywhere on $\Omega$. Then $\gamma$ is a version of $\gamma_\lambda$. Let $\Omega'$ be an event of probability one on which $\|\br - h(\bx)\| \le \|\br\|$ and $h = C_h^{1/2} \gamma$ (Lemma~\ref{lem:sol}). Let $\Pi_\lambda$ be the orthogonal projection onto $\Ll_\lambda$, and $\mathcal S$ the space of the symmetric operators $D$ on $\Hh$ with $D = \Pi_\lambda D \Pi_\lambda$, which has finite dimension. For $c \in \N$ and $D \in \mathcal S$ let
\[
\zeta_c(D) := 1_{\{\kappa \le c\}}\, M^{-1} \bigl\|S (D \gamma - h)\bigr\|^2 \le 2 c \bigl(\|D\|_{\op}^2 \|\gamma\|_\Hh^2 + \|h\|_\Hh^2\bigr) .
\]
This is a polynomial of degree $2$ in $D \in \mathcal S$. Its coefficients are integrable, as they are linear combinations of its values at finitely many $D \in \mathcal S$. Let $\Omega_0$ be the set of the $\omega \in \bigcap_{t \in \N} \tau^{-t}(\Omega')$ at which the averages $T^{-1} \sum_{t \le T} \xi_t$ converge to $\E[\xi]$ for the $\xi$ of (A1) to (A3). It has probability one by Lemma~\ref{lem:erg}, as $\tau$ preserves $\PP$.
\begin{itemize}
\item[(A1)] The random variables $M^{-1} \|\br\|^2$, $M^{-1} \|\br - h(\bx)\|^2$, $\langle \gamma, h\rangle_\Hh$, $\|\gamma\|_\Hh^2$, $F_j^2$ for $j \le d$, and $\kappa M^{-1} \|\br\|^2\, 1_{\{\kappa > c\}}$ for $c \in \N \cup \{0\}$.
\item[(A2)] $\gamma \otimes \gamma$ in the space of the trace class operators on $\Hh$, and $h$ in $\Hh$.
\item[(A3)] The coefficients of the polynomials $\zeta_c$, $c \in \N$.
\end{itemize}
The random variables in (A1) are integrable by~\cond{ass:K}, as $\gamma$ and $h$ are random functions and $F_j \in L^2(\Omega)$. For (A2), the trace class operators on the separable space $\Hh$ are a separable Banach space, and $f \mapsto f \otimes f$ is continuous from $\Hh$ to this space, as $\|f \otimes f - g \otimes g\|_{\So} \le \|f - g\|_\Hh\, (\|f\|_\Hh + \|g\|_\Hh)$. So $\gamma \otimes \gamma$ is measurable with $\|\gamma \otimes \gamma\|_{\So} = \|\gamma\|_\Hh^2$, which is integrable. Its Bochner integral $B$ satisfies $\langle f, B f\rangle = \E[\langle \gamma, f\rangle^2]$ for $f \in \Hh$, so $B = C_\gamma$, and the average of $(\gamma \otimes \gamma) \circ \tau^t = \gamma_t \otimes \gamma_t$ over $t \le T$ is $C_{\gamma^\tau}$.
Fix $\omega \in \Omega_0$. In the rest of the proof, $o(1)$ stands for a sequence that tends to $0$ as $T \to \infty$ and does not depend on the choice of the kernel factor estimators $\hat h$.

\emph{Step 1.} The tuple $h^\tau$ has the loadings $\varphi_j$ and the factors $(F_j \circ \tau^t)_{t \le T}$. By Proposition~\ref{prop:cfm}\ref{prop:cfm:iii} for the panel and (A1),
\[
\Phi_{\lambda, T}(h^\tau) \le \mathcal E_T(h^\tau) + \lambda \Bigl(\sum\nolimits_j \|\varphi_j\|_\Hh^2 + \sum\nolimits_j \frac1T \sum_{t=1}^T (F_j \circ \tau^t)^2\Bigr) = \mathcal E(h) + 2 \lambda \|h\|_{\So} + o(1) .
\]

\emph{Step 2.} Let $b \in \Hh^T$ and $\delta_T(b) := T^{-1} \sum_{t \le T} M_t^{-1} \|b_t(\bx_t) - h_t(\bx_t)\|^2$. As $M_t^{-1} (\br_t - h_t(\bx_t))^\top (b_t - h_t)(\bx_t) = \lambda \langle \gamma_t, b_t - h_t\rangle_\Hh$,
\begin{equation}\label{eq:expand}
\mathcal E_T(b) = \mathcal E_T(h^\tau) - 2 \lambda\, \langle \gamma^\tau, b - h^\tau\rangle_T + \delta_T(b) .
\end{equation}
By Lemma~\ref{lem:duality}\ref{lem:duality:a} for the panel, $\langle \gamma^\tau, b\rangle_T \le \|C_{\gamma^\tau}\|_{\op}^{1/2}\, \|b\|_{\So, T}$, and $\|C_{\gamma^\tau}\|_{\op} \to \|C_\gamma\|_{\op} \le 1$ by (A2). For a minimizer $\hat h$ of~\eqref{eq:PlT}, $2 \lambda \|\hat h\|_{\So, T} \le \Phi_{\lambda, T}(0) = T^{-1} \sum_{t \le T} M_t^{-1} \|\br_t\|^2$, which is bounded by (A1). So $\langle \gamma^\tau, \hat h\rangle_T \le \|\hat h\|_{\So, T} + o(1)$, and~\eqref{eq:expand} and (A1) give
\[
\Phi_{\lambda, T}(\hat h) \ge \mathcal E_T(h^\tau) + 2 \lambda \langle \gamma^\tau, h^\tau\rangle_T + \delta_T(\hat h) - o(1) = \mathcal E(h) + 2 \lambda\, \E[\langle \gamma, h\rangle_\Hh] + \delta_T(\hat h) - o(1) .
\]
Here $\E[\langle \gamma, h\rangle] = \|h\|_{\So}$ by Lemma~\ref{lem:sol}\ref{lem:sol:b}. As $\Phi_{\lambda, T}(\hat h) \le \Phi_{\lambda, T}(h^\tau)$, Step 1 gives $\delta_T(\hat h) = o(1)$. This is~\ref{thm:panel:i}, as $h_t(\bx_t) = \bar\br_\lambda \circ \tau^t$. Moreover $\Phi_{\lambda, T}(\hat h) \to \Phi_\lambda(h)$ and $|\mathcal E_T(\hat h)^{1/2} - \mathcal E_T(h^\tau)^{1/2}| \le \delta_T(\hat h)^{1/2}$, so
\begin{equation}\label{eq:normconv}
\|\hat h\|_{\So, T} = \|h\|_{\So} + o(1) .
\end{equation}

\emph{Step 3.} We show that
\begin{equation}\label{eq:gammaconv}
\frac1T \sum_{t=1}^T \|\hat\gamma_t - \gamma_t\|_\Hh^2 = o(1) \qquad\text{and}\qquad \varepsilon_T := \|C_{\hat\gamma} - C_\gamma\|_{\op} = o(1) .
\end{equation}
By Lemma~\ref{lem:S}\ref{lem:S:b}, $\|\hat\gamma_t - \gamma_t\|_\Hh^2 \le \lambda^{-2} \kappa_t M_t^{-1} \|\hat h_t(\bx_t) - h_t(\bx_t)\|^2$, and $\|\hat\gamma_t\|_\Hh^2$ and $\|\gamma_t\|_\Hh^2$ are at most $\lambda^{-2} \kappa_t M_t^{-1} \|\br_t\|^2$, by~\eqref{eq:panelfacts} and the choice of $\Omega'$. So, for $c \in \N$,
\[
\frac1T \sum_{t=1}^T \|\hat\gamma_t - \gamma_t\|_\Hh^2 \le \frac{c}{\lambda^2}\, \delta_T(\hat h) + \frac{4}{\lambda^2 T} \sum_{t=1}^T \frac{\kappa_t}{M_t} \|\br_t\|^2\, 1_{\{\kappa_t > c\}} .
\]
The first term is $o(1)$. By (A1) the second tends to $4 \lambda^{-2}\, \E[\kappa M^{-1} \|\br\|^2 1_{\{\kappa > c\}}]$, which tends to $0$ as $c \to \infty$ by~\cond{ass:K}. This is the first claim. By the Cauchy-Schwarz inequality,
\[
\|C_{\hat\gamma} - C_{\gamma^\tau}\|_{\So} \le \frac1T \sum_{t=1}^T \|\hat\gamma_t - \gamma_t\|_\Hh \bigl(\|\hat\gamma_t\|_\Hh + \|\gamma_t\|_\Hh\bigr) = o(1) ,
\]
as $T^{-1} \sum_{t \le T} (\|\hat\gamma_t\|_\Hh^2 + \|\gamma_t\|_\Hh^2)$ is bounded by (A1) with $c = 0$. With (A2) this gives the second claim.

\emph{Step 4.} The operator $C_\gamma$ is compact and positive semidefinite with $C_\gamma \preceq I$, and $\Ll_\lambda$ is its eigenspace for the eigenvalue $1$. So there is an $\eta > 0$ with $\langle g, C_\gamma g\rangle \le (1 - 2 \eta) \|g\|_\Hh^2$ for all $g$ orthogonal to $\Ll_\lambda$. Let $f \in \ker(I - C_{\hat\gamma})$ with $\|f\|_\Hh = 1$. As $C_\gamma \Pi_\lambda f = \Pi_\lambda f$ is orthogonal to $f - \Pi_\lambda f$,
\[
1 = \langle f, C_{\hat\gamma} f\rangle \le \langle f, C_\gamma f\rangle + \varepsilon_T \le \|\Pi_\lambda f\|_\Hh^2 + (1 - 2 \eta)\, \|f - \Pi_\lambda f\|_\Hh^2 + \varepsilon_T = 1 - 2 \eta\, \|f - \Pi_\lambda f\|_\Hh^2 + \varepsilon_T .
\]
So the orthogonal projection $\hat Q$ onto $\ker(I - C_{\hat\gamma})$ satisfies
\begin{equation}\label{eq:Qhat}
\|(I - \Pi_\lambda)\, \hat Q\|_{\op}^2 \le \varepsilon_T / (2 \eta) .
\end{equation}
If $\varepsilon_T < 2 \eta$, then $\Pi_\lambda$ is injective on $\ker(I - C_{\hat\gamma})$, and by~\eqref{eq:panelfacts}, $\hat d_T = \rk \hat W_T \le \dim \ker(I - C_{\hat\gamma}) \le d_\lambda$. This is~\ref{thm:panel:ii}.

\emph{Step 5.} Suppose now that $h$ is the unique minimizer of~\eqref{eq:Pl}, and let $W := C_h^{1/2}$. By~\eqref{eq:panelfacts}, $\hat W_T = \hat Q \hat W_T \hat Q$. By~\eqref{eq:Qhat} and~\eqref{eq:normconv},
\[
\|\hat W_T - \Pi_\lambda \hat W_T \Pi_\lambda\|_{\So} \le \|(I - \Pi_\lambda) \hat W_T\|_{\So} + \|\Pi_\lambda \hat W_T (I - \Pi_\lambda)\|_{\So} \le 2\, \|(I - \Pi_\lambda) \hat Q\|_{\op}\, \tr \hat W_T = o(1) .
\]
The operators $\Pi_\lambda \hat W_T \Pi_\lambda$ lie in a bounded subset of $\mathcal S$. So every sequence of $T$ has a subsequence along which $\hat W_T \to \bar D$ in trace norm, for a positive semidefinite $\bar D \in \mathcal S$. Along it,
\[
\frac1T \sum_{t=1}^T \|\hat h_t - \bar D \gamma_t\|_\Hh^2 \le 2 \|\hat W_T\|_{\op}^2\, \frac1T \sum_{t=1}^T \|\hat\gamma_t - \gamma_t\|_\Hh^2 + 2 \|\hat W_T - \bar D\|_{\op}^2\, \frac1T \sum_{t=1}^T \|\gamma_t\|_\Hh^2 \to 0
\]
by~\eqref{eq:panelfacts}, \eqref{eq:gammaconv} and (A1). For $c \in \N$, by Lemma~\ref{lem:S}\ref{lem:S:b},
\[
\frac1T \sum_{t=1}^T \zeta_c(\bar D)_t \le \frac{2 c}{T} \sum_{t=1}^T \|\bar D \gamma_t - \hat h_t\|_\Hh^2 + 2\, \delta_T(\hat h) \to 0 ,
\]
and the left hand side tends to $\E[\zeta_c(\bar D)]$ by (A3). So $(\bar D \gamma)(\bx) = h(\bx) = \bar\br_\lambda$. By Lemma~\ref{lem:struct}, $\bar D \gamma$ is a minimizer of~\eqref{eq:Pl}, so $\bar D \gamma = h$ and $\bar D = C_h^{1/2} = W$. The limit does not depend on the subsequence. Hence $\hat C_T^{1/2} = \hat W_T \to W$ in trace norm, $\hat C_T = \hat W_T^2 \to W^2 = C_h$ in trace norm, and, as $h_t = W \gamma_t$,
\[
\frac1T \sum_{t=1}^T \|\hat h_t - h_t\|_\Hh^2 \to 0 .
\]
Then $\|\bar h_T - T^{-1} \sum_{t \le T} h_t\|_\Hh \to 0$, and $T^{-1} \sum_{t \le T} h_t \to \E[h]$ by (A2). This is~\ref{thm:panel:iii}. \ref{thm:panel:iv} The rank is lower semicontinuous for the convergence in operator norm, and $\hat d_T = \rk \hat C_T$. So $\liminf_T \hat d_T \ge \rk C_h = \rk h$, and with~\ref{thm:panel:ii}, $\hat d_T = \rk h$ for all large $T$ if $\rk h = d_\lambda$.
\end{proof}

\begin{proof}[Proof of Theorem~\ref{thm:scen}]
Let $\Omega_0$ be an event of probability one on which the statements of Theorem~\ref{thm:panel} hold, for a fixed version of the minimizer $h_\lambda$, and $\nu_T := T^{-1} \sum_{t \le T} \delta_{h_\lambda \circ \tau^t}$. Let $\mathcal T$ be the set of Lemma~\ref{lem:class} for $\mathbb S = \Hh$. By Lemma~\ref{lem:erg} for the integrable random variables $g(h_\lambda)$, $g \in \mathcal T$, and $\|h_\lambda\|_\Hh^2$, there is an event of probability one on which $\int g\, d\nu_T \to \int g\, d\PP_{h_\lambda}$ for all $g \in \mathcal T$ and $\int \|f\|_\Hh^2\, \nu_T(df) \to \int \|f\|_\Hh^2\, \PP_{h_\lambda}(df)$. Let $\Omega_1$ be its intersection with $\Omega_0$, and fix $\omega \in \Omega_1$. By Lemma~\ref{lem:class}, $\nu_T \to \PP_{h_\lambda}$ weakly. On a complete separable metric space, weak convergence together with the convergence of the second moments is convergence in $\Wd$ \cite[Definition~6.8 and Theorem~6.9]{Vil}. So $\Wd(\nu_T, \PP_{h_\lambda}) \to 0$. The measure on $\Hh \times \Hh$ that gives the weight $1 / T$ to each of the pairs $(\hat h_t, h_\lambda \circ \tau^t)$, $t \le T$, has the marginals $\hat \PP_T$ and $\nu_T$. So by Theorem~\ref{thm:panel}\ref{thm:panel:iii}
\[
\Wd(\hat \PP_T, \nu_T)^2 \le \frac1T \sum_{t=1}^T \|\hat h_t - h_\lambda \circ \tau^t\|_\Hh^2 \to 0 ,
\]
and the triangle inequality for $\Wd$ gives~\ref{thm:scen:i}. The event $\Omega_1$ does not depend on the choice of the kernel factor estimators. \ref{thm:scen:ii} By Lemma~\ref{lem:couple}, $\Wd(\hat \PP_T \circ S_{\bx'}^{-1}, \PP_{h_\lambda} \circ S_{\bx'}^{-1}) \le c^{1/2}\, \Wd(\hat \PP_T, \PP_{h_\lambda})$ for all $n \in \N$ and $\bx' \in \X^n$ with $n\, \kappa(\bx') \le c$. The right hand side does not depend on $n$ and $\bx'$, and it converges to $0$ on $\Omega_1$ by~\ref{thm:scen:i}.
\end{proof}

\subsection{Proofs for Section~\ref{sec:acc}}\label{sec:proofacc}

\begin{lemma}[Noise and minimizers]\label{lem:basic}
Let $(\bx, h_0, \be)$ be a kernel conditional factor model with the returns $\br$ and the noise level $\lambda_{\max}(\be)$, and let $a_{\be} := M^{-1} S^* \be$.
\begin{thmlist}
\item\label{lem:basic:a} $a_{\be}$ is a random function, $\langle a_{\be}, f\rangle_\Hh = M^{-1} f(\bx)^\top \be$ for $f \in \Hh$, and $\lambda_{\max}(\be) = \sigma_1(a_{\be})$.
\item\label{lem:basic:b} Let $\Delta$ be a factor representation with $\Delta(\bx) \in \Rr$. Then $M^{-1} \be^\top \Delta(\bx) = \langle a_{\be}, \Delta\rangle_\Hh$ is integrable, and $\E[\langle a_{\be}, \Delta\rangle_\Hh] \le \lambda_{\max}(\be)\, \|\Delta\|_{\So}$.
\item\label{lem:basic:c} Let $\lambda > 0$, let $h$ be a minimizer of~\eqref{eq:Pl}, and $\Delta := h - h_0$. Then $\Delta$ is a factor representation with $\Delta(\bx) \in \Rr$, and
\begin{equation}\label{eq:basic}
\|\Delta(\bx)\|_{\Rr}^2 \le \E[\langle a_{\be}, \Delta\rangle_\Hh] + \lambda\, \bigl(\|h_0\|_{\So} - \|h\|_{\So}\bigr) .
\end{equation}
\item\label{lem:basic:d} In~\ref{lem:basic:c},
\begin{equation}\label{eq:basic2}
\|\Delta(\bx)\|_{\Rr}^2 \le \bigl(\lambda + \lambda_{\max}(\be)\bigr)\, \|h_0\|_{\So} - \bigl(\lambda - \lambda_{\max}(\be)\bigr)\, \|h\|_{\So} .
\end{equation}
\end{thmlist}
\end{lemma}

\begin{proof}
\ref{lem:basic:a} By Lemma~\ref{lem:S}, $\|a_{\be}\|_\Hh^2 \le \kappa\, M^{-1} \|\be\|^2$, which is integrable by~\cond{ass:K} for $(\bx, \be)$, and $\langle a_{\be}, f\rangle_\Hh = M^{-1} f(\bx)^\top \be$. So $\langle f, C_{a_{\be}} f\rangle_\Hh = \E[(M^{-1} f(\bx)^\top \be)^2]$, and the supremum of its square root over the $f$ with $\|f\|_\Hh \le 1$ is $\sigma_1(a_{\be})$. \ref{lem:basic:b} By Lemma~\ref{lem:S}\ref{lem:S:a}, $M^{-1} \be^\top \Delta(\bx) = \langle a_{\be}, \Delta\rangle_\Hh$, and it is integrable as $\be \in \Rr$ and $\Delta(\bx) \in \Rr$. The inequality is Lemma~\ref{lem:duality}\ref{lem:duality:a} with~\ref{lem:basic:a}.

\ref{lem:basic:c} By Lemma~\ref{lem:Z}\ref{lem:Z:c} and Proposition~\ref{prop:cfm}\ref{prop:cfm:i}, $\Delta$ is a factor representation. By~\cond{ass:K} for $(\bx, h_0(\bx))$ and $(\bx, \be)$, $h_0(\bx) \in \Rr$ and $\be \in \Rr$, so $\mathcal E(h_0) = \|\be\|_{\Rr}^2 < \infty$. As $\mathcal E(h) < \infty$, $h(\bx) \in \Rr$ and $\Delta(\bx) \in \Rr$. Let $\gamma$ be the dual variable of $h$. By Lemma~\ref{lem:sol}\ref{lem:sol:b} and~\ref{lem:sol:c}, $\gamma$ is a random function with $\sigma_1(\gamma) \le 1$ and $\E[\langle \gamma, h\rangle_\Hh] = \|h\|_{\So}$, and by Lemma~\ref{lem:S}\ref{lem:S:a}, $M^{-1} (\br - h(\bx))^\top \Delta(\bx) = \lambda\, \langle \gamma, \Delta\rangle_\Hh$. As $\br - h_0(\bx) = (\br - h(\bx)) + \Delta(\bx)$,
\[
\frac1M \|\br - h_0(\bx)\|^2 = \frac1M \|\br - h(\bx)\|^2 + 2 \lambda\, \langle \gamma, h\rangle_\Hh - 2 \lambda\, \langle \gamma, h_0\rangle_\Hh + \frac1M \|\Delta(\bx)\|^2 .
\]
Taking expectations and using $\E[\langle \gamma, h_0\rangle_\Hh] \le \|h_0\|_{\So}$, which is Lemma~\ref{lem:duality}\ref{lem:duality:a}, gives
\begin{equation}\label{eq:strong}
\mathcal E(h_0) + 2 \lambda\, \|h_0\|_{\So} \ge \mathcal E(h) + 2 \lambda\, \|h\|_{\So} + \|\Delta(\bx)\|_{\Rr}^2 .
\end{equation}
As $\br - h(\bx) = \be - \Delta(\bx)$, $\mathcal E(h) = \|\be\|_{\Rr}^2 - 2\, \E[M^{-1} \be^\top \Delta(\bx)] + \|\Delta(\bx)\|_{\Rr}^2$. With $\mathcal E(h_0) = \|\be\|_{\Rr}^2$ and~\ref{lem:basic:b}, \eqref{eq:strong} reads $2 \lambda \|h_0\|_{\So} \ge - 2\, \E[\langle a_{\be}, \Delta\rangle_\Hh] + 2\, \|\Delta(\bx)\|_{\Rr}^2 + 2 \lambda \|h\|_{\So}$, which is~\eqref{eq:basic}. \ref{lem:basic:d} This follows from~\eqref{eq:basic}, \ref{lem:basic:b} and $\|\Delta\|_{\So} \le \|h\|_{\So} + \|h_0\|_{\So}$.
\end{proof}

\begin{proof}[Proof of Proposition~\ref{prop:slow}]
\ref{prop:slow:i} By~\eqref{eq:basic2}, the left hand side of~\eqref{eq:slow} is at most $(\lambda + \lambda_{\max}(\be))\, \|h_0\|_{\So} - (\lambda - \lambda_{\max}(\be))\, \|h\|_{\So}$. As $\lambda \ge \lambda_{\max}(\be)$, this is at most $2 \lambda\, \|h_0\|_{\So}$.

\ref{prop:slow:ii} Let $\xi := M^{-1} \|\bar\br_\lambda - h_0(\bx)\|^2$, with the fitted returns $\bar\br_\lambda$ of Section~\ref{sec:convex}. As $\bar\br_\lambda = h(\bx)$ for every minimizer $h$ of~\eqref{eq:Pl}, \ref{prop:slow:i} gives $\E[\xi] \le 2 \lambda\, \|h_0\|_{\So}$. We have $\xi \circ \tau^t = M_t^{-1} \|\bar\br_\lambda \circ \tau^t - (h_0 \circ \tau^t)(\bx_t)\|^2$, and $T^{-1} \sum_{t \le T} \xi \circ \tau^t \to \E[\xi]$ almost surely by Lemma~\ref{lem:erg}. By the triangle inequality for the norm $\bigl(T^{-1} \sum_{t \le T} M_t^{-1} \|b_t\|^2\bigr)^{1/2}$ of the tuples $(b_1, \dots, b_T)$ with $b_t \in \R^{M_t}$,
\[
\operatorname{err}_T(\hat h_1, \dots, \hat h_T) \le \Bigl(\frac1T \sum_{t=1}^T \frac{1}{M_t} \bigl\|\hat h_t(\bx_t) - \bar\br_\lambda \circ \tau^t\bigr\|^2\Bigr)^{1/2} + \Bigl(\frac1T \sum_{t=1}^T \xi \circ \tau^t\Bigr)^{1/2} .
\]
Almost surely, the first term on the right hand side tends to $0$ for every choice of the kernel factor estimators, by Theorem~\ref{thm:panel}\ref{thm:panel:i}. This gives~\eqref{eq:slowT}.
\end{proof}

\begin{proof}[Proof of Corollary~\ref{cor:sub}]
\ref{cor:sub:i} By Lemma~\ref{lem:Z}\ref{lem:Z:d} and~\ref{lem:Z:e}, $Q h_0$ is a random function with $\|Q h_0\|_{\So} \le \|h_0\|_{\So} < \infty$. Its values lie in $\Gg$, which with the inner product of $\Hh$ is the RKHS of $k_\Gg$ (Lemma~\ref{prop:sub}\ref{prop:sub:i}). So $Q h_0$ has the same trace norm for the kernel $k_\Gg$, and it is a factor representation for the kernel $k_\Gg$ by Proposition~\ref{prop:cfm}\ref{prop:cfm:i}. As $k_\Gg(z, z) = \|Q k_z\|_\Hh^2 \le k(z, z)$ for $z \in \X$, condition~\cond{ass:K} holds for the kernel $k_\Gg$ and the cross-sections $(\bx, (Q h_0)(\bx))$ and $(\bx, \be_\Gg)$, the latter as~\cond{ass:K} holds for $(\bx, \br)$.

\ref{cor:sub:ii} Let $\operatorname{err}^\Gg_T$ be the number~\eqref{eq:errT} with $Q h_0$ in place of $h_0$. By Proposition~\ref{prop:slow}\ref{prop:slow:ii} for the kernel $k_\Gg$ and the model of~\ref{cor:sub:i}, almost surely $\limsup_{T \to \infty} \operatorname{err}^\Gg_T(\hat h_1, \dots, \hat h_T)^2 \le 2 \lambda\, \|Q h_0\|_{\So}$ for every choice of these estimators. Let $\xi := M^{-1} \|h_0(\bx) - (Q h_0)(\bx)\|^2$, which is integrable by~\cond{ass:K}. By the triangle inequality of the proof of Proposition~\ref{prop:slow}, $\operatorname{err}_T(\hat h_1, \dots, \hat h_T) \le \operatorname{err}^\Gg_T(\hat h_1, \dots, \hat h_T) + (T^{-1} \sum_{t \le T} \xi \circ \tau^t)^{1/2}$, and $T^{-1} \sum_{t \le T} \xi \circ \tau^t \to \E[\xi] = \delta_\Gg^2$ almost surely by Lemma~\ref{lem:erg}.
\end{proof}
\begin{lemma}[Target distribution and conditional moments]\label{prop:target}
Let $(\bx, h_0, \be)$ be a kernel conditional factor model with the returns $\br$ such that $h_0$ is independent of $\bx$. Let $n \in \N$, and for a random function $h$ let
\begin{equation}\label{eq:ch}
c_h(z, z') := \E[h(z)\, h(z')] = \langle k_z, C_h\, k_{z'}\rangle_\Hh , \qquad z, z' \in \X .
\end{equation}
\begin{thmlist}
\item\label{prop:target:i} Let $m \ge n$ and $1 \le i_1 < \dots < i_n \le m$, and let $\bx_I := (x_{i_1}, \dots, x_{i_n})$ on the event $\{M = m\}$. For every bounded measurable $g : \R^n \to \R$, the function $\bar g(\bx') := \int g(f(\bx'))\, \PP_{h_0}(df)$ on $\X^n$ is measurable, and $\E[g(h_0(\bx_I))\, 1_{\{M = m\}} \mid \bx] = \bar g(\bx_I)\, 1_{\{M = m\}}$. So $\PP_{h_0} \circ S_{\bx'}^{-1}$ at $\bx' = \bx_I$ is a version of the conditional distribution of the noise-free returns $h_0(\bx_I)$ of the assets $i_1, \dots, i_n$ given $\bx$ on the event $\{M = m\}$.
\item\label{prop:target:ii}\label{prop:target:iv} On $\{M = n\}$ and for $i, l \le n$, $\E[h_0(x_i) \mid \bx] = \E[h_0](x_i)$ and $\E[h_0(x_i)\, h_0(x_l) \mid \bx] = c_{h_0}(x_i, x_l)$. If in addition $\E[\be \mid \bx, h_0] = 0$, then $\E[r_i \mid \bx] = \E[h_0](x_i)$ and $\E[r_i\, r_l \mid \bx] = c_{h_0}(x_i, x_l) + \E[\epsilon_i\, \epsilon_l \mid \bx]$.
\item\label{prop:target:v} Suppose in addition that $\E[\be \mid \bx, h_0] = 0$ and that~\cond{cond:N} holds. Then, on $\{M = n\}$ and for the matrix $c_{h_0}(\bx, \bx^\top) := (c_{h_0}(x_i, x_l))_{i, l \le n}$,
\[
c_{h_0}(\bx, \bx^\top) \ \preceq\ \E\bigl[\br\, \br^\top \bigm| \bx\bigr] \ \preceq\ c_{h_0}(\bx, \bx^\top) + s^2 I_n .
\]
\end{thmlist}
\end{lemma}

\begin{proof}
The second equality in~\eqref{eq:ch} holds as $h(z)\, h(z') = \langle k_z, (h \otimes h)\, k_{z'}\rangle_\Hh$. Let $(f_l)$ be an orthonormal basis of $\Hh$. For $f \in \Hh$ and $z \in \X$, $f(z) = \langle f, k_z\rangle_\Hh = \sum_l \langle f, f_l\rangle_\Hh\, f_l(z)$. So the map $(f, \bx') \mapsto f(\bx')$ from $\Hh \times \X^n$ to $\R^n$ is measurable for the product $\sigma$-field, as a pointwise limit of measurable maps. For $n \in \N$ let $\nu_n$ be the measure on $\X^n$ with $\nu_n(B) := \PP(M = n,\ \bx \in B)$. As $h_0$ is independent of $\bx$, and $\{M = n\}$ is an event of the $\sigma$-field of $\bx$,
\begin{equation}\label{eq:fubini}
\E\bigl[G(h_0, \bx)\, 1_{\{M = n\}}\bigr] = \int \!\! \int G(f, \bx')\, \PP_{h_0}(df)\, \nu_n(d\bx')
\end{equation}
for every measurable $G : \Hh \times \X^n \to [0, \infty]$, and for every measurable $G : \Hh \times \X^n \to \R$ for which the right hand side is finite with $|G|$ in place of $G$.

\ref{prop:target:i} Let $g$ be bounded and measurable. The function $\bar g$ is measurable by Fubini's theorem. For $\bx'' \in \X^m$ let $\bx''_I := (x''_{i_1}, \dots, x''_{i_n})$. For a bounded measurable $\psi' : \X^m \to \R$, \eqref{eq:fubini} with $m$ in place of $n$ and $G(f, \bx'') := g(f(\bx''_I))\, \psi'(\bx'')$ gives $\E[g(h_0(\bx_I))\, \psi'(\bx)\, 1_{\{M = m\}}] = \int \bar g(\bx''_I)\, \psi'(\bx'')\, \nu_m(d\bx'') = \E[\bar g(\bx_I)\, \psi'(\bx)\, 1_{\{M = m\}}]$. This is the claim.

\ref{prop:target:ii} For $\bx' \in \X^n$ and $i, l \le n$, $|f(x'_i)\, f(x'_l)| \le n\, \kappa(\bx')\, \|f\|_\Hh^2$, as $k(x'_i, x'_i) \le n\, \kappa(\bx')$. Let $c \in \N$, and let $\psi'$ be the indicator function of a measurable subset of $\{\bx' \in \X^n : \kappa(\bx') \le c\}$. By~\eqref{eq:fubini} for $G(f, \bx') = f(x'_i)\, f(x'_l)\, \psi'(\bx')$, for which the right hand side with $|G|$ is at most $n\, c\, \E[\|h_0\|_\Hh^2]$,
\begin{align*}
\E\bigl[h_0(x_i)\, h_0(x_l)\, \psi'(\bx)\, 1_{\{M = n\}}\bigr] &= \int \psi'(\bx')\, \E\bigl[h_0(x'_i)\, h_0(x'_l)\bigr]\, \nu_n(d\bx') \\
&= \int \psi'(\bx')\, c_{h_0}(x'_i, x'_l)\, \nu_n(d\bx') ,
\end{align*}
by~\eqref{eq:ch} for the fixed points $x'_i$ and $x'_l$. This is the second claim. The first follows in the same way from $\E[h_0(x'_i)] = \langle \E[h_0], k_{x'_i}\rangle_\Hh = \E[h_0](x'_i)$.

Suppose in addition that $\E[\be \mid \bx, h_0] = 0$. By~\cond{ass:K} for $(\bx, \be)$, $\E[\|\be\|^2\, 1_{\{M = n\}}] \le n\, \E[M^{-1} \|\be\|^2] < \infty$. So $\epsilon_i$ and $\epsilon_i\, \epsilon_l$ are integrable on $\{M = n\}$, and $\E[\epsilon_i \mid \bx] = \E[\E[\epsilon_i \mid \bx, h_0] \mid \bx] = 0$. With the first part of~\ref{prop:target:ii} this gives $\E[r_i \mid \bx] = \E[h_0](x_i)$. Let $c \in \N$ and $A := \{M = n,\ \kappa \le c\}$. On $A$, $h_0(x_i)^2 \le n\, c\, \|h_0\|_\Hh^2$, so $h_0(x_i)\, 1_A$ is square integrable, and it is a function of $(\bx, h_0)$. So $h_0(x_i)\, \epsilon_l\, 1_A$ is integrable, and for every bounded measurable function $\psi'(\bx)$ of $\bx$,
\[
\E\bigl[h_0(x_i)\, \epsilon_l\, \psi'(\bx)\, 1_A\bigr] = \E\bigl[h_0(x_i)\, \psi'(\bx)\, 1_A\, \E[\epsilon_l \mid \bx, h_0]\bigr] = 0 .
\]
So $\E[h_0(x_i)\, \epsilon_l \mid \bx] = 0$ on $A$, for all $i, l \le n$. Expanding $r_i\, r_l = (h_0(x_i) + \epsilon_i)(h_0(x_l) + \epsilon_l)$ gives the formula for $\E[r_i\, r_l \mid \bx]$.

\ref{prop:target:v} By~\ref{prop:target:iv}, $\E[\br\, \br^\top \mid \bx] = c_{h_0}(\bx, \bx^\top) + \E[\be\, \be^\top \mid \bx]$ on $\{M = n\}$, and $0 \preceq \E[\be\, \be^\top \mid \bx] \preceq s^2 I_n$ by~\cond{cond:N}.
\end{proof}

\section{Standard lemmas}\label{sec:standard}

The lemmas of this appendix are standard. For the singular value decomposition we refer to \cite[Theorem~9.2]{vN}, for Hilbert-Schmidt and trace class operators to \cite[Chapter~14]{vN}, and for ergodic theory to \cite{Wa}. The results that we cite from \cite{vN} are stated for complex Hilbert spaces, those of \cite[Chapter~14]{vN} for operators on one separable space. They hold for operators between two real Hilbert spaces by the same proofs. The space $L^2(\Omega)$ can be replaced by a separable subspace, as $Z_h$ vanishes on the orthogonal complement of the closed span of the random variables $\langle h, f\rangle_\Hh$, $f \in \Hh$. The lemmas are stated in the notation of Appendix~\ref{sec:prelim} and proved for the convenience of the reader. The proofs use no result of Appendix~\ref{sec:proofs}, with two exceptions: Lemmas~\ref{lem:convex} and~\ref{lem:gram} use Proposition~\ref{prop:cfm}\ref{prop:cfm:i}, whose proof uses only Lemmas~\ref{lem:Z} and~\ref{lem:holder}. Lemma~\ref{lem:nystrom} is used in Section~\ref{sec:points}.

\begin{lemma}[Values at the characteristics]\label{lem:S}
\leavevmode
\begin{thmlist}
\item\label{lem:S:a} The map $z \mapsto k_z$ from $\X$ to $\Hh$ is measurable. For a measurable $h : \Omega \to \Hh$, $h(\bx)$ is a random vector in $\R^M$, and $b^\top h(\bx) = \langle S^* b, h\rangle_\Hh$ for every random vector $b$ in $\R^M$.
\item\label{lem:S:b} $\|S f\|^2 \le M \kappa\, \|f\|_\Hh^2$ for $f \in \Hh$, which is~\eqref{eq:Sx} for $\bx' = \bx$, and $\|S^* b\|_\Hh^2 = b^\top K b \le M \kappa\, \|b\|^2$ for $b \in \R^M$.
\item\label{lem:S:d} $\mathcal E$ is convex and lower semicontinuous for the weak topology of $L^2(\Omega; \Hh)$.
\end{thmlist}
\end{lemma}

\begin{proof}
\ref{lem:S:a} For $f \in \Hh$ the function $z \mapsto \langle k_z, f\rangle_\Hh = f(z)$ is measurable, as $f$ is a pointwise limit of linear combinations of the measurable functions $k(\cdot, z')$. As $\Hh$ is separable, its Borel sets are generated by the functionals $\langle \cdot, f\rangle_\Hh$, $f \in \Hh$. So $z \mapsto k_z$ is measurable. Then $h(x_i) = \langle h, k_{x_i}\rangle_\Hh$ is measurable on each event $\{M = n\}$. \ref{lem:S:b} $f(x_i)^2 \le k(x_i, x_i)\, \|f\|_\Hh^2$, and $\|S^*\|_{\op} = \|S\|_{\op}$. \ref{lem:S:d} Convexity is clear. Let $h_n \to h$ in $L^2(\Omega; \Hh)$. Along a subsequence that realizes $\liminf_n \mathcal E(h_n)$, a further subsequence converges in $\Hh$ almost surely. Then $h_n(\bx) \to h(\bx)$ almost surely along it, and Fatou's lemma gives $\mathcal E(h) \le \liminf_n \mathcal E(h_n)$. A convex function that is lower semicontinuous for the norm is lower semicontinuous for the weak topology.
\end{proof}

\begin{lemma}[Random functions as operators]\label{lem:Z}
Let $g$ and $h$ be random functions.
\begin{thmlist}
\item\label{lem:Z:a} The map $h \mapsto Z_h$ is a linear isometry of $L^2(\Omega; \Hh)$ onto the Hilbert-Schmidt operators from $L^2(\Omega)$ to $\Hh$. Moreover $Z_h^* f = \langle h, f\rangle_\Hh$ for $f \in \Hh$, $\E[\langle g, h\rangle_\Hh] = \tr(Z_g^* Z_h)$ and $Z_h Z_h^* = C_h$.
\item\label{lem:Z:b} $h$ has a singular value decomposition~\eqref{eq:svd}. The numbers $\sigma_j$ are the singular values of $Z_h$, $C_h = \sum_j \sigma_j^2\, u_j \otimes u_j$, $\tr C_h = \|h\|_2^2$, $\|h\|_{\So} = \|Z_h\|_{\So} = \tr C_h^{1/2}$ and $\sigma_1(h) = \|Z_h\|_{\op}$.
\item\label{lem:Z:c} $\|h\|_2 \le \|h\|_{\So}$. The random functions of finite trace norm are a linear subspace of $L^2(\Omega; \Hh)$, and the trace norm is a norm on it. The trace norm is convex and lower semicontinuous for the weak topology of $L^2(\Omega; \Hh)$.
\item\label{lem:Z:d} For a bounded operator $B$ on $\Hh$ and $\xi \in L^\infty(\Omega)$, $B h$ and $\xi h$ are random functions with $Z_{B h} = B Z_h$, $\|B h\|_{\So} \le \|B\|_{\op} \|h\|_{\So}$ and $\|\xi h\|_{\So} \le \|\xi\|_\infty \|h\|_{\So}$.
\item\label{lem:Z:e} Suppose that $\|h\|_{\So} < \infty$, and let $\Pi$ be an orthogonal projection on $\Hh$. Then $\|\Pi h\|_{\So} \le \|h\|_{\So}$, with equality only if $\Pi h = h$.
\end{thmlist}
\end{lemma}

\begin{proof}
\ref{lem:Z:a} is the identification of $L^2(\Omega; \Hh)$ with the Hilbert-Schmidt operators, for a separable $\Hh$ (see \cite[Example~14.3 and Theorem~14.8]{vN} for the space $L^2(\Omega)$ in place of $\Hh$), and the three identities hold for $h = f\, \xi$ and extend by bilinearity and continuity. \ref{lem:Z:b} The singular value decomposition $Z_h = \sum_j \sigma_j\, u_j \otimes v_j$ of the compact operator $Z_h$, with $(u \otimes v)\, \xi := \E[v\, \xi]\, u$, is~\eqref{eq:svd} by~\ref{lem:Z:a}, and the rest follows from $C_h = Z_h Z_h^*$. \ref{lem:Z:c} $\|h\|_2^2 = \sum_j \sigma_j^2 \le (\sum_j \sigma_j)^2$. The trace class operators are a linear subspace of the Hilbert-Schmidt operators, on which the trace norm is a norm. The trace norm of a compact operator $Z$ is the supremum of $|\tr(B^* Z)|$ over the partial isometries $B$ of finite rank \cite[Lemma~14.19]{vN}, and each map $h \mapsto \tr(B^* Z_h)$ is linear and weakly continuous by~\ref{lem:Z:a}. \ref{lem:Z:d} $Z_{B h} = B Z_h$, and $Z_{\xi h}$ is $Z_h$ composed with the multiplication by $\xi$ on $L^2(\Omega)$. \ref{lem:Z:e} The operators $A := Z_h^* \Pi Z_h$ and $B := Z_h^* (I - \Pi) Z_h$ on $L^2(\Omega)$ are positive semidefinite, with $\|\Pi h\|_{\So} = \|\Pi Z_h\|_{\So} = \tr A^{1/2}$ and $\|h\|_{\So} = \tr (A + B)^{1/2} < \infty$. As the square root is operator monotone \cite[Proposition~10.14]{Sch}, $(A + B)^{1/2} - A^{1/2}$ is positive semidefinite. So $\tr A^{1/2} \le \tr (A + B)^{1/2}$. If equality holds, then $(A + B)^{1/2} = A^{1/2}$, so $B = 0$, that is, $(I - \Pi) Z_h = 0$ and $\Pi h = h$.
\end{proof}

\begin{lemma}[Duality]\label{lem:duality}
Let $\gamma$ be a random function, and let $h$ be a random function with $\|h\|_{\So} < \infty$ and a singular value decomposition~\eqref{eq:svd}.
\begin{thmlist}
\item\label{lem:duality:a} $\E[\langle \gamma, h\rangle_\Hh] \le \sigma_1(\gamma)\, \|h\|_{\So}$.
\end{thmlist}
Suppose that $\sigma_1(\gamma) \le 1$, and let $\Ll_\gamma := \ker(I - C_\gamma)$.
\begin{thmlist}[resume]
\item\label{lem:duality:b} $\dim \Ll_\gamma \le \E[\|\gamma\|_\Hh^2]$.
\item\label{lem:duality:c} $\E[\langle \gamma, h\rangle_\Hh] = \|h\|_{\So}$ if and only if $\langle \gamma, u_j\rangle_\Hh = v_j$ for all $j \le \rk h$. In this case $u_j \in \Ll_\gamma$ and $\E[v_j\, \gamma] = u_j$ for all $j \le \rk h$, $\rk h \le \dim \Ll_\gamma$, and $h = C_h^{1/2} \gamma$.
\item\label{lem:duality:d} Let $D$ be a positive semidefinite operator on $\Hh$ with $\ran D \subseteq \Ll_\gamma$. Then $D \gamma$ is a factor representation with $C_{D \gamma}^{1/2} = D$ and $\|D \gamma\|_{\So} = \tr D = \E[\langle \gamma, D \gamma\rangle_\Hh]$.
\end{thmlist}
\end{lemma}

\begin{proof}
By Definition~\ref{def:rank}, $\sum_j \sigma_j = \|h\|_{\So} < \infty$. \ref{lem:duality:a} As the series~\eqref{eq:svd} converges in $L^2(\Omega; \Hh)$,
\begin{equation}\label{eq:dualsum}
\E[\langle \gamma, h\rangle_\Hh] = \sum_j \sigma_j\, \E\bigl[v_j\, \langle \gamma, u_j\rangle_\Hh\bigr] \le \sum_j \sigma_j\, \bigl\|\langle \gamma, u_j\rangle_\Hh\bigr\|_{L^2} = \sum_j \sigma_j\, \langle u_j, C_\gamma u_j\rangle_\Hh^{1/2} \le \sigma_1(\gamma) \sum_j \sigma_j .
\end{equation}
\ref{lem:duality:b} $\Ll_\gamma$ is the eigenspace of the positive semidefinite trace class operator $C_\gamma$ for the eigenvalue $1$, so $\dim \Ll_\gamma \le \tr C_\gamma = \E[\|\gamma\|_\Hh^2]$. \ref{lem:duality:c} By~\eqref{eq:dualsum} and $\langle u_j, C_\gamma u_j\rangle \le 1$, equality holds if and only if $\E[v_j \langle \gamma, u_j\rangle] = \|\langle \gamma, u_j\rangle\|_{L^2} = 1$ for all $j \le \rk h$, that is, $\langle \gamma, u_j\rangle = v_j$. Then $\langle u_j, (I - C_\gamma) u_j\rangle = 0$, so $C_\gamma u_j = u_j$, and $\E[v_j \gamma] = \E[\langle \gamma, u_j\rangle\, \gamma] = C_\gamma u_j = u_j$. So the $u_j$ are orthonormal in $\Ll_\gamma$, which has finite dimension by~\ref{lem:duality:b}, and $h = \sum_j \sigma_j\, u_j\, \langle \gamma, u_j\rangle = C_h^{1/2} \gamma$. \ref{lem:duality:d} Let $P$ be the orthogonal projection onto $\Ll_\gamma$. It has finite rank, $D = P D P$ and $P C_\gamma P = P$. For an orthonormal basis $(e_j)$ of $\Ll_\gamma$, $D \gamma = \sum_j e_j\, \langle \gamma, D e_j\rangle$ is a finite sum with loadings $e_j$ and factors $\langle \gamma, D e_j\rangle \in L^2(\Omega)$, so $D \gamma$ is a factor representation. By Lemma~\ref{lem:Z}\ref{lem:Z:d}, $C_{D \gamma} = D C_\gamma D = D^2$, so $C_{D \gamma}^{1/2} = D$ and $\|D \gamma\|_{\So} = \tr D$. Finally $\E[\langle \gamma, D \gamma\rangle] = \tr(D C_\gamma) = \tr(D P C_\gamma P) = \tr D$.
\end{proof}

\begin{lemma}[Ergodic theorem]\label{lem:erg}
Suppose that~\cond{ass:E} holds. Let $\mathbb B$ be a separable Banach space and $\xi : \Omega \to \mathbb B$ Bochner integrable. Then $T^{-1} \sum_{t=1}^T \xi \circ \tau^t \to \E[\xi]$ in $\mathbb B$, almost surely.
\end{lemma}

\begin{proof}
For a real integrable $\xi$ this is Birkhoff's theorem \cite{Wa}, applied to $\xi \circ \tau$, which has the mean $\E[\xi]$. So the claim holds for simple functions $\xi$. In general let $\xi_n$ be simple with $\E\|\xi - \xi_n\| \le 1 / n$. Then, almost surely, $\limsup_T T^{-1} \sum_{t \le T} \|\xi - \xi_n\| \circ \tau^t \le 1 / n$ for all $n$, and hence
\[
\limsup_T \Bigl\|\frac1T \sum_{t=1}^T \xi \circ \tau^t - \E[\xi]\Bigr\| \le \frac1n + \limsup_T \Bigl\|\frac1T \sum_{t=1}^T \xi_n \circ \tau^t - \E[\xi_n]\Bigr\| + \|\E[\xi_n] - \E[\xi]\| \le \frac2n \qquad\text{for all } n . \qedhere
\]
\end{proof}

\begin{lemma}[Series of loadings and factors]\label{lem:series}
Let $\varphi_j$ and $F_j$, $j \le d$, be loadings and factors with~\eqref{eq:finite}. Then the series $\sum_j \varphi_j\, F_j$ converges in $L^2(\Omega; \Hh)$ and almost surely in $\Hh$, and its sum $h$ satisfies $h(x_i) = \sum_j \varphi_j(x_i)\, F_j$ for $i \le M$.
\end{lemma}

\begin{proof}
For every finite set $J$ of indices, $\|\sum_{j \in J} \varphi_j\, F_j\|_\Hh^2 \le \sum_{j \in J} F_j^2\, \sum_{j \in J} \|\varphi_j\|_\Hh^2$ by the Cauchy-Schwarz inequality, so $\|\sum_{j \in J} \varphi_j\, F_j\|_2^2 \le \sum_{j \in J} \E[F_j^2]\, \sum_{j \in J} \|\varphi_j\|_\Hh^2$, and the series converges in $L^2(\Omega; \Hh)$. In the same way $\E[\sum_j |F_j|\, \|\varphi_j\|_\Hh] < \infty$, so the series converges absolutely in $\Hh$ almost surely, to the same limit. The evaluation at a point of $\X$ is continuous on $\Hh$.
\end{proof}

For loadings and factors with~\eqref{eq:finite} let $\ell^2_d$ be $\R^d$ if $d < \infty$ and the space of the square summable sequences if $d = \infty$, with the unit vectors $e_j$, and let
\begin{equation}\label{eq:GammaB}
\Gamma : \ell^2_d \to \Hh, \quad \Gamma e_j := \varphi_j , \qquad\text{and}\qquad B : \ell^2_d \to L^2(\Omega), \quad B e_j := F_j .
\end{equation}
These are Hilbert-Schmidt operators with $\|\Gamma\|_{\St}^2 = \sum_j \|\varphi_j\|_\Hh^2$ and $\|B\|_{\St}^2 = \sum_j \E[F_j^2]$, $\Gamma \Gamma^* = \sum_j \varphi_j \otimes \varphi_j$, and $Z_h = \Gamma B^*$ for $h = \sum_j \varphi_j\, F_j$.

\begin{lemma}[Ridge penalty and trace norm]\label{lem:holder}
Let $\varphi_j$ and $F_j$, $j \le d$, be loadings and factors with~\eqref{eq:finite}, and $h := \sum_j \varphi_j\, F_j$. Then
\begin{equation}\label{eq:holder}
\|h\|_{\So} \le \Bigl(\sum\nolimits_j \|\varphi_j\|_\Hh^2\Bigr)^{1/2} \Bigl(\sum\nolimits_j \E[F_j^2]\Bigr)^{1/2} ,
\end{equation}
and the right hand side is at most half the ridge penalty~\eqref{eq:ridge}.
\end{lemma}

\begin{proof}
The inequality~\eqref{eq:holder} is $\|\Gamma B^*\|_{\So} \le \|\Gamma\|_{\St} \|B\|_{\St}$ \cite[Proposition~14.28]{vN}. The second claim is the inequality between the geometric and the arithmetic mean.
\end{proof}

\begin{lemma}[Convexity]\label{lem:convex}
\leavevmode
\begin{thmlist}
\item\label{lem:convex:i} Let $\lambda > 0$. The factor representations are a linear subspace of $L^2(\Omega; \Hh)$, and the trace norm is a norm on this subspace. The objective $h \mapsto \mathcal E(h) + 2 \lambda \|h\|_{\So}$ of~\eqref{eq:Pl}, from $L^2(\Omega; \Hh)$ to $[0, \infty]$, is convex and weakly lower semicontinuous, and its
sublevel sets are weakly compact.
\item\label{lem:convex:ii} Let $\lambda \ge 0$ and $d \in \{1, 2, \dots, \infty\}$. The objective of~\eqref{eq:introP}, as a function of the loadings $\varphi_j$ and the factors $F_j$, $j \le d$, with~\eqref{eq:finite}, is convex if and only if $\kappa = 0$.
\end{thmlist}
\end{lemma}

\begin{proof}
\ref{lem:convex:i} The first sentence is Lemma~\ref{lem:Z}\ref{lem:Z:c} with Proposition~\ref{prop:cfm}\ref{prop:cfm:i}. By Lemmas~\ref{lem:S}\ref{lem:S:d} and~\ref{lem:Z}\ref{lem:Z:c}, $\Phi_\lambda$ is convex and weakly lower semicontinuous. As $\|h\|_2 \le \|h\|_{\So} \le \Phi_\lambda(h) / (2 \lambda)$, its sublevel sets are bounded in $L^2(\Omega; \Hh)$, convex and weakly closed, hence weakly compact.

\ref{lem:convex:ii} If $\kappa = 0$, then $S = 0$, and the objective is a constant plus $\lambda$ times the ridge penalty, which is convex. Let $\PP(\kappa > 0) > 0$. Then $\PP(S \ne 0) > 0$, and as $\Hh$ is separable there is an $f \in \Hh$ with $\PP(f(\bx) \ne 0) > 0$. Let $\varphi_1 := f$ and $F_1 := 1_{\{\kappa \le c\}}$, with $c$ so large that $q := \E[M^{-1} F_1^2\, \|f(\bx)\|^2] > 0$, and let all other loadings and factors be $0$. Then $q \le c\, \|f\|_\Hh^2$ by Lemma~\ref{lem:S}\ref{lem:S:b}, and $m := \E[M^{-1} F_1\, \br^\top f(\bx)]$ is finite. For $a > 0$ and $t \in \R$, the objective at the loading $(a + t)\, \varphi_1$ and the factor $(a - t)\, F_1$ is
\[
\E[M^{-1} \|\br\|^2] - 2\, (a^2 - t^2)\, m + (a^2 - t^2)^2\, q + \lambda \bigl((a + t)^2 \|f\|_\Hh^2 + (a - t)^2\, \E[F_1^2]\bigr) .
\]
Its second derivative at $t = 0$ is $4 m - 4 a^2 q + 2 \lambda\, (\|f\|_\Hh^2 + \E[F_1^2])$, which is negative for large $a$. So the objective is not convex along this line.
\end{proof}

For loadings $\varphi_j$, $j \le d$, with $\sum_j \|\varphi_j\|_\Hh^2 < \infty$ let $\Phi := S\, \Gamma$, with $\Gamma$ as in~\eqref{eq:GammaB}. So $\Phi$ is the random linear map from $\ell^2_d$ to $\R^M$ with $\Phi c = \sum_j \varphi_j(\bx)\, c_j$, and $\Phi \Phi^\top = S\, \Gamma \Gamma^* S^*$ is the matrix $\varphi(\bx)\, \varphi(\bx)^\top$ of~\eqref{eq:phiphi}. For factors $F_j$ with $\sum_j \E[F_j^2] < \infty$ we write $F := (F_j)_{j \le d}$, a random element of $\ell^2_d$. By Lemma~\ref{lem:series}, $h(\bx) = \Phi F$ for $h = \sum_j \varphi_j\, F_j$.

\begin{lemma}[Ridge regression in the factors]\label{lem:steps}
Let $\lambda > 0$ and $d \in \{0, 1, \dots, \infty\}$.
\begin{thmlist}
\item\label{lem:steps:i} Let $\varphi_j \in \Hh$, $j \le d$, with $\sum_j \|\varphi_j\|_\Hh^2 < \infty$. Over the factors $F_j \in L^2(\Omega)$, $j \le d$, with $\sum_j \E[F_j^2] < \infty$, the objective
of~\eqref{eq:introP} is minimal exactly at the factors~\eqref{eq:Fstep}.
\item\label{lem:steps:ii} Loadings and factors with~\eqref{eq:finite} satisfy~\eqref{eq:Fstep} if and only if $F_j = \langle \gamma, \varphi_j\rangle_\Hh$ for all $j \le d$, for the dual variable $\gamma$ of their factor representation $h$, given by~\eqref{eq:gamma}. In this case $\|\br - h(\bx)\| \le \|\br\|$, and $\gamma$ is a random function.
\end{thmlist}
\end{lemma}

\begin{proof}
For fixed $\omega$, the function $c \mapsto M^{-1} \|\br - \Phi c\|^2 + \lambda \|c\|^2$ on $\ell^2_d$ is strictly convex. Its minimizer is determined by the normal equation $\Phi^\top (\br - \Phi c) = \lambda M c$. It is
\begin{equation}\label{eq:cstar}
c^\ast := \Phi^\top (\Phi \Phi^\top + \lambda M I_M)^{-1} \br , \qquad\text{with}\qquad \br - \Phi c^\ast = \lambda M\, (\Phi \Phi^\top + \lambda M I_M)^{-1} \br .
\end{equation}
The minimum is at most $M^{-1} \|\br\|^2$, so $\lambda \|c^\ast\|^2 \le M^{-1} \|\br\|^2$, and $\sum_j \E[(c^\ast_j)^2] < \infty$ by~\cond{ass:K}. The objective of~\eqref{eq:introP} is the expectation of this function at $c = F$, plus $\lambda \sum_j \|\varphi_j\|_\Hh^2$. So it is minimal exactly at $F = c^\ast$, whose entries are~\eqref{eq:Fstep}. This is~\ref{lem:steps:i}. For $d \in \N$, $\Phi^\top (\Phi \Phi^\top + \lambda M I_M)^{-1} = (\Phi^\top \Phi + \lambda M I_d)^{-1} \Phi^\top$, which gives~\eqref{eq:FstepLin} for the linear kernel. \ref{lem:steps:ii} By Lemma~\ref{lem:S}\ref{lem:S:a}, $\langle \gamma, \varphi_j\rangle_\Hh = (\lambda M)^{-1} \varphi_j(\bx)^\top (\br - \Phi F)$. So $F_j = \langle \gamma, \varphi_j\rangle$ for all $j$ if and only if $F$ solves the normal equation, that is, $F = c^\ast$. Then $\|\br - h(\bx)\| \le \|\br\|$ by~\eqref{eq:cstar}, and $\|\gamma\|_\Hh^2 \le (\lambda M)^{-2} M \kappa\, \|\br - h(\bx)\|^2 \le \lambda^{-2} \kappa M^{-1} \|\br\|^2$ by Lemma~\ref{lem:S}\ref{lem:S:b}, which is integrable by~\cond{ass:K}.
\end{proof}

\begin{lemma}[Ridge regression in the loadings]\label{lem:Lstep}
Let $\lambda > 0$ and $d \in \{0, 1, \dots, \infty\}$. Let $F_j \in L^2(\Omega)$, $j \le d$, with $\sum_j \E[F_j^2] < \infty$. Suppose that the $F_j$ are given by~\eqref{eq:Fstep} for some
$\varphi'_j \in \Hh$, $j \le d$, with $\sum_j \|\varphi'_j\|_\Hh^2 < \infty$. For loadings $\varphi_j \in \Hh$, $j \le d$, with $\sum_j \|\varphi_j\|_\Hh^2 < \infty$, let $\gamma$ be the dual variable~\eqref{eq:gamma} of
the $\varphi_j$ and the $F_j$. Then $F_j\, \gamma$ is integrable for all $j \le d$. Over these loadings, the objective of~\eqref{eq:introP} is
minimal exactly at the loadings with $\varphi_j = \E[F_j\, \gamma]$ for all $j \le d$.
\end{lemma}

\begin{proof}
Let $\mathcal L$ be the Hilbert space of the families $\varphi = (\varphi_j)_{j \le d}$ in $\Hh$ with $\|\varphi\|_{\mathcal L}^2 := \sum_j \|\varphi_j\|_\Hh^2 < \infty$, and $A \varphi := \sum_j \varphi_j(\bx)\, F_j$. By Lemma~\ref{lem:S}\ref{lem:S:b},
\[
M^{-1} \|A \varphi\|^2 \le \kappa\, \Bigl(\sum\nolimits_j |F_j|\, \|\varphi_j\|_\Hh\Bigr)^2 \le \kappa\, \|F\|^2\, \|\varphi\|_{\mathcal L}^2 .
\]
As the $F_j$ are given by~\eqref{eq:Fstep}, $\kappa \|F\|^2 \le \lambda^{-1} \kappa M^{-1} \|\br\|^2$ by the proof of Lemma~\ref{lem:steps}. So $\E[\kappa \|F\|^2] < \infty$ by~\cond{ass:K}, and $A$ is a bounded linear map from $\mathcal L$ to $\Rr$. For $b \in \Rr$, $\|F_j M^{-1} S^* b\|_\Hh \le |F_j|\, \kappa^{1/2} M^{-1/2} \|b\|$ is integrable. Moreover $\sum_j |F_j|\, |\langle \varphi_j, M^{-1} S^* b\rangle_\Hh| \le \|F\|\, \|\varphi\|_{\mathcal L}\, \kappa^{1/2} M^{-1/2} \|b\|$, with an expectation of at most $\E[\kappa \|F\|^2]^{1/2}\, \|\varphi\|_{\mathcal L}\, \|b\|_{\Rr}$. So $\langle A \varphi, b\rangle_{\Rr} = \sum_j \langle \varphi_j, \E[F_j M^{-1} S^* b]\rangle_\Hh$ by dominated convergence, and the adjoint of $A$ is $A^* b = (\E[F_j M^{-1} S^* b])_{j \le d}$. The objective of~\eqref{eq:introP} is $\|\br - A \varphi\|_{\Rr}^2 + \lambda \|\varphi\|_{\mathcal L}^2$ plus a constant. This function of $\varphi \in \mathcal L$ is finite, continuous and strictly convex, and its minimizer is determined by the equation $\lambda \varphi = A^* (\br - A \varphi)$. As $M^{-1} S^* (\br - A \varphi) = \lambda \gamma$, the maps $F_j \gamma$ are integrable, and this equation is $\varphi_j = \E[F_j\, \gamma]$ for all $j \le d$.
\end{proof}

Let $T \in \N$. The \emph{Gram matrix} of a tuple $(f_1, \dots, f_T) \in \Hh^T$ is the matrix $\Xi := \bigl(\langle f_s, f_t\rangle_\Hh\bigr)_{s, t \le T} \in \R^{T \times T}$.

\begin{lemma}[Tuples as factor representations]\label{lem:gram}
Let $(f_1, \dots, f_T) \in \Hh^T$ be a tuple with the Gram matrix $\Xi$. Let $\xi_1 \ge \dots \ge \xi_T \ge 0$ be the eigenvalues of $\Xi$, with orthonormal eigenvectors $q_1, \dots, q_T \in \R^T$, and let $q_{t,j}$ be entry $t$ of $q_j$. Then
\begin{equation}\label{eq:gram}
\begin{gathered}
\rk (f_1, \dots, f_T) = \rk \Xi , \qquad \sigma_j(f_1, \dots, f_T) = \Bigl(\frac{\xi_j}{T}\Bigr)^{1/2} \quad\text{for } j \le T , \\
\|(f_1, \dots, f_T)\|_{\So} = \frac{1}{T^{1/2}} \sum_{j=1}^T \xi_j^{1/2} = \frac{\tr\, \Xi^{1/2}}{T^{1/2}} ,
\end{gathered}
\end{equation}
and~\eqref{eq:svd} holds with
\[
u_j = \xi_j^{-1/2} \sum_{t=1}^T q_{t,j}\, f_t \in \Hh \qquad\text{and}\qquad v_j = T^{1/2}\, q_j \in \R^T , \qquad j \le \rk \Xi .
\]
So the tuple is a factor representation with at most $T$ factors, and its rank is the dimension of the span of $f_1, \dots, f_T$.
\end{lemma}

\begin{proof}
The tuple $f = (f_1, \dots, f_T)$ is a random function on $(\{1, \dots, T\}, \PP_T)$. The operator $Z_f$ maps $b \in \R^T$ to $T^{-1} \sum_t b_t f_t$, and the inner product of $L^2(\PP_T)$ is $T^{-1} b^\top b'$. So $Z_f^* Z_f$ is the matrix $T^{-1} \Xi$, the singular values of $f$ are $\sigma_j = (\xi_j / T)^{1/2}$, the vectors $v_j = T^{1/2} q_j$ are orthonormal in $L^2(\PP_T)$, and $u_j = \sigma_j^{-1} Z_f v_j = \xi_j^{-1/2} \sum_t q_{t,j} f_t$. The range of $Z_f$ is the span of $f_1, \dots, f_T$, so $\rk f = \rk Z_f \le T$ is the dimension of this span, and $f$ is a factor representation by Proposition~\ref{prop:cfm}\ref{prop:cfm:i}.
\end{proof}

\begin{lemma}[Couplings]\label{lem:couple}
Let $\PP_1$ and $\PP_2$ be Borel probability measures on $\Hh$ with finite second moments, $n \in \N$ and $\bx' \in \X^n$. Then $\Wd(\PP_1 \circ S_{\bx'}^{-1}, \PP_2 \circ S_{\bx'}^{-1}) \le (n\, \kappa(\bx'))^{1/2}\, \Wd(\PP_1, \PP_2)$.
\end{lemma}

\begin{proof}
For $f, g \in \Hh$, $\|S_{\bx'} f - S_{\bx'} g\|^2 = \sum_{i \le n} \langle f - g, k_{x'_i}\rangle_\Hh^2 \le n\, \kappa(\bx')\, \|f - g\|_\Hh^2$. The image of a measure $\pi$ on $\Hh \times \Hh$ with the marginals $\PP_1$ and $\PP_2$ under the map $(f, g) \mapsto (S_{\bx'} f, S_{\bx'} g)$ has the marginals $\PP_1 \circ S_{\bx'}^{-1}$ and $\PP_2 \circ S_{\bx'}^{-1}$. So $\Wd(\PP_1 \circ S_{\bx'}^{-1}, \PP_2 \circ S_{\bx'}^{-1})^2 \le n\, \kappa(\bx') \int \|f - g\|_\Hh^2\, \pi(df, dg)$, and the infimum over $\pi$ gives the claim.
\end{proof}

\begin{lemma}[Countable class that determines weak convergence]\label{lem:class}
Let $\mathbb S$ be a separable metric space. There is a countable set $\mathcal T$ of continuous functions from $\mathbb S$ to $[0, 1]$ with the following property. If $\nu_n$, $n \in \N$, and $\nu$ are Borel probability measures on $\mathbb S$ with $\int g\, d\nu_n \to \int g\, d\nu$ for all $g \in \mathcal T$, then $\nu_n \to \nu$ weakly.
\end{lemma}

\begin{proof}
Let $\mathcal U$ be the set of the finite unions of open balls with centers in a countable dense subset of $\mathbb S$ and rational radii. It is countable. For $U \in \mathcal U$ and $m \in \N$ let $g_{U, m}(z) := \min(1,\ m\, \mathrm{dist}(z, \mathbb S \setminus U))$, with $g_{U, m} := 1$ if $U = \mathbb S$. These functions are continuous with values in $[0, 1]$ and vanish outside $U$. Let $\mathcal T$ be the set of all $g_{U, m}$. Let $O \subseteq \mathbb S$ be open and not empty. Then $O$ is a countable union of balls of this kind, so there are $U_1 \subseteq U_2 \subseteq \dots$ in $\mathcal U$ with union $O$. The functions $g_m := g_{U_m, m}$ satisfy $g_m \le g_{m+1} \le 1_O$, and $g_m(z) \to 1$ for every $z \in O$, as $z \in U_{m'}$ for some $m'$ and $\mathrm{dist}(z, \mathbb S \setminus U_m) \ge \mathrm{dist}(z, \mathbb S \setminus U_{m'}) > 0$ for $m \ge m'$. So for every $m$, $\liminf_n \nu_n(O) \ge \lim_n \int g_m\, d\nu_n = \int g_m\, d\nu$, and $\int g_m\, d\nu \to \nu(O)$ as $m \to \infty$ by monotone convergence. Hence $\liminf_n \nu_n(O) \ge \nu(O)$ for every open set $O$, which is weak convergence by the portmanteau theorem \cite[Theorem~2.1]{Bil}.
\end{proof}

\begin{lemma}[Basis for the Nystr\"om points]\label{lem:nystrom}
Let $z_1, \dots, z_m \in \X$, let $\Gg$ be the span of $k_{z_1}, \dots, k_{z_m}$, and let $K_m$, $k_m$, $p$, $L$ and $\psi$ be as in Section~\ref{sec:points}. Then $\Gg$ has the dimension $p$, the functions $\psi_1, \dots, \psi_p$ of~\eqref{eq:psi} are an orthonormal basis of $\Gg$, and the kernel~\eqref{eq:k0} of $\Gg$ is $k_\Gg(z, z') = \psi(z)^\top \psi(z') = k_m(z)^\top K_m^\dagger\, k_m(z')$.
\end{lemma}

\begin{proof}
Let $S_m$ be the linear map from $\Hh$ to $\R^m$ with $S_m f := (f(z_1), \dots, f(z_m))^\top$. Its adjoint is $S_m^* c = \sum_i c_i k_{z_i}$ for $c \in \R^m$. So $\ran S_m^* = \Gg$ and $S_m S_m^* = K_m = L L^\top$. As $c^\top S_m S_m^* c = \|S_m^* c\|_\Hh^2$ for $c \in \R^m$, the maps $S_m^*$ and $S_m S_m^*$ have the same null space, and the dimension of $\ran S_m^*$ is the rank of $S_m S_m^*$. So $\Gg$ has the dimension $p$, and $L$ has rank $p$, so that $L^\dagger L = I_p$. The linear map $S_m^* (L^\dagger)^\top$ from $\R^p$ to $\Gg$ satisfies $\bigl(S_m^* (L^\dagger)^\top\bigr)^* S_m^* (L^\dagger)^\top = L^\dagger L L^\top (L^\dagger)^\top = I_p$. So the images $\psi'_j := S_m^* (L^\dagger)^\top e'_j$ of the unit vectors $e'_j$ of $\R^p$ are an orthonormal basis of $\Gg$, and $\psi'_j(z) = \langle \psi'_j, k_z\rangle_\Hh = \bigl(L^\dagger S_m k_z\bigr)_j = \bigl(L^\dagger k_m(z)\bigr)_j = \psi_j(z)$ for $z \in \X$. So $\psi'_j = \psi_j$. So $k_\Gg(z, z') = \sum_j \psi_j(z)\, \psi_j(z') = k_m(z)^\top (L^\dagger)^\top L^\dagger\, k_m(z')$ by \cite[Theorems~2.4 and~2.5]{PR}, and $(L^\dagger)^\top L^\dagger = (L L^\top)^\dagger$ as $L$ has full column rank.
\end{proof}

\section{Details of the simulation}\label{sec:simdetails}

The periods of a panel are independent and identically distributed, so~\cond{ass:E} holds (Section~\ref{sec:comp}). The kernels $k_\circ$, $k^{(1)}$ and $k^{(1)} k^{(2)}$ of Section~\ref{sec:sims} have the value $1$ at every pair $(z, z)$, so~\cond{ass:B} holds with $\bar k = 1$. With~\cond{ass:B}, the three models are kernel conditional factor models, in model~3 for the kernel $k^{(1)} k^{(2)}$, as the loadings of models~1 and~3 lie in the RKHS and the return function of model~2 has a finite trace norm.

The RKHS of the kernel $k_\circ$ is the Sobolev space of order $2$ on $[-1, 1]$ with an equivalent norm \cite[Example~2.6]{KHSS}. It contains the constant and the function $u \mapsto u$. So the loadings of~\eqref{eq:simh0} lie in the RKHS of the kernel $k^{(1)}$ of~\eqref{eq:simk1}, by \cite[Theorem~5.11]{PR}.

For $y, u \in \R$,
\begin{equation}\label{eq:simseries}
e^{-4 (y - u)^2} = \sum_{j \ge 0} y^j e^{-4 y^2}\, \frac{(8 u)^j}{j!}\, e^{-4 u^2} .
\end{equation}
The function $y \mapsto y^j e^{-4 y^2}$ and its first two derivatives are at most of the order $(1 + j)^2$ on $[-1, 1]$, so its norm in the RKHS of $k_\circ$ is at most a constant times $(1 + j)^2$. The term $j$ of the resulting series for the return function~\eqref{eq:simh0b} of model~2 has a trace norm of at most $\E[\xi_2^2]^{1/2}\, 8^j / j!$ times this norm (Lemma~\ref{lem:holder}). This bound is summable over $j$, so the trace norm of~\eqref{eq:simh0b} is finite by Lemma~\ref{lem:Z}\ref{lem:Z:c}.

In model~3 the loading $1$ is the product of three constant functions. By~\eqref{eq:simseries} with $y^{(1)}$ for $y$ and $3 \chi$ for $u$, the loading $e^{-4 (y^{(1)} - 3 \chi)^2}$ of~\eqref{eq:simh0c} is the sum over $j \ge 0$ of $8^j / j!$ times the product of the functions $(y^{(1)})^j e^{-4 (y^{(1)})^2}$ of $y^{(1)}$ and $(3 \chi)^j e^{-36 \chi^2}$ of $\chi$. The norm of the second function in the RKHS of $k_\circ$ is at most a constant times $3^j (1 + j)^2$, by the argument of model~2. So by \cite[Theorem~5.11]{PR} the norm of the term $j$ in the RKHS of the kernel $k^{(1)} k^{(2)}$ is at most a constant times $(1 + j)^4\, 24^j / j!$, which is summable over $j$.

We run Algorithm~\ref{alg:pg} with the acceleration of \cite{BT} and the restart of \cite{OC} by the value of the objective. The computations for the panels of Tables~\ref{tab:int} to~\ref{tab:nl} have the start $G^0 = 0$, and each of them stops by the condition of step~5. The number of factors $\hat d_T$ of~\eqref{eq:hats} is the number of singular values that are positive after the thresholding of the last step~4.

The separate panel of the cross-validation has $T = 200$ periods and is independent of the $20$ panels of the tables, and $\lambda_{\max, T}$ is its threshold~\eqref{eq:lmaxT} with all its assets. The assets of every period are numbered $i = 1, \dots, M$, and asset $i$ belongs to the fold $\ell \le 5$ for which $i - \ell$ is a multiple of $5$. Of the $24$ chosen fractions of Tables~\ref{tab:int} to~\ref{tab:cov}, none is the largest value $0.9$, and three are the smallest value $0.01$, for $s = 0.5$ and $M = 400$ in models~2 and~3.

The alternating least squares for~\eqref{eq:simipca} start at the matrix $\Gamma$ of the $K$ leading eigenvectors of $\sum_{t \le T} u_t\, u_t^\top$ with $u_t := M^{-1} \sum_{i \le M} r_{t,i}\, (1, y_{t,i}^\top)^\top$. They stop when the matrix with the rows $(\Gamma\, \mathbf F_t)^\top$ differs from that of the alternation before by less than $10^{-9}$ times its Frobenius norm, and at the latest after $500$ alternations. The matrices at which the alternating least squares stop need not minimize~\eqref{eq:simipca}. For every panel and every $K$ below the largest value we also start them at five random matrices $\Gamma$ with orthonormal columns. With the smallest value of~\eqref{eq:simipca} among the six starts, one entry of Tables~\ref{tab:int} to~\ref{tab:cov} changes, from $0.634$ to $0.637$. It is the median error of IPCA with $K = 2$ for $s = 2$ and $M = 25$ in Table~\ref{tab:cov}.

\begin{table}[!htb]
\centering
\small
\setlength{\tabcolsep}{2.3pt}
\begin{tabular}{rr|ccccc|ccccc|ccccc}
\toprule
 & & \multicolumn{5}{c|}{model~1} & \multicolumn{5}{c|}{model~2} & \multicolumn{5}{c}{model~3, kernel $k^{(1)} k^{(2)}$} \\
$s$ & $M$ & $\lambda_*$ & ratio & bound & error & $\hat d_T$ & $\lambda_*$ & ratio & bound & error & $\hat d_T$ & $\lambda_*$ & ratio & bound & error & $\hat d_T$ \\
\midrule
$0.5$ & $25$ & $0.0268$ & $0.68$ & $0.695$ & $0.291$ & $4.0$ & $0.0519$ & $0.30$ & $0.632$ & $0.246$ & $3.0$ & $0.0220$ & $1.03$ & $0.713$ & $0.232$ & $3.2$ \\
$0.5$ & $100$ & $0.0134$ & $0.39$ & $0.495$ & $0.173$ & $4.0$ & $0.0259$ & $0.61$ & $0.447$ & $0.150$ & $4.0$ & $0.0111$ & $0.60$ & $0.504$ & $0.144$ & $3.6$ \\
$0.5$ & $400$ & $0.0067$ & $0.81$ & $0.354$ & $0.100$ & $4.0$ & $0.0130$ & $0.39$ & $0.316$ & $0.089$ & $4.8$ & $0.0055$ & $0.41$ & $0.360$ & $0.087$ & $4.2$ \\
\addlinespace[2pt]
$2$ & $25$ & $0.1073$ & $0.55$ & $1.377$ & $0.646$ & $3.9$ & $0.2071$ & $0.82$ & $1.263$ & $0.574$ & $2.0$ & $0.0881$ & $0.84$ & $1.411$ & $0.550$ & $2.2$ \\
$2$ & $100$ & $0.0536$ & $0.92$ & $0.978$ & $0.468$ & $4.0$ & $0.1037$ & $0.48$ & $0.894$ & $0.403$ & $2.9$ & $0.0441$ & $0.53$ & $0.998$ & $0.359$ & $3.0$ \\
$2$ & $400$ & $0.0268$ & $0.65$ & $0.695$ & $0.297$ & $4.0$ & $0.0518$ & $0.28$ & $0.632$ & $0.245$ & $3.0$ & $0.0221$ & $0.99$ & $0.708$ & $0.231$ & $3.1$ \\
\bottomrule
\end{tabular}
\caption{Kernel factor estimator with $\lambda = \lambda_*$. The column ``ratio'' has the chosen $\lambda$ of the kernel factor estimator divided by $\lambda_*$, and the column ``bound'' has the right hand side of~\eqref{eq:slow0T}, with the estimates of $\lambda_*$ and $\delta_\Gg$. The columns ``error'' and $\hat d_T$ have the median of $\operatorname{err}_T$ and the average of the number of factors over the $20$ panels.}\label{tab:nl}
\end{table}

The noise level $\lambda_*$ and the bound~\eqref{eq:slow0T} are computed for the subspace $\Gg$ of the Nystr\"om points, in model~3 for the kernel $k^{(1)} k^{(2)}$. As the noise has the mean $0$ and is independent of the characteristics and of $h_0$, the matrix of Section~\ref{sec:level} is $\E[a_\Gg a_\Gg^\top] = (s^2 / M)\, \E[B] + \E[b\, b^\top]$ with $B := M^{-1} \psi(\bx)^\top \psi(\bx)$ and $b := M^{-1} \psi(\bx)^\top (h_0(\bx) - (Q h_0)(\bx))$. We replace these two expectations and the expectation in $\delta_\Gg$ by the averages over the $4200$ periods of the separate panel and of the $20$ panels of the case. The averages give $\delta_\Gg \le 0.017$ in all cases. By Lemma~\ref{lem:Z}\ref{lem:Z:b}, $\|Q h_0\|_{\So}$ is the sum of the square roots of the eigenvalues of the second moment matrix of the vector $L^\dagger (h_0(z_1), \dots, h_0(z_m))^\top$ of the coefficients of $Q h_0$ in the basis~\eqref{eq:psi}. This matrix is known in closed form in models~1 and~3, and in model~2 we compute it by a Gauss-Legendre quadrature over $\zeta$ with $400$ nodes. This gives $\|Q h_0\|_{\So} = 8.68$, $3.85$ and $11.05$ in models~1, 2 and~3.

The bootstrap standard error of a median is the standard deviation of the medians of $2000$ samples of $20$ panels, drawn with replacement from the $20$ panels. Where Section~\ref{sec:simresults} says that a median error is smaller than, below or above another one, their difference is at least $1.6$ times the larger of the two standard errors. In model~3 the median error with $\lambda_*$ and the smallest median error of IPCA do not differ for $s = 2$ and $M = 25$ ($0.550$ and $0.552$). In model~3 the median errors with $\lambda_*$ and with the chosen $\lambda$ also do not differ for $s = 2$ and $M = 400$ ($0.231$ and $0.230$). Ratios of median errors and percentages are computed from the median errors in the tables. A percentage below or above a median error is relative to that median error. The lower end of a range is rounded down and the upper end up.

\section{Choice of the kernel}\label{sec:kernels}

This appendix has two steps. The first prepares the data: a common component that is computed from the cross-section is added to the characteristics (Remark~\ref{rem:components}). The second chooses a kernel for these characteristics. For a panel, the smallest validation error~\eqref{eq:cv} over the values of $\lambda$ can be compared across the choices of both steps. The kernels of this appendix are kernels in the sense of Section~\ref{sec:kernel}, that is, measurable positive semidefinite kernels with a separable RKHS.

\subsection{Common component from the cross-section}\label{sec:kernelsembed}

The data of a period are the asset-specific characteristics $y_1, \dots, y_M$ in a space $\Ya$ and, in some applications, common variables of the period, such as macroeconomic and market variables. For a kernel on $\Ya$, the loading $\varphi_j(y_i)$ of asset $i$ is a function of the characteristics of this asset. With a common component $\chi$, the loading $\varphi_j(y_i, \chi)$ is also a function of the period. The common component can consist of the common variables of the data, of a function of the cross-section $\by = (y_1, \dots, y_M)$ that is computed before the estimation, or of both. A function of the cross-section for every space $\Ya$ is the mean embedding. Let $k^{(0)}$ be a measurable positive semidefinite kernel on $\Ya$ with a separable RKHS $\mathcal K$. The mean embedding of the empirical distribution of the asset-specific characteristics $y_1, \dots, y_M$ of the period is
\begin{equation}\label{eq:embed}
\chi := \frac1M \sum_{i=1}^M k^{(0)}(\cdot, y_i) \in \mathcal K .
\end{equation}
It is a measurable function of $\by$, by Lemma~\ref{lem:S}\ref{lem:S:a} for the kernel $k^{(0)}$, and it does not depend on the order of the assets. For a second cross-section with the asset-specific characteristics $y'_1, \dots, y'_{M'}$ and the mean embedding $\chi'$,
\begin{equation}\label{eq:embedip}
\langle \chi, \chi'\rangle_{\mathcal K} = \frac{1}{M M'} \sum_{i=1}^M \sum_{l=1}^{M'} k^{(0)}(y_i, y'_l) .
\end{equation}
So $\|\chi - \chi'\|_{\mathcal K}$ is computed from values of $k^{(0)}$, for all numbers $M$ and $M'$ of assets.

For example, let $\Ya = \R^p$, and let $C_{\by} := M^{-1} \sum_{i \le M} y_i\, y_i^\top$ be the second moment matrix of the asset-specific characteristics among the assets of the period (Remark~\ref{rem:components}), with $C_{\by'}$ for the second cross-section. For the kernel $k^{(0)}(y, y') := (y^\top y')^2$, the right hand side of~\eqref{eq:embedip} is $\tr(C_{\by}\, C_{\by'})$, as $(y^\top y')^2 = \tr(y\, y^\top y'\, y'^\top)$. Hence $\|\chi - \chi'\|_{\mathcal K} = \|C_{\by} - C_{\by'}\|_F$ with the Frobenius norm $\|\cdot\|_F$, and the common component $\chi$ can be taken as the matrix $C_{\by}$ in the space of the symmetric matrices in $\R^{p \times p}$ with this norm. This space has the dimension $p (p + 1) / 2$ for every number $M$ of assets. The common component of model~3 of Section~\ref{sec:sims} is the entry $(1, 2)$ of $C_{\by}$ for $p = 2$. For the kernel $k^{(0)}(y, y') := (1 + y^\top y')^2$, the common component can be taken as the pair $(\sqrt2\, \bar y, C_{\by})$ with the average $\bar y := M^{-1} \sum_{i \le M} y_i$, as then $\|\chi - \chi'\|_{\mathcal K}^2 = 2\, \|\bar y - \bar y'\|^2 + \|C_{\by} - C_{\by'}\|_F^2$.

For $\Ya = \R^p$ and the Gaussian kernel $k^{(0)}(y, y') := \exp(- \varrho_0\, \|y - y'\|^2)$ with $\varrho_0 > 0$, the mean embedding~\eqref{eq:embed} determines the empirical distribution. Indeed, $\exp(- \varrho_0\, \|v\|^2)$ is the mean of $\cos(u^\top v)$ over a normal random vector $u$ in $\R^p$ with the mean $0$ and the covariance matrix $2 \varrho_0\, I_p$. So by~\eqref{eq:embedip}, $\|\chi - \chi'\|_{\mathcal K}^2$ is the mean over $u$ of the squared distance between the characteristic functions of the two empirical distributions at $u$. Characteristic functions are continuous, so $\chi = \chi'$ only if the two empirical distributions are equal. Every function of the empirical distribution is then a function of this mean embedding. An example is a bandwidth $\beta = \beta(\by) > 0$, such as a quantile of the distances $\|y_i - y_l\|$ over all pairs $(i, l)$ of assets of the period, with $i = l$ included.

In applications the asset-specific characteristics are often transformed to ranks in every period. If they are ranks without ties, each single characteristic has the same distribution among the assets in all periods with the same number of assets. The matrices $C_{\by}$ of two such periods then have the same diagonal.

\subsection{Kernels for asset-specific characteristics and a common component}\label{sec:kernelscomp}

Let $\Ya$ and $\Cc$ be measurable spaces. The characteristics $x_i = (y_i, \chi)$ lie in $\Ya \times \Cc$, and every kernel on $\Ya \times \Cc$ in the sense of Section~\ref{sec:kernel} can be used. We give two examples.

The first example builds the kernel from a kernel $k^{(1)}$ on $\Ya$ and a kernel $k^{(2)}$ on $\Cc$, both in the sense of Section~\ref{sec:kernel}. Three kernels on $\Ya \times \Cc$ are
\begin{equation}\label{eq:kcomp}
k^{(1)}(y, y') , \qquad k^{(1)}(y, y')\, k^{(2)}(\chi, \chi') \qquad\text{and}\qquad k^{(1)}(y, y')\, \bigl(1 + k^{(2)}(\chi, \chi')\bigr) ,
\end{equation}
as functions of $((y, \chi), (y', \chi'))$. With the first kernel the loadings are functions of $y$ alone. The RKHS of the second kernel is the tensor product of the RKHS of $k^{(1)}$ and of $k^{(2)}$ \cite[Theorem~5.11]{PR}. It contains the products $f(y)\, g(\chi)$ of a function $f$ in the RKHS of $k^{(1)}$ and a function $g$ in the RKHS of $k^{(2)}$. The third kernel is the sum of the first two, and its RKHS consists of the sums of a function in the RKHS of each of them \cite[Theorem~5.4]{PR}. So the three RKHS are separable. Model~3 of Section~\ref{sec:sims} compares the kernels $k^{(1)}$ and $k^{(1)} k^{(2)}$ (Table~\ref{tab:cov}). A kernel $k^{(2)}$ for every separable Hilbert space $\Cc$ is the Gaussian kernel $k^{(2)}(\chi, \chi') := \exp(- \varrho\, \|\chi - \chi'\|^2)$ with $\varrho > 0$. It is positive semidefinite by Schoenberg's theorem \cite[Theorem~9.7]{PR}, as $\|\chi - \chi'\|^2$ is conditionally negative definite. It is continuous, and a continuous positive semidefinite kernel $k$ on a separable metric space has a separable RKHS: the map $z \mapsto k_z$ is then continuous, and its range spans a dense subspace of the RKHS. Examples of $\Cc$ are a Euclidean space, the symmetric matrices in $\R^{p \times p}$ with the Frobenius norm, the space $\mathcal K$ of~\eqref{eq:embed}, or a product of these. For a panel with the common components $\chi_1, \dots, \chi_T$ of its periods, the matrix $(k^{(2)}(\chi_s, \chi_t))_{s, t \le T}$ can be computed before any estimation.

The second example is a Gaussian kernel with the bandwidth of the period. Let $\Ya = \R^p$ and $\Cc = (0, \infty)$, and let the common component be a bandwidth $\beta = \beta(\by) > 0$ that is computed from the cross-section. For $\theta \ge p / 2$,
\begin{equation}\label{eq:kband}
k\bigl((y, \beta), (y', \beta')\bigr) := \Bigl(\frac{2 \beta \beta'}{\beta^2 + \beta'^2}\Bigr)^{\theta} \exp\Bigl(- \frac{\|y - y'\|^2}{\beta^2 + \beta'^2}\Bigr)
\end{equation}
is a continuous positive semidefinite kernel on $\Ya \times \Cc$, and so a kernel in the sense of Section~\ref{sec:kernel}. For $\theta = p / 2$ it is the covariance function of Paciorek and Schervish \cite[equation~(1)]{PS} with the variance $1$ and with the matrices $2 \beta^2 I_p$ and $2 \beta'^2 I_p$ at the two points. For $\theta > p / 2$ it is the product of this function and of $(2 \beta \beta' / (\beta^2 + \beta'^2))^{s}$ with $s := \theta - p / 2$. The latter is a positive semidefinite kernel of $(\beta, \beta')$, as $(\beta^2 + \beta'^2)^{-s}$ is the integral of $t^{s - 1}\, e^{- t \beta^2}\, e^{- t \beta'^2} / \Gamma(s)$ over $t > 0$. A product of two positive semidefinite kernels on the same set is one \cite[Theorem~5.16]{PR}. For two assets $i$ and $l$ of a period with the bandwidth $\beta$, \eqref{eq:kband} is the Gaussian kernel $\exp(- \|y_i - y_l\|^2 / (2 \beta^2))$. For two assets of periods with the bandwidths $\beta$ and $\beta'$, the first factor of~\eqref{eq:kband} is $\cosh(\log(\beta / \beta'))^{-\theta}$. For $p = 100$ asset-specific characteristics, $\theta = p / 2$ and $\beta' = 1.2\, \beta$ it is $0.44$. As $k(z, z) = 1$ for all points $z$, condition~\cond{ass:B} holds with $\bar k = 1$.

\subsection{Many characteristics}\label{sec:kernelsmany}

Let $\Ya = \Ya^{(1)} \times \dots \times \Ya^{(p)}$ for measurable spaces $\Ya^{(j)}$ and a large number $p$, so that $y = (y^{(1)}, \dots, y^{(p)})$. For $j \le p$ let $k_j$ be a kernel on $\Ya^{(j)}$ in the sense of Section~\ref{sec:kernel}. An example is $\Ya^{(j)} = \R$ with the Mat\'ern kernel $k_\circ$ of Section~\ref{sec:simdesign}, whose formula defines a kernel on $\R$. Two kernels on $\Ya$ are the additive kernel and the product kernel,
\begin{equation}\label{eq:kmany}
k_+(y, y') := \sum_{j=1}^p k_j\bigl(y^{(j)}, y'^{(j)}\bigr) \qquad\text{and}\qquad k_\times(y, y') := \prod_{j=1}^p \Bigl(1 + c\, k_j\bigl(y^{(j)}, y'^{(j)}\bigr)\Bigr)
\end{equation}
with $c > 0$. The RKHS of $k_+$ consists of the sums $\sum_{j \le p} f_j(y^{(j)})$ with $f_j$ in the RKHS of $k_j$ \cite[Theorems~5.4 and~5.7]{PR}. The kernel $k_\times$ is the sum of the kernels $c^{|A|} \prod_{j \in A} k_j$ over the sets $A$ of indices $j \le p$. So its RKHS contains in addition the constants and the products of the functions $f_j(y^{(j)})$ over every set of indices \cite[Theorems~5.4 and~5.11]{PR}. A loading in the RKHS of $k_\times$ can have interactions of every set of characteristics, and $c$ determines their weight. Both kernels are kernels in the sense of Section~\ref{sec:kernel}, they satisfy~\cond{ass:B} for bounded kernels $k_j$, and each can be the kernel $k^{(1)}$ of~\eqref{eq:kcomp}. The Nystr\"om points are then a subsample of the characteristics of the panel, for which $\Gg$ depends on the panel (Section~\ref{sec:points}).

A kernel that is a smooth function of a sum over the $p$ characteristics can lose its nonlinear part on the assets of a period for a large $p$. The first example is a kernel $f(\|y - y'\|^2 / p)$ on $\Ya = \R^p$ with a smooth function $f$, such as a Gaussian kernel. The numbers $\|y_i - y_l\|^2 / p$ of the pairs of assets $i \ne l$ of a period can all be close to one number. For these pairs, $f(\|y_i - y_l\|^2 / p)$ is then close to an affine function of $\|y_i - y_l\|^2 = \|y_i\|^2 + \|y_l\|^2 - 2\, y_i^\top y_l$. Up to a function of the norms $\|y_i\|$ and $\|y_l\|$, this is a multiple of the linear kernel $y_i^\top y_l$. El Karoui \cite[Theorem~2.2]{EK} makes this precise for the kernel matrix of the assets, under conditions on the characteristics. The second example is the product kernel of~\eqref{eq:kmany} with a small $c$. If $0 \le k_j \le 1$ for all $j$, the logarithm of $k_\times(y, y')$ lies between $c\, k_+(y, y') - c^2 p / 2$ and $c\, k_+(y, y')$. So for $c$ of the order $1 / p$, $k_\times$ is close to $\exp(c\, k_+)$. If the numbers $c\, k_+(y_i, y_l)$ of the pairs of assets $i \ne l$ of a period are close to one number, $k_\times$ is for these pairs close to a constant plus a multiple of the additive kernel. For a larger $c$ the interactions have more weight, and the values of $k_\times$ at the pairs $i \ne l$ can be small compared to its values at $i = l$. The additive kernel is a sum over the characteristics itself, so the functions of its RKHS can be nonlinear in each characteristic for every $p$.

A histogram of the numbers $\|y_i - y_l\|^2 / p$, or of the numbers $c\, k_+(y_i, y_l)$, over the pairs of assets $i \ne l$ of a period shows before any estimation whether they are close to one number. For the Gaussian kernel $\exp(- \varrho\, \|y - y'\|^2)$ they are close enough if the standard deviation of $\varrho\, \|y_i - y_l\|^2$ over these pairs is small compared to $1$, and for the product kernel if that of $c\, k_+(y_i, y_l)$ is. For many characteristics we recommend the additive kernel as the first choice, and to compare it with the product kernel for several values of $c$ by the validation error~\eqref{eq:cv}.

\section{Warm start for an expanding window}\label{sec:added}

Suppose that a matrix $G$ is computed for a panel of length $T$, a minimizer of~\eqref{eq:PG} or the output of Algorithm~\ref{alg:pg}, and that the periods $T + 1, \dots, T'$ are added to the panel. Such a panel is an expanding window, and a matrix $G^0$ at which Algorithm~\ref{alg:pg} for the panel of length $T'$ starts is a warm start. Every iteration of Algorithm~\ref{alg:pg} for the panel of length $T'$ uses the quantities~\eqref{eq:summ} of all $T'$ periods.

We keep the basis $\psi_1, \dots, \psi_p$. Then $a_t$, $B_t$ and $c_t$ of~\eqref{eq:summ} do not change for $t \le T$, and one pass over the added periods computes them for $T < t \le T'$. Let $d := \rk G$, and let $\Gamma \in \R^{p \times d}$ be the matrix with the columns $(s_j / T^{1/2})^{1/2} e_j$, $j \le d$, for the singular value decomposition of~\eqref{eq:Gbalanced}. These columns are the coefficients of the loadings~\eqref{eq:Gbalanced} in the basis. By Theorem~\ref{prop:foc}\ref{prop:foc:ii}, the factors of a period $t$ that minimize the objective of the panel problem for these loadings are given by the ridge regression~\eqref{eq:Fstep}. In the notation of~\eqref{eq:summ} they are the entries of the vector $(\Gamma^\top B_t\, \Gamma + \lambda\, I_d)^{-1} \Gamma^\top a_t$ in $\R^d$. The function with these loadings and factors is $z \mapsto \psi(z)^\top g_t$ with
\begin{equation}\label{eq:addrows}
g_t := \Gamma\, \bigl(\Gamma^\top B_t\, \Gamma + \lambda\, I_d\bigr)^{-1} \Gamma^\top a_t , \qquad T < t \le T' ,
\end{equation}
and with $g_t := 0$ for $d = 0$. The rows of a minimizer $G$ satisfy the same equation for $t \le T$, as its loadings and factors~\eqref{eq:Gbalanced} satisfy~\eqref{eq:Fstep} (Theorem~\ref{thm:matrix}, Propositions~\ref{prop:cfm}\ref{prop:cfm:iii} and~\ref{prop:convex}\ref{prop:convex:ii}, and Theorem~\ref{prop:foc}\ref{prop:foc:i}). Let $G^0 \in \R^{T' \times p}$ be the matrix with the rows of $G$ and the rows $g_t^\top$, $T < t \le T'$. In general $G^0$ is not a minimizer of~\eqref{eq:PG} for the panel of length $T'$, as the loadings of a minimizer depend on the returns of all periods. Proposition~\ref{prop:gap} gives the duality gap of $G^0$, and Algorithm~\ref{alg:pg} for the panel of length $T'$ can start at $G^0$.

We compare the start $G^0$ with the start $0$ in models~1 and~2 of Section~\ref{sec:sims}. For each model and each pair $(s, M)$ we simulate one further panel of length $220$ and take the regularization parameter $\lambda$ of the kernel factor estimator for this model and this pair. For the first $T = 200$ periods we compute a matrix $G$ from the start $0$, by the accelerated form of Algorithm~\ref{alg:pg} of Appendix~\ref{sec:simdetails} with the tolerance $\vartheta = 10^{-6}$. For one added period ($T' = 201$), the computation for the panel of length $T'$ needs between $17$ and $116$ iterations from the start $0$ and between $11$ and $57$ iterations from the start $G^0$. In the twelve cases the number of iterations from the start $G^0$ is between $23$ and $71$ percent of that from the start $0$. For twenty added periods ($T' = 220$), the computation needs between $23$ and $132$ iterations from the start $0$ and between $13$ and $94$ iterations from the start $G^0$. The number of iterations from the start $G^0$ is between $50$ and $86$ percent of that from the start $0$. For the rows~\eqref{eq:addrows}, the error~\eqref{eq:errT} over the twenty added periods is between $4$ percent below and $2$ percent above that for the matrix computed for the panel of length $220$.

\end{document}